\documentclass[10pt,reqno]{amsart}
\usepackage[letterpaper,textwidth=37pc,textheight=57pc,centering]{geometry}
\usepackage{amssymb,microtype,needspace}
\usepackage[colorlinks=true,linkcolor=blue,citecolor=blue,urlcolor=blue]{hyperref}
\hypersetup{pdftitle={Homotopy four-spheres, projective planes and circle surgery},
  pdfauthor={Anar Akhmedov and B. Doug Park}}
\newtheorem{theorem}{Theorem}
\newtheorem{proposition}[theorem]{Proposition}
\newtheorem{corollary}[theorem]{Corollary}
\newtheorem{lemma}[theorem]{Lemma}
\newtheorem{applemma}{Lemma}[section]
\newtheorem{appprop}[applemma]{Proposition}
\theoremstyle{definition}

\newcommand{\CP}{\mathbb{CP}^{2}}
\newcommand{\CPb}{\overline{\mathbb{CP}}{}^{2}}
\newcommand{\Q}{\mathbb{Q}}
\newcommand{\Z}{\mathbb{Z}}
\newcommand{\Yam}{\mathcal{Y}}
\newcommand{\csp}{-8\sqrt{2}\,\pi}
\newcommand{\Las}{\mathcal{S}}

\newcommand{\vac}{\mathbf{1}}
\newcommand{\OO}{\mathcal O}
\newcommand{\cat}{\mathcal C}
\newcommand{\HH}{\operatorname{HH}}
\newcommand{\Rh}{\operatorname{RHom}}
\newcommand{\Lot}{\otimes^{\mathbf L}}
\newcommand{\Ev}{\mathcal V}
\newcommand{\Kh}{\operatorname{Kh}}
\newcommand{\leanlines}[3]{\href{https://github.com/openai/math/blob/2c4c41bc28c6b9ea621a8ca587988cfff55c269c/lean/OAI/Geometry/#1.lean\#L#2-L#3}{#2--#3}}

\title[Homotopy four-spheres and circle surgery]{Homotopy four-spheres,\\
projective planes and circle surgery}

\author[A. Akhmedov]{Anar Akhmedov}
\address{School of Mathematics, University of Minnesota, Minneapolis, MN 55455, USA}
\curraddr{Department of Mathematics, Harvard University, Cambridge, MA 02138, USA}
\email{akhmedov@umn.edu}

\author[B. D. Park]{B. Doug Park}
\address{Department of Pure Mathematics, University of Waterloo, Waterloo, ON, N2L 3G1, Canada}
\email{bdpark@uwaterloo.ca}

\date{}

\begin{document}
\raggedbottom

\begin{abstract}
For the capped homotopy four-sphere $\Sigma$ in OpenAI's Lean
formalization, $\CP\#(-\Sigma)$ is an exotic smoothing of $\CP$.
Let $C_0=S^4$ and $C_k=\#^k\CP$ for $k\geq1$. Let $(X_i)$ be
OpenAI's infinite sequence of homotopy four-spheres from pairs
of satellite knots. The announced gluing, profile
and separation results imply that for each fixed $k\geq1$
the manifolds $C_k\#(-X_i)$ are pairwise nondiffeomorphic
exotic smoothings of $C_k$.
More generally, $C_k\#(-X)$ and $C_k\#(-Y)$ are nondiffeomorphic
when $X,Y$ are sums of the $X_i$ with disjoint index sets and
at least one sum is nonempty. Repetitions are allowed.
For coprime $p,q$ with $p\geq2$, the same hypotheses give
infinitely many exotic smoothings of $(S^1\times L(p,q))\#\CP$
by a covering argument.

The announced ordinary skein lasagna calculation for $X_i$
alone implies that any sum of $k\geq1$ manifolds $\CP\#(-X_i)$
remains exotic after connected sum with any oriented smoothing
of $C_\ell$, $\ell\geq0$. The resulting
manifold admits no symplectic form in either orientation and
cannot be obtained from $C_{k+\ell}$ by Gluck twists.

Assuming the separation theorem for the spheres, surgery distinguishes
marked fibers in both $S^2$-bundles over $S^2$ summed with $-X_i$.
A single smoothing of $S^2\times S^2$ contains infinitely many
topologically isotopic spheres with pairwise nondiffeomorphic
compact exteriors. The same assumption gives infinitely many exotic
smoothings of $H_g=\#^g(S^1\times S^3)$ and $S^1\times L(p,q)$
for $g\geq1$, $p\geq2$. The announced monopole results give infinitely many
smoothings with negative Yamabe invariant on $H_g$ and $B_n\#H_g$,
where $B_n$ is the spin of $L(n,1)$ for odd $n\geq3$.
The two circle surgeries on the real Cartwright--Steger quotient
give manifolds homeomorphic to $\CP$ related by an
orientation-preserving diffeomorphism equal to the identity
on the parametrized surgery caps.
\end{abstract}

\maketitle

\section{Introduction}

Let $\Sigma$ be an oriented smooth homotopy four-sphere
and let $W$ be an oriented compact smooth four-manifold.
An \emph{oriented smoothing} of $W$ is an oriented smooth
four-manifold orientation-preservingly homeomorphic to $W$.
A smoothing is \emph{exotic} if no diffeomorphism to $W$ exists.
Freedman's theorem \cite[Theorem~1.6]{F} gives a homeomorphism
$\Sigma\to S^4$, orientation-preserving after composition
with a reflection if necessary. For a smooth coordinate ball
$B\subset\Sigma$, the image of $\partial B$ is bicollared.
The generalized Schoenflies theorem \cite{Br} identifies
$\Sigma\setminus\operatorname{int}B$ with a topological
four-ball. Alexander's trick extends the prescribed boundary
gluing over the ball. Hence $W\#\Sigma$ is homeomorphic to
$W$ by an orientation-preserving homeomorphism relative to
$\partial W$. 
The fundamental questions are
whether $W\#\Sigma$ is diffeomorphic to $W$ and whether $W\#\Sigma$
determines the diffeomorphism type of $\Sigma$.

Theorem~\ref{thm:paired-tori} establishes unconditionally
that $\CP\#(-\Sigma)$ is an exotic smoothing of $\CP$,
where $\Sigma$ is the homotopy four-sphere in OpenAI's
Lean formalization \cite{OL}, oriented as in
Section~\ref{app:lean}.
In particular, the smallest positive integer $k$ for
which $\#^k\CP$ admits an exotic smoothing, as asked
in Problem~4.3(a) of the K3 problem list \cite{BKR},
is $1$.
The proof uses the signed skein lasagna module of
\cite{OL} and requires neither a comparison with the
ordinary rational skein lasagna module nor the announced
results of \cite{O,OG,M} on the satellite family of
homotopy four-spheres $(X_i)$.
A Lean formalization of the existence of an exotic smoothing
of $\mathbb{CP}^{2}$ in Theorem~\ref{thm:paired-tori},
together with the source files and verification instructions,
is available at
\href{https://doi.org/10.5281/zenodo.25910254}
{doi:10.5281/zenodo.25910254}.

The proof of Theorem~\ref{thm:paired-tori} compares the signed skein lasagna classes
represented by pairs of disjoint framed tori in
$\Sigma$ and $\CPb$. In $\Sigma$, the marked pair of
oppositely oriented parallel tori represents a class
different from four times the empty filling class,
as proved in Lean \cite{OL}. Appendix~\ref{app:signed}
establishes that every pair of disjoint framed tori
in $\CPb$ represents four times the empty filling class
and that the empty filling class of $\CPb$ is nonzero.
By the connected-sum formula, tensoring with the
nonzero empty filling class of $\CPb$ preserves the
inequality for the marked pair in $\CPb\#\Sigma$.
Hence $\CPb\#\Sigma$ cannot be diffeomorphic to $\CPb$.
Reversing orientations proves the exoticity assertion
of Theorem~\ref{thm:paired-tori}.

By Corollary~\ref{cor:no-inverse}, $\Sigma$ has no
connected-sum inverse among oriented smooth homotopy
four-spheres. In particular, $\#^d\Sigma$ is an exotic
four-sphere for every $d\geq1$.
Corollary~\ref{cor:gluck-ball} gives a negative answer
to Problem~4.10(a) of \cite{BKR} by exhibiting a
homotopy four-ball with boundary $S^3$ that cannot
be obtained by a Gluck twist in $B^4$.
Corollary~\ref{cor:genus-function} computes the smooth
genus function of $\CP\#(-\Sigma)$ and shows that
every homeomorphism from $\CP\#(-\Sigma)$ to $\CP$
preserves the genus function, giving a negative answer
to Problem~4.12(a) with $b_2=1$ and addressing the
smooth part of Problem~4.44(b) of \cite{BKR}.

Next we consider the connected sum $W=C_k=\#^k\CP$ with $k\geq1$.
Under the hypothesis of Corollary~\ref{cor:exotic-definite},
we obtain an affirmative answer to Problem~4.3(a)
of \cite{BKR} for every $k\geq1$.
Under the hypotheses of Theorem~\ref{thm:unmarked},
we obtain infinitely many pairwise nondiffeomorphic
exotic smoothings of each $C_k$.
More precisely, for the satellite sequence $(X_i)$
of \cite{O,M} specified in Section~\ref{sec: connected sums},
the diffeomorphism type of a member of either family
\[
 C_k\#(-X_i),\quad \#^k(\CP\#(-X_i))
\]
determines $i$.
More generally, Theorem~\ref{thm:unmarked} distinguishes
the two connected sums of $C_k$ with spheres $-X_i$
whenever the two lists of indices have disjoint supports
and at least one list is nonempty. Repetitions within
each list are allowed.

The proof of Theorem~\ref{thm:unmarked} adapts the
separation argument of \cite[Section~5]{M} to connected
sums with $C_k$. Suppose that $C_k\#(-X_I)$ and
$C_k\#(-X_J)$ are diffeomorphic, where $X_I$ and $X_J$
are the sums of homotopy four-spheres specified in
the theorem. As explained in
Section~\ref{app:puncture-guide}, the \emph{punctured
evaluation} of a closed four-manifold is a bigraded
cochain complex assigned to the complement of an open
ball with prescribed boundary data.
After reversing orientations, the proof constructs
a comparison map from the punctured evaluation of $X_I$
to the punctured evaluation of $X_J$ by inserting
the vacuum of $-C_k$, applying the map induced by the
assumed diffeomorphism and projecting out the
contribution of $-C_k$. The diffeomorphism need not
preserve the connected-sum decomposition.
The main difficulty is to construct a normalized
projection compatible with collision and separation
of colors and satisfying the boundary conditions of
Section~\ref{app:projection-guide}.
The contradiction arises from two calculations of
the reduction of a single integral class. The holonomy
traces give the nonzero class of the empty filling,
whereas the boundary action gives zero.

For the convenience of the reader, we point out that,
assuming the announced results of OpenAI,
Sections~\ref{app:fillings}--\ref{app:ordinary-torus}
of Appendix~\ref{app:skein-lasagna} provide all the background
on skein lasagna modules needed in the main
text except for the proofs of Theorem~\ref{thm:paired-tori},
Corollary~\ref{cor:no-inverse} and Theorem~\ref{thm:unmarked}.
Appendix~\ref{app:signed} gives the signed skein lasagna
calculations used only in the proofs of Theorem~\ref{thm:paired-tori}
and Corollary~\ref{cor:no-inverse}.
Sections~\ref{app:puncture-guide}--\ref{app:last-guide}
outline the proof of Theorem~\ref{thm:unmarked} for $k=1$
and two distinct spheres $X_i$ and $X_j$.
Appendix~\ref{app:unmarked} gives the full proof of Theorem~\ref{thm:unmarked}.
On a first reading, readers may safely skip
Sections~\ref{app:puncture-guide}--\ref{app:last-guide}
and Appendices~\ref{app:signed} and~\ref{app:unmarked},
which together account for more than half of the paper.

For $k=1,2,3$, Goel \cite[Theorem~1.1]{Goel} has announced
that nonabelian monopoles distinguish the unmarked manifolds
$C_k\#(-(\#^m E))$ as $m\geq0$ varies, where $E$ is the fixed
homotopy sphere of \cite{EY}, with the empty sum understood
to be $S^4$. Goel also obtains a negative
Yamabe bound for $m=1$ and all sufficiently large $m$.

For a closed oriented smooth four-manifold $X$, let
$\Las(X)$ denote the ordinary rational $\mathfrak{gl}_2$
skein lasagna module of $X$ with empty boundary link.
As a vector space over $\Q$, $\Las(X)$ is generated by
fillings represented by framed surfaces with link-homology
labels in input balls, as described in Section~\ref{app:fillings}.
We write $V(X)$ for the summand of $\Las(X)$ in homological
degree zero, quantum degree zero and surface homology
class zero, as defined in Section~\ref{app:ordinary-gradings}.
The empty surface defines the class $e_X\in V(X)$.

A projective line in a summand of $C_k$ has
square $+1$, so $\Las(C_k)=0$ by
\cite[Theorem~1.4 and Example~3.2]{RW}. In the
reversed orientation, the calculation for $\CPb$ and the
connected-sum formula give the nonzero line
$V(-C_k)=\Q e_{-C_k}$. If $W$ is an oriented smoothing of $C_k$ and $W\#(-\Sigma)\cong C_k$,
Theorem~\ref{definite} gives an injection $V(\Sigma)\to V(-C_k)$
by tensoring with the empty filling of $-W$. Thus $\dim V(\Sigma)\geq2$
obstructs the diffeomorphism.

In each sphere $X_i$ of \cite{O}, two oppositely oriented
parallel copies of a framed torus give a filling in the same
tridegree as the empty filling $e_{X_i}$. Each torus has Euler
characteristic zero, and the homology classes of the two tori cancel.
By Theorem~\ref{definite}, linear independence of the two
filling classes in $V(X_i)$ suffices to show that
$\CP\#(-X_i)$ is an exotic smoothing of $\CP$.
Under the stronger announced result of
\cite[Theorem~1.1(1)]{O} that the filling classes formed by
$j$ parallel pairs, $j\geq0$, are linearly independent,
Corollary~\ref{cor:exotic-definite} gives exotic smoothings
of $C_k$ and proves that the smoothings remain exotic after
connected sum with any oriented smoothing of $C_\ell$.

Blowing down one marked projective line in each $\CP$ summand
of $C_k\#\Sigma$ recovers $\Sigma$ (Theorem~\ref{recover}).
Assume the separation theorem \cite[Theorem~1.3]{M} for the
sequence $(X_i)$ of Section~\ref{sec: connected sums}. For each
fixed $k\geq1$, the recovered spheres $-(\#^k X_i)$ are pairwise
nondiffeomorphic as oriented manifolds. Thus the corresponding marked
pairs are pairwise nondiffeomorphic as oriented pairs. The
distinction between the marked pairs uses only the separation
theorem for sums of spheres. For either
oriented $S^2$-bundle $M\to S^2$, surgery on a marked fiber in
$M\#\Sigma$ recovers $\Sigma$ (Theorem~\ref{recover}). The surgery
caps the compact exterior $(S^2\times D^2)\#\Sigma$ with
$S^1\times D^3$, and diffeomorphisms of the exteriors extend over
the cap with the same orientation sign (Corollary~\ref{compact}).
Thus the marked pairs $(M\#(-X_i),F_i)$ are distinguished up to
orientation-preserving diffeomorphism, as are the compact
exteriors of the fibers $F_i$ with unparametrized boundary.
On a common infinite subsequence both distinctions persist
after forgetting orientation (Corollary~\ref{cor:marked-rank-two}).
For $M=S^2\times S^2$, circle surgery identifies the
ambient smooth manifolds along an infinite subsequence. The
resulting spheres in a single smoothing of $S^2\times S^2$ are
topologically isotopic and have pairwise nondiffeomorphic compact
exteriors. Each sphere has a square-zero geometric dual, but no
two spheres have a common such dual, even after independent smooth isotopies.

Let $H_g=\#^g(S^1\times S^3)$ denote the connected sum
of $g\geq1$ copies of $S^1\times S^3$.
For a simply connected closed oriented smooth four-manifold
$N$, the product circles give a free basis of
$\pi_1(H_g\#N)$. Motions of the attaching balls of the
product tubes realize the Nielsen transformations taking
a given free basis to the product basis. General position
then identifies the embedded circle representatives up
to isotopy. The framing twist extends over the product
exterior $S^1\times D^3$, so surgery recovers $N$ with
either framing on each circle (Proposition~\ref{cancel}).

For the sphere $\Sigma$ of Theorem~\ref{thm:paired-tori},
Corollary~\ref{cor:no-inverse} and Proposition~\ref{cancel}
imply that $H_g\#(-\Sigma)$ is an exotic smoothing of
$H_g$ for every $g\geq1$. The case $H_1=S^1\times S^3$
gives an unconditional affirmative answer to the first
question in Problem~4.4 of \cite{BKR}.
The characteristic covering argument of
Section~\ref{sec: surgery} also gives an exotic smoothing
$(S^1\times L(p,q))\#(-\Sigma)$ of $S^1\times L(p,q)$
for all coprime $p,q$ with $p\geq2$.
Under the oriented separation theorem
\cite[Theorem~1.3]{M}, Corollary~\ref{exotic-hg}
gives infinitely many pairwise nondiffeomorphic
exotic smoothings of each $H_g$.

Let $N$ and $N'$ be closed connected oriented smooth
four-manifolds with $\pi_1(N)\cong\pi_1(N')\cong\Z/n$ for some
$n\geq1$, and let $f:H_g\#N\to H_g\#N'$ be a diffeomorphism.
To form $H_g\#N'$,
remove $g$ pairs of four-balls from $N'$ and join each pair of
boundary three-spheres by a cylinder $S^3\times[0,1]$.
Each cylinder gives one of the product-circle generators.
Sliding a ball at either end of a cylinder around a loop in
$N'$ multiplies the corresponding generator on the left or
right by an element of the cyclic $\pi_1(N')$.

Ball slides and the free-basis changes described above give
orientation-preserving diffeomorphisms of $H_g\#N'$.
Postcomposing $f$ with suitable diffeomorphisms generated by
ball slides and free-basis changes makes the images of the product circles simultaneously isotopic
to the corresponding product circles in the target. Surgery on
the matched circles recovers $N$ and $N'$, and the resulting
diffeomorphism $N\to N'$ has the same orientation sign as $f$
(Proposition~\ref{cancel}).

For coprime $p,q$ with $p\geq2$, the product
$M_{p,q}=S^1\times L(p,q)$ has a characteristic
cover of degree $p^2$ with total space $H_1$.
For a simply connected closed oriented smooth
four-manifold $N$, the corresponding cover of
$M_{p,q}\#N$ is $H_1\#(\#^{p^2}N)$.
Diffeomorphisms lift to the characteristic covers,
and Proposition~\ref{cancel} removes the $H_1$
summand. Corollary~\ref{exotic-lens-products}
then gives infinitely many pairwise nondiffeomorphic
exotic smoothings of $M_{p,q}$ under the separation
theorem \cite[Theorem~1.3]{M} and of $M_{p,q}\#\CP$
under the hypotheses of Theorem~\ref{thm:unmarked}.
The $p^2$ copies of each homotopy four-sphere in
the cover account for the repetitions allowed in
Theorem~\ref{thm:unmarked}.

For a closed connected oriented smooth four-manifold $N$ with
$\Yam(N)\leq0$, Petean \cite[Proposition~3]{P} proved that
$\Yam(N\#H_1)=\Yam(N)$. Induction gives the same equality with
$H_g$ in place of $H_1$ (Lemma~\ref{yamabe}). Thus connected
sum with $H_g$ preserves the negative Yamabe invariants of the
examples in \cite{PM,EY}, and Proposition~\ref{cancel}
distinguishes the smoothings within each family.

Section~6 concerns the real Cartwright--Steger quotient $Y$.
Akhmedov and Yeung \cite[Question~9.3]{AY} ask whether surgery
on a circle representing an Albanese generator of
$\pi_1(Y)\cong\Z$ gives the standard $\CP$. Stipsicz and Szab\'o
proved that $Y$ is homeomorphic to $\CP\#H_1$ and announced a
diffeomorphism \cite[Theorem~1.1(b) and Remark~1.3]{SS}. The
announced diffeomorphism would give an affirmative answer, since
surgery on a circle representing a generator of $\pi_1(\CP\#H_1)$
gives $\CP$ for either framing (Proposition~\ref{cancel}).

The two normal framings in $Y$ give manifolds $Z_0$ and $Z_1$
homeomorphic to $\CP$ and related by a Gluck twist along the
belt sphere \cite[Propositions~6.4 and~6.6]{AY}. The diffeomorphism
$Z_0\cong Z_1$ follows from \cite[Theorem~1.1]{AkY}. Since surgery
on the belt sphere recovers $Y$, a finer question is whether a
diffeomorphism $Z_0\to Z_1$ can be chosen to identify the
parametrized tubular neighborhoods of the belt spheres.
Theorem~\ref{framings} gives an orientation-preserving
diffeomorphism restricting to the identity on $D^2\times S^2$.
The proof constructs a loop of embeddings of the surgery circle.
The resulting map $F:T^2\to Y$ satisfies
$\langle w_2(Y),F_*[T^2]\rangle=1$, so transport around the
loop interchanges the two normal framings.

Surgery on the same circle in $Y\#(-X_i)$ with the first
framing gives $Z_0\#(-X_i)$. If
$\dim V(X_i)\geq2$, Theorem~\ref{definite} implies that
$Z_0\#(-X_i)$ is an exotic smoothing of $\CP$, whether or not
$Z_0$ is diffeomorphic to $\CP$. By Proposition~\ref{cancel},
$Y\#(-X_i)$ must then be an exotic smoothing of $\CP\#H_1$.

\section{Connected sums with definite intersection form}
\label{sec: connected sums}

Write $C_0=S^4$ and denote the orientation reversal of $X$ by $-X$.
Let $\Las(X)$ be the ordinary rational $\mathfrak{gl}_2$ skein
lasagna module with empty boundary link. Appendix~\ref{app:skein-lasagna}
defines the summand $\Las^{h,q}(X;\alpha)$ in homological degree $h$,
quantum degree $q$, and homology class $\alpha\in H_2(X;\Z)$. Set
\[
 V(X)=\Las^{0,0}(X;0),\qquad
 \Las^{h,*}(X;\alpha)=\bigoplus_q\Las^{h,q}(X;\alpha),
\]
and denote the empty filling by $e_X\in V(X)$. Dimensions of ordinary skein
lasagna modules are taken over $\Q$. Ren and Willis showed that, for a homotopy sphere
$\Sigma$, the diffeomorphism $\Sigma\#(-C_k)\cong -C_k$ implies
that $\Las(\Sigma)$ is one-dimensional and concentrated in
tridegree $(0,0,0)$ \cite[Proposition~6.17]{RW}. The following theorem allows
an arbitrary oriented smoothing $W$ of $C_k$ in the hypothesis
$W\#(-\Sigma)\cong C_k$. In negative homological degrees the theorem
gives a finiteness statement in place of vanishing.

\begin{theorem}\label{definite}
Let $W$ be an oriented smoothing of $C_k$, $k\ge1$, and\/ $\Sigma$ an oriented
homotopy four-sphere. If a diffeomorphism $W\#(-\Sigma)\to C_k$ exists, then
\[
 \Las^{h,*}(\Sigma;0)=0\quad(h>0),\qquad
 \Las^{0,*}(\Sigma;0)=\Q e_\Sigma,\qquad e_\Sigma\ne0.
\]
Moreover, $\bigoplus_{h\ge h_0}\Las^{h,*}(\Sigma;0)$ is finite-dimensional
for every integer $h_0$. In particular, $W\#(-\Sigma)$ is exotic if
$\dim V(\Sigma)\ge2$ or if some homogeneous summand of $\Las(\Sigma)$
is infinite-dimensional.
\end{theorem}

\begin{proof}
As in the introduction, $W\#(-\Sigma)$ is orientation-preservingly
homeomorphic to $C_k$. Since
$\sigma(W\#(-\Sigma))=\sigma(C_k)=k>0$, every diffeomorphism
$W\#(-\Sigma)\to C_k$ preserves orientation and gives
$(-W)\#\Sigma\cong -C_k$ upon reversing both orientations.

Under the direct sum decomposition of $H_2(-C_k;\Z)$, the total
class is zero precisely when the class in every summand is zero.
The connected-sum formula in Appendix~\ref{app:skein-lasagna} gives
\[
 \bigoplus_h\Las^{h,*}(-C_k;0)
 \cong
 \Big(\bigoplus_h\Las^{h,*}(\CPb;0)\Big)^{\otimes k}.
\]
A tensor of homological degrees $h_1,\ldots,h_k$ has total
homological degree $h_1+\cdots+h_k$. The class-zero calculation
for $\CPb$ in Appendix~\ref{app:skein-lasagna} gives $h_i\leq0$
and $\Las^{0,*}(\CPb;0)=\Q e_{\CPb}$ with $e_{\CPb}\ne0$. Total
degree zero therefore requires degree zero in every factor.
The connected-sum map sends $e_{\CPb}^{\otimes k}$ to $e_{-C_k}$,
so
\[
 \Las^{h,*}(-C_k;0)=0\quad(h>0),\qquad
 \Las^{0,*}(-C_k;0)=V(-C_k)=\Q e_{-C_k},\quad e_{-C_k}\ne0.
\]
For total degree at least $h_0$, the inequalities $h_i\leq0$
give $h_i\geq h_0$ for every $i$. Thus the part of $\Las(-C_k)$
in class zero and homological degrees at least $h_0$ is
contained in the finite-dimensional space
\[
 \Big(\bigoplus_{h\geq h_0}\Las^{h,*}(\CPb;0)\Big)^{\otimes k}
\]
under the connected-sum identification.

Let $f:(-W)\#\Sigma\to -C_k$ be the diffeomorphism obtained by
reversing orientations. Under the connected-sum identification,
$f_*(e_{-W}\otimes e_\Sigma)=e_{-C_k}\ne0$. In particular,
$e_{-W}\ne0$ and $e_\Sigma\ne0$. The tensoring argument in
Appendix~\ref{app:skein-lasagna} now gives the injection
\[
 \Las(\Sigma)\longrightarrow\Las(-C_k),\qquad
 a\longmapsto f_*(e_{-W}\otimes a).
\]
The map preserves $h$ and $q$. Since $H_2(\Sigma;\Z)=0$ and
$e_{-W}$ has class zero, the image lies in class zero. The
vanishing in positive degrees, the description of degree zero,
and the finiteness assertion follow from the corresponding
statements for $-C_k$.
\end{proof}

The proof of the next theorem adapts the
connected-sum argument in the proof of
Theorem~\ref{definite} to the skein lasagna
module defined in \cite{OL}.
Let $\mathcal L(W)$ denote the complex skein
lasagna module of $W$ defined using the Khovanov
cobordism maps with the sign conventions of
\cite{OL}, and let $e_W^{\mathrm s}$ denote the
empty filling class in $\mathcal L(W)$.
Appendix~\ref{app:signed} establishes the properties
of $\mathcal L(W)$ needed in the proof.

\begin{theorem}\label{thm:paired-tori}
Let $\Sigma$ be the capped homotopy four-sphere of \cite{OL},
with the orientation specified in
Section~{\rm \ref{app:lean}}. Then $\CP\#(-\Sigma)$ is an
exotic smoothing of $\CP$ and admits no symplectic form in
either orientation.
\end{theorem}

\begin{proof}
The homeomorphism follows from the argument in the introduction.
Let $\mathcal F$ be the marked pair of oppositely oriented
parallel tori in $\Sigma$, with no input balls. Choose the
connected-sum ball in $\Sigma$ disjoint from $\mathcal F$.
Since both $\CP\#(-\Sigma)$ and $\CP$ have signature $1$,
a diffeomorphism $\CP\#(-\Sigma)\to\CP$ would preserve orientation.
Reversing both orientations would then give an
orientation-preserving diffeomorphism
\[
 f:\CPb\#\Sigma\longrightarrow\CPb.
\]
The inequality proved in \cite[\emph{ExoticSphere},
lines~\leanlines{ExoticSphere}{47}{109}]{OL} is
\[
 [\mathcal F]\ne 4e_\Sigma^{\mathrm s}
 \quad\text{in }\mathcal L(\Sigma).
\]

Proposition~\ref{prop:signed-vacuum} gives $e_{\CPb}^{\mathrm s}\ne0$.
By Lemma~\ref{lem:signed-sum}, tensoring with $e_{\CPb}^{\mathrm s}$ and
applying $\Psi^{\mathrm s}$ gives an injection. Since $f_*$
is an isomorphism with inverse $(f^{-1})_*$, the composite
\[
 \mathcal L(\Sigma)\longrightarrow\mathcal L(\CPb),\qquad
 v\longmapsto f_*\bigl(\Psi^{\mathrm s}
       (e_{\CPb}^{\mathrm s}\otimes v)\bigr)
\]
is injective. The composite sends $e_\Sigma^{\mathrm s}$ to $e_{\CPb}^{\mathrm s}$
and $[\mathcal F]$ to the class of $f(\mathcal F)$, a pair of
disjoint framed tori in $\CPb$. By Proposition~\ref{prop:signed-tori},
$[f(\mathcal F)]=4e_{\CPb}^{\mathrm s}$. Thus the nonzero class
$[\mathcal F]-4e_\Sigma^{\mathrm s}$ maps to zero, a contradiction.

Choose the connected-sum ball in $\CP$ disjoint from a
projective line. The projective line gives a smoothly
embedded sphere of square $+1$ in $\CP\#(-\Sigma)$ and
hence represents a nonzero rational homology class.
Suppose $\CP\#(-\Sigma)$ admits a symplectic form inducing
the given orientation. Since $b_2^+=1$ and $b_1=b_2^-=0$,
\cite[Proposition~3.4]{Ham} implies that $\CP\#(-\Sigma)$
is diffeomorphic to a rational surface. The only rational
surface with $b_2=1$ is the standard $\CP$, contradicting
exoticity. In the reversed orientation, $b_2^+=0$ excludes
a symplectic form.
\end{proof}

The signed skein lasagna argument in the proof of
Theorem~\ref{thm:paired-tori} also gives the
following result.

\begin{corollary}\label{cor:no-inverse}
Let $\Sigma$ be the homotopy four-sphere of
Theorem~{\rm\ref{thm:paired-tori}}.
Then $\Sigma$ has no connected-sum inverse among
oriented smooth homotopy four-spheres.
In particular, $\#^d\Sigma$ is an exotic four-sphere
for every $d\geq1$.
\end{corollary}

\begin{proof}
Suppose that $\Sigma'\#\Sigma\cong S^4$ for some
oriented smooth homotopy four-sphere $\Sigma'$.
Let $W=\CPb\#\Sigma'$. Then there is an
orientation-preserving diffeomorphism
\[
 f:W\#\Sigma\longrightarrow\CPb.
\]
By Proposition~\ref{prop:signed-vacuum} and
Lemma~\ref{lem:signed-sum},
\[
 0\ne e_{W\#\Sigma}^{\mathrm s}
 =\Psi^{\mathrm s}
 (e_W^{\mathrm s}\otimes e_\Sigma^{\mathrm s}).
\]
Consequently, $e_W^{\mathrm s}\ne0$.

The injectivity argument in the proof of
Theorem~\ref{thm:paired-tori} now applies with
$W$ in place of the first summand $\CPb$.
The resulting injection
$\mathcal L(\Sigma)\to\mathcal L(\CPb)$ sends
the nonzero class $[\mathcal F]-4e_\Sigma^{\mathrm s}$
to $[f(\mathcal F)]-4e_{\CPb}^{\mathrm s}=0$
by Proposition~\ref{prop:signed-tori},
a contradiction.
Finally, if $\#^d\Sigma$ were diffeomorphic to
$S^4$, then $\#^{d-1}\Sigma$ would be a
connected-sum inverse of $\Sigma$, with
$\#^0\Sigma=S^4$.
\end{proof}

The following consequence of Theorem~\ref{thm:paired-tori}
gives a negative answer to Problem~4.10(a) in the K3
problem list \cite{BKR}.

\begin{corollary}\label{cor:gluck-ball}
Let $\Sigma$ be the homotopy four-sphere of
Theorem~{\rm\ref{thm:paired-tori}}, and let
$D^4\subset-\Sigma$ be a smooth coordinate ball.
The homotopy four-ball
\[
 B=(-\Sigma)\setminus\operatorname{int}D^4
\]
cannot be obtained by a Gluck twist along a smoothly
embedded two-sphere in the interior of $B^4$.
\end{corollary}

\begin{proof}
Suppose a Gluck twist along a smoothly embedded
two-sphere $S\subset\operatorname{int}B^4$ produces
a four-manifold diffeomorphic to $B$.
Choose the orientation of $B^4$ so that the
diffeomorphism preserves orientation.
Embed $B^4$ orientation-preservingly in $\CP$
disjoint from a projective line.
Performing the same Gluck twist along $S$ in $\CP$
replaces $B^4$ by $B$ and hence produces
$\CP\#(-\Sigma)$, since any two orientation-reversing
diffeomorphisms of $S^3$ are isotopic by Cerf's
theorem \cite{C}.

The exterior of $S$ contains a closed tubular
neighborhood of the projective line, a simply connected
disk bundle with intersection form $\langle 1\rangle$.
By Akbulut and Yasui \cite[Corollary~1.3]{AkY},
the Gluck twist along $S$ preserves the
diffeomorphism type of $\CP$.
Thus $\CP\#(-\Sigma)$ is diffeomorphic to $\CP$,
contradicting Theorem~\ref{thm:paired-tori}.
\end{proof}

For a closed oriented smooth four-manifold $W$, let
$g_W(A)$ denote the minimum genus of a connected,
closed, smoothly embedded oriented surface representing
$A\in H_2(W;\Z)$.
The following corollary gives a negative answer to
Problem~4.12(a) of \cite{BKR} with $b_2=1$ and
addresses the smooth part of Problem~4.44(b) of
\cite{BKR} by computing the genus function of an
exotic projective plane.

\begin{corollary}\label{cor:genus-function}
Let $\Sigma$ be the homotopy four-sphere of
Theorem~{\rm\ref{thm:paired-tori}}, and let
$X=\CP\#(-\Sigma)$.
Then $X$ and $\CP$ are homeomorphic but not
diffeomorphic, and every homeomorphism
$f:X\to\CP$ preserves the genus function.
More precisely, if $H\in H_2(X;\Z)$ is the class
of a projective line in the $\CP$ summand, then
\[
 g_X(dH)=g_{\CP}(f_*(dH))=
 \begin{cases}
  0 & \text{if } d=0,\\[3pt]
  \dfrac{(|d|-1)(|d|-2)}{2} & \text{if } d\ne0
 \end{cases}
 \qquad (d\in\Z).
\]
\end{corollary}

\begin{proof}
By Theorem~\ref{thm:paired-tori}, $X$ is an
exotic smoothing of $\CP$.
Since $H$ generates $H_2(X;\Z)$, the class $f_*(H)$
is the class of a projective line up to sign.
Reversing the orientation of a surface preserves
the genus, so it suffices to consider $d\geq0$.
The zero class is represented by a sphere in a
coordinate ball in either manifold.

For $d\geq1$, Strle's genus bound for rational
homology projective planes
\cite[Theorem~10.1 and the subsequent Remark~(b)]{Strle}
gives
\[
 g_X(dH)\geq\frac{(d-1)(d-2)}{2}.
\]
A smooth complex plane curve of degree $d$ realizes
the minimum genus $(d-1)(d-2)/2$ in $\CP$.
An ambient isotopy moves the curve off the ball
removed in forming the connected sum.
The resulting surface in the punctured $\CP$
summand represents $dH$ in $X$ and attains
Strle's lower bound.
\end{proof}

\medskip
The following description of the satellite family $(X_i)$
identifies the torus used in each $X_i$ and specifies the
sequence for the connected-sum separation theorem
\cite[Theorem~1.3]{M}.
The starting bundle in \cite[Section~2.1]{O} admits a braided
multisection description. Let $Q=\Sigma_{0,3}$ be a pair of pants
with based loops $B,C,A$ going positively around the omitted
disks and chosen so that $BCA=1$. Choose
a disk $D\subset S^2$ with distinct interior points $p,q,y$
and a point $z\in S^2\setminus D$.
Write $\operatorname{Conf}_3(\operatorname{int}D)$ for the unordered
configuration space of three points in $\operatorname{int}D$.
Since $Q$ retracts onto a bouquet of two circles, choose a smooth
map $u:Q\to\operatorname{Conf}_3(\operatorname{int}D)$ with braid
monodromy $\rho$ given by
\[
  \rho(B)=\sigma_1,\qquad
  \rho(C)=\sigma_2^2,\qquad
  \rho(A)=(\sigma_1\sigma_2^2)^{-1}.
\]
Here $\sigma_1$ is the positive half-twist exchanging $p$ and $q$,
and $\sigma_2^2$ is the positive full twist on $q$ and $y$.
The associated multisection is
\[
  F_\rho
  =
  \{(b,w)\in Q\times D : w\in u(b)\}
  \sqcup (Q\times\{z\}).
\]
The part of $F_\rho$ in $Q\times D$ is the pullback under $u$
of the tautological three-sheeted cover of
$\operatorname{Conf}_3(\operatorname{int}D)$, as in
\cite[Section~2]{APYbraids}.  The full twist on $q$ and $y$ is a Dehn twist
about a curve enclosing $q$ and $y$, as in
\cite[Section~5, Lemma~5.1]{AkhStein}.

The action on the four sheets is generated by the transposition $(p\; q)$. Thus $F_\rho$
consists of a connected double multisection and the two sections
corresponding to $y$ and $z$. The double multisection has one boundary
component over each of $A$ and $B$ and two over $C$. The Euler
characteristic is $2\chi(Q)=-2$, so the double multisection is a four-holed sphere. Removing
the normal disks of $F_\rho$ fiberwise gives the bundle with
four-holed-sphere fiber
\[
  U_\rho=(Q\times S^2)\setminus\operatorname{int}\nu F_\rho,
\]
as in the description of multisection complements in
\cite[proof of Theorem~7.1]{AkhQuad}.
The authors thank Selman Akbulut for pointing out the similarities between the
braid monodromy in \cite[Section~2.1]{O} and the first author's
braided multisection constructions \cite{AkhQuad,AkhStein}.

Represent a knot $K\subset S^3$ by a properly embedded arc in
$B^3$. Joining the endpoints by an arc in $\partial B^3$
recovers $K$ up to isotopy. 
Take two parallel strands in a zero-framed tubular neighborhood
of the knotted arc. Let $H(K)$ be the compact three-manifold
obtained from $B^3$ by removing the interiors, relative to
$B^3$, of disjoint tubular neighborhoods of the
two strands.
The part of $\partial H(K)$ coming from $\partial B^3$ is a sphere with
four holes, one for each strand endpoint. The two annuli along
the strands join the four boundary circles in pairs, so
$\partial H(K)$ is a closed surface of genus two. The
\emph{knot bar} associated to $K$ is the four-manifold
$S^1\times H(K)$ with the boundary marking described in
\cite[Section~2.4]{O}.

We use the seam labels and rotating-disk collar coordinates of
\cite[Section~2.1]{O}. Let $x_0$ and $x_7$ denote the classes
of the oriented regular fibers of seams $0$ and $7$ on the
common corner torus at $q$. Filling the corner with meridian
$x_7+2x_0$ gives the four-manifold $O$.
Attach to $O$ the knot bars $S^1\times H(K_0)$ and
$S^1\times H(K_1)$ along seam pairs $03$ and $12$, respectively.
Attach the product bar along seam pair $45$ and the cable bar
along seam pair $67$. Use the peripheral identifications of
\cite[Section~2.2 and Table~2]{O}.
In the boundary of the resulting exterior $W(K_0,K_1)$, the
four circuits of \cite[(2.3)]{O} give four trivial torus bundles
$T_j^2\times S^1$, $0\leq j\leq3$. In the trivializations of
\cite[Section~2.2]{O}, let $m_j=\{*\}\times S^1$.
Attach $T_j^2\times D^2$ to each component with meridian
$m_j$ to obtain $X(K_0,K_1)$.
By \cite[Proposition~2.3]{O}, the meridians can be based so as
to form a free basis of $\pi_1(W(K_0,K_1))$, and $X(K_0,K_1)$
is a homotopy four-sphere.

For a prime $p\geq5$, let $K(p)$ denote the satellite knot of
\cite[Section~3.1]{O} with companion $T(2,p)$.
Let $(p_{i1},p_{i2})$ be the sequence
of prime pairs constructed in \cite[Section~5.1]{M} using
\cite[Proposition~3.3]{O}. Let
\[
 X_i=X(K(p_{i1}),K(p_{i2})).
\]
For $j=1,2$, choose the reference prime $p_j^*$ and the
auxiliary point on the corresponding double-twist knot
character curve as in the proof of \cite[Proposition~3.3]{O}.
Let $a_j$ be the order of an eigenvalue of the matrix representing
the preferred longitude of the crossing circle at the corresponding auxiliary point
\cite[Section~3.2]{O}. By construction, $a_j$ is finite and
coprime to $p_j^*$. Choose a single odd prime $\ell$ of good
reduction outside the finite sets specified in
\cite[Section~5.1]{M}. Require also that $\ell\nmid a_1a_2$ and
that $\ell$ exceed the degree of the normal closure of the fixed
ground number field in the construction of the prime pairs. The Chinese remainder
theorem and Dirichlet's theorem on primes in arithmetic
progressions give mutually distinct primes $p_{ij}$ satisfying
\[
 p_{ij}\equiv p_j^*\pmod{a_j},\qquad
 p_{ij}\equiv 1\pmod{\ell^i}.
\]
The first congruence preserves the character equations at the
auxiliary points. The second congruence gives $v_\ell(p_{ij}-1)\geq i$,
where $v_\ell$ denotes the $\ell$-adic valuation.

Omit a finite initial segment as in \cite[Section~5.1]{M}.
Two announced results apply to the remaining sequence $(X_i)$. The first result is the rational linear
independence in $V(X_i)$ of the fillings formed by $j$ parallel
torus pairs, $j\geq0$, including the empty filling for $j=0$
\cite[Theorem~1.1(1)]{O}. The second result asserts that two connected
sums of the $X_i$ with disjoint sets of summand indices have
distinct oriented diffeomorphism types whenever at least one sum
is nonempty \cite[Theorem~1.3]{M}. Repetitions within either sum
are allowed. Only the first assertion is used in the proof of
Corollary~\ref{cor:exotic-definite}. The unmarked comparison
also uses the constructions entering the proofs in
\cite{O,OG,M}.

The manifold $X(K_0,K_1)$ can also be obtained by replacing two
torus neighborhoods in the straight-strand sphere $X(U,U)$,
where $U$ denotes the unknot. 
Let $E(K)$ denote the complement in $S^3$ of an open tubular
neighborhood of $K$. Take a thick tube around the knotted arc
containing both strand neighborhoods. A transverse disk of the
thick tube meets $H(K)$ in a disk with two holes. The part of
$H(K)$ outside the thick tube is the exterior of the knotted
arc for $K$ in $B^3$. Closing the arc adds a product collar along the
annulus on $\partial B^3$ between the two end disks of the tube.
After rounding corners, the arc exterior is therefore
diffeomorphic to $E(K)$. Shrinking the arc exterior along a
boundary collar places a copy of $E(K)$ in the interior of $H(K)$.
Since $E(U)$ is a solid torus, each of the bars at $03$ and
$12$ in $X(U,U)$ contains an interior copy of
$S^1\times E(U)\cong T^2\times D^2$. Remove the two interior copies
and glue in $S^1\times E(K_0)$ at $03$ and $S^1\times E(K_1)$
at $12$. Each gluing uses the identity on the $S^1$ factor
and identifies the meridian $\mu_{K_j}$ and preferred longitude
$\lambda_{K_j}$ with $\mu_U$ and $\lambda_U$, respectively.
In the boundary marking of \cite[Section~2.4]{O}, the two self
circles are meridians of the two strands. The external circle
is determined by a spanning arc. The closure of the arc in the zero
framing is the preferred longitude. Thus the peripheral identifications
preserve the genus-two boundary markings used to attach the
bars to $O$. The resulting closed manifold is $X(K_0,K_1)$
\cite[Section~2.4]{O}, \cite[Section~3.2]{M}.

Let $T_i$ be the core torus of the cap on polygon $0$ in the
sphere $X_i$ of \cite[Theorem~1.2]{O}. Use the product normal framing of
$T_i$ from the cap. The framing of $-T_i$ reverses one normal vector.
Write $E_i=\CP\#(-X_i)$.

\begin{corollary}\label{cor:exotic-definite}
Assume the closed-module calculation for the spheres $X_i$ in
\cite[Theorems~1.1(1) and~1.2]{O}. For $k\ge1$, choose any indices
$i_1,\ldots,i_k$, with repetitions allowed, and let
$E_{i_1,\ldots,i_k}=E_{i_1}\#\cdots\#E_{i_k}$.
Then $E_{i_1,\ldots,i_k}$ is an exotic smoothing of $C_k=\#^k\CP$. Moreover,
for every $\ell\ge0$ and every oriented smoothing $W$ of $C_\ell$, the sum
$E_{i_1,\ldots,i_k}\#W$ is an exotic smoothing of $C_{k+\ell}$, admits no
symplectic form in either orientation, and cannot be obtained from
$C_{k+\ell}$ by a sequence of Gluck twists. For the standard smoothing
$W=C_\ell$,
\[
 \dim V\bigl(-(E_{i_1,\ldots,i_k}\#C_\ell)\bigr)=\infty.
\]
\end{corollary}

\begin{proof}
For every $j\geq0$, the filling consisting of $j$ oppositely
oriented parallel pairs of $T_i$ has no input balls, Euler
characteristic zero and total homology class zero. 
The grading formula in Appendix~\ref{app:skein-lasagna} gives
tridegree $(h,q,\alpha)=(0,0,0)$. Thus each
filling represents a class in $V(X_i)=\Las^{0,0}(X_i;0)$.
For $j=0$, the filling is empty and represents $e_{X_i}$.
The assumed rational skein lasagna calculation
\cite[Theorem~1.1(1)]{O} gives linear independence of the
classes indexed by $j\geq0$.
In particular, $\dim V(X_i)=\infty$ and
$e_{X_i}\ne0$. Since
\[
 -(E_{i_1,\ldots,i_k}\#C_\ell)\cong(-C_{k+\ell})\#X_{i_1}\#\cdots\#X_{i_k},
\]
tensoring with the nonzero empty fillings of $-C_{k+\ell}$ and of
the other sphere summands gives an injection
$V(X_{i_1})\to V(-(E_{i_1,\ldots,i_k}\#C_\ell))$
by Appendix~\ref{app:skein-lasagna}.

For an arbitrary oriented smoothing $W$ of $C_\ell$, separate the
summand $-X_{i_1}$ in $E_{i_1,\ldots,i_k}\#W$. The remaining connected
sum is an oriented smoothing of $C_{k+\ell}$ by the connected-sum
argument in the introduction. Since $\dim V(X_{i_1})=\infty$,
Theorem~\ref{definite} shows that $E_{i_1,\ldots,i_k}\#W$ is exotic.

The projective line in the first $\CP$ summand gives a smoothly
embedded sphere of square $+1$ in $E_{i_1,\ldots,i_k}\#W$ and
hence represents a nonzero rational homology class.
If $k+\ell=1$, the argument in the proof of
Theorem~\ref{thm:paired-tori} excludes a symplectic form
in either orientation.

Suppose $b_2^+=k+\ell>1$ and $E_{i_1,\ldots,i_k}\#W$ admits
a symplectic form inducing the given orientation. Taubes's
nonvanishing theorem \cite[Main Theorem]{Ta} gives a nonzero
Seiberg--Witten invariant. By \cite[Proposition~3.3]{Ham},
every smoothly embedded sphere representing a nonzero
rational homology class must then have negative square,
contradicting the existence of the projective line.
In the reversed orientation, $b_2^+=0$ excludes a symplectic
form.

For each Gluck twist, take the connected sum with an additional $\CP$
along a ball in the complement of the twisting sphere. The complement
contains a simply connected punctured $\CP$ with odd intersection form.
By \cite[Corollary~1.3]{AkY}, each twist preserves the stabilized
diffeomorphism type. Thus a sequence of Gluck twists on $C_{k+\ell}$
followed by connected sum with $\CP$ yields a manifold diffeomorphic to
$C_{k+\ell+1}$. Since $W\#\CP$ is an oriented smoothing of $C_{\ell+1}$,
the preceding argument proves that $E_{i_1,\ldots,i_k}\#(W\#\CP)$ is
exotic. Hence no sequence of Gluck twists on $C_{k+\ell}$ gives
$E_{i_1,\ldots,i_k}\#W$.
\end{proof}

For any oriented smoothing $W$ of $C_\ell$, $\ell\geq0$, the
exoticity of $E_{i_1,\ldots,i_k}\#W$ already follows from
$\dim V(X_{i_j})\geq2$ for a single $j$. Indeed, after separating
$-X_{i_j}$, the remaining sum is an oriented smoothing of
$C_{k+\ell}$, so Theorem~\ref{definite} applies. If the empty
filling and the single paired filling are linearly independent
in every $V(X_{i_j})$, tensoring the resulting two-dimensional spans
with $\Q e_{-C_{k+\ell}}$ gives
\[
 \dim V\bigl(-(E_{i_1,\ldots,i_k}\#C_\ell)\bigr)
 \geq 2^k > \dim V(-C_{k+\ell})=1.
\]

Fix $k\geq1$. The following condition suffices to distinguish
infinitely many smoothings of $C_k$ by graded dimensions.
Let $H$ be an oriented smooth homotopy four-sphere. Suppose that
\[
 \dim_{\Q}\bigg(\bigoplus_{h\geq h_0}\Las^{h,*}(H;0)\bigg)<\infty
 \qquad\text{for every }h_0\in\Z
\]
and that the homological dimension series of $H$ satisfies
\[
 F(t)=\sum_{h\in\Z}
 \bigg(\sum_{q\in\Z}\dim_{\Q}\Las^{h,q}(H;0)\bigg)t^h
 \notin\{0,1\}.
\]
For example, $1<\dim\Las(H)<\infty$ suffices. Then the manifolds
$C_k\#(\#^n(-H))$, $n\geq0$, are pairwise nondiffeomorphic,
where $n=0$ gives $C_k$. Indeed, the orientation reversals
$(-C_k)\#(\#^n H)$ have class-zero series
\[
 B_k(t)F(t)^n
\]
by the connected-sum formula in Appendix~\ref{app:skein-lasagna},
where $B_k(t)$ is the nonzero class-zero series for $-C_k$.

The finiteness of the class-zero series $B_k(t)$ in homological
degrees above any fixed cutoff follows from
\cite[Proposition~6.16]{RW} and the connected-sum formula in
Appendix~\ref{app:skein-lasagna}. For $F(t)$, the corresponding
finiteness is the stated hypothesis on $H$ in the previous paragraph. Hence both series
have finite coefficients and exponents bounded above, so
each coefficient of $B_k(t)F(t)^n$ is a finite sum.

Both series $B_k(t)$ and $F(t)$ belong to the field $\Q((t^{-1}))$. Since the
signature of $(-C_k)\#(\#^n H)$ is $-k\ne0$, a diffeomorphism
between two such sums preserves both the orientation and
the zero homology class. Equality of the class-zero series of the sums and cancellation
of $B_k(t)$ therefore give $F(t)^n=F(t)^m$. If the highest
exponent of $F(t)$ is nonzero, comparison of highest exponents
gives $n=m$. If the highest exponent is zero and the constant
coefficient is greater than one, comparison of constant
coefficients gives $n=m$. In the remaining case the leading
term of $F(t)$ is $1$. Let $at^{-d}$ be the leading term of
$F(t)-1$, with $a\ne0$ and $d>0$. The coefficients of $t^{-d}$
in $F(t)^n$ and $F(t)^m$ are $na$ and $ma$, respectively,
so again $n=m$. Under \cite[Theorem~1.1(1)]{O}, each $V(X_i)$
is infinite-dimensional. Thus no $X_i$ satisfies
the finiteness hypothesis.

\Needspace{17\baselineskip}
To distinguish sums with disjoint sets of indices, retain
the action of the boundary of a puncture and use the comparison
with several colors.
For a finite list $I=(i_1,\ldots,i_s)$, set
\[
 X_I=X_{i_1}\#\cdots\#X_{i_s},\qquad
 \operatorname{supp}(I)=\{i_1,\ldots,i_s\}.
\]
Let $X_\varnothing=S^4$ and $\operatorname{supp}(\varnothing)=\varnothing$.
Use the sequence chosen above, after the finite initial omission
of \cite[Section~5.1]{M}.

\begin{theorem}\label{thm:unmarked}
Assume the signed gluing, integral coefficient and simultaneous
comparison results of \cite[Sections~1--3 and~6]{OG} and the
prime selection, solid-torus and profile results of
\cite[Sections~3--6, 8 and~14--15]{O}. Assume also the
results stated in Parts~I--III of \cite[Section~5.1]{M},
the finite multiplicities lemma \cite[Lemma~5.1]{M} and
the punctured-sum formula of \cite[Section~6.1]{M}.
Fix $k\geq1$. If $I,J$ have disjoint supports and at least one
list is nonempty, then
\[
 C_k\#(-X_I)\quad\text{and}\quad C_k\#(-X_J)
\]
are nondiffeomorphic, even after
forgetting orientation. Repetitions within each list are allowed.
For every nonempty list $I$, the manifold $C_k\#(-X_I)$
is an exotic smoothing of $C_k$ and admits no symplectic
form in either orientation.
In particular, for every fixed $s\geq1$ the manifolds
$C_k\#(-(\#^s X_i))$ are pairwise nondiffeomorphic
nonsymplectic exotic smoothings of $C_k$.
\end{theorem}

The proof is given in Appendix~\ref{app:unmarked}. The case
$J=\varnothing$ gives the comparison with the standard smoothing. Taking
$s=1$ gives the family $C_k\#(-X_i)$, whereas $s=k$ gives
$\#^k E_i$. The ordinary calculation in
Corollary~\ref{cor:exotic-definite} suffices for exoticity of
both families. Pairwise distinction uses the compatibility of
the projection with changes of coefficients and collisions of
colors, in addition to separation for the spheres.

Under the hypotheses of Theorem~\ref{thm:unmarked}, no finite
sequence of Gluck twists relates the two manifolds in the
theorem. Indeed, a further connected sum with $\CP$ preserves
the diffeomorphism type across each twist by
\cite[Corollary~1.3]{AkY}, as in the proof of
Corollary~\ref{cor:exotic-definite}. The resulting diffeomorphism
would contradict Theorem~\ref{thm:unmarked} with $k+1$ in place
of $k$.

\section{Smoothings with marked spheres}

For $1\le r\le k$, let $D_r$ be the union of $r$ projective lines
in distinct summands of $C_k$. A smoothing of a topological pair
$(X,D)$ is a smooth pair orientation-preservingly homeomorphic to
$(X,D)$. Smoothings of oriented manifolds and pairs are considered
up to orientation-preserving diffeomorphism. The marked spheres
are unordered, unoriented and unparametrized. All
connected-sum balls are disjoint from the marked spheres.

Blowing down a marked projective line caps the exterior of the
line by a four-ball. Surgery on a marked fiber of an $S^2$-bundle
over $S^2$ caps the exterior of the fiber by $S^1\times D^3$.
The product gluing gives
\begin{equation}\label{boundary}
  (S^1\times D^3)\cup_{S^1\times S^2}(D^2\times S^2)
  =\partial(D^2\times D^3)\cong S^4
\end{equation}
after rounding corners.

Let $U$ be a compact connected oriented smooth four-manifold with
$\partial U\cong S^1\times S^2$, $\pi_1(U)=1$ and $\chi(U)=2$.
Let $\widehat U$ be the manifold obtained by capping $U$ with
$S^1\times D^3$. The inclusion of the boundary into the cap
induces an isomorphism on fundamental groups. Hence
$\pi_1(\widehat U)=1$ by the Seifert-Van Kampen theorem. The cap and the
common boundary have Euler characteristic zero, so
$\chi(\widehat U)=2$. Simple connectivity and Poincar\'e
duality give $H_1(\widehat U;\Z)=H_3(\widehat U;\Z)=0$.
By duality and the universal coefficient theorem,
$H_2(\widehat U;\Z)$ is free abelian of rank $\chi(\widehat U)-2=0$.
The Hurewicz and Whitehead theorems give a homotopy equivalence $\widehat U\simeq S^4$.

Every orientation-preserving diffeomorphism of $S^1\times S^2$
extends over $S^1\times D^3$ \cite[proof of Theorem~A]{LP}.
Composition with a reflection of the $S^1$ factor reduces the
orientation-reversing case to the orientation-preserving case.
Consequently, a diffeomorphism of exteriors extends to a
diffeomorphism of the capped manifolds with the same orientation sign.

Let $f_t$, $0\le t\le1$, be a free homotopy between two ordered
unions of embedded oriented circles in a smooth four-manifold.
For distinct source points $x,y$, the condition $f_t(x)=f_t(y)$
has codimension four, whereas the space of triples $(x,y,t)$ has
dimension three. Vanishing of the derivative along a source circle
also has codimension four, whereas the space of pairs $(x,t)$ has
dimension two. By transversality, a generic perturbation relative
to $f_0$ and $f_1$ avoids both conditions. The resulting isotopy
extends to an ambient isotopy.

In particular, a nullhomotopic embedded circle $\gamma$ in a
closed four-manifold $H$ is isotopic to a standard circle in a
coordinate ball. By \eqref{boundary}, the compact exterior of
the standard circle in the ball is a punctured $S^2\times D^2$.
Hence the compact exterior of $\gamma$ in $H$ is diffeomorphic
to $(S^2\times D^2)\#H$.

\begin{theorem}\label{recover}
For $1\le r\le k$, blowing down $D_r$ induces a bijection from the
smoothings of $(C_k,D_r)$ to the smoothings of $C_{k-r}$.
For either oriented $S^2$-bundle $M$ over $S^2$ with a marked
fiber $F$, surgery on $F$ induces a bijection from the smoothings
of $(M,F)$ to the smoothings of $S^4$.
\end{theorem}

\begin{proof}
In a smoothing of $(C_k,D_r)$, remove the interiors of the normal
disk bundles of the $r$ marked spheres and cap the resulting
$S^3$ boundary components by four-balls. Denote the capped
manifold by $W$. The disk bundles, the four-balls and the common
boundary components are simply connected. Hence $\pi_1(W)=1$
by the Seifert-Van Kampen theorem. The intersection form of $W$ is the
orthogonal complement of the $r$ marked classes of square $+1$
and is therefore isomorphic to $\langle1\rangle^{\oplus(k-r)}$.
Since $W$ is smooth, the Kirby--Siebenmann invariant vanishes.
Freedman's theorem gives a homeomorphism $W\to C_{k-r}$,
including the case $k=r$, with $C_0=S^4$ \cite{F}.

By Cerf's theorem, the smooth type of $W$ is independent of the
boundary identifications, and diffeomorphisms of pairs extend over
the four-ball caps \cite{C}. Conversely, taking the connected sum
of a smoothing $W$ of $C_{k-r}$ with $r$ copies of
$(\CP,\mathbb{CP}^1)$ in disjoint coordinate balls restores the
marked spheres. Uniqueness up to isotopy of finite configurations
of coordinate balls and of tubular neighborhoods makes the inverse
well defined on diffeomorphism classes.

Let $(M',F')$ be a smoothing of $(M,F)$. Since $(F')^2=0$, a
closed tubular neighborhood of $F'$ is diffeomorphic to
$S^2\times D^2$. Radial projection in the punctured normal disks
defines a deformation retraction of $M'\setminus F'$ onto the
compact exterior $U$. A homeomorphism of pairs identifies
$M'\setminus F'$ with $M\setminus F$. The bundle $M\to S^2$ is
trivial over the complement of a point. Hence
$U\simeq S^2$, $\pi_1(U)=1$ and $\chi(U)=2$. Capping $U$ by
$S^1\times D^3$ gives a homotopy four-sphere $H$. The extension
of boundary diffeomorphisms over the cap makes surgery on $F'$
well defined on diffeomorphism classes of pairs.

The core circle of the cap is nullhomotopic in $H$. An ambient
isotopy carries the core to a standard circle in a coordinate ball
and shrinks the cap into the ball. In the local $S^4$
model, the compact exterior of the circle is $D^2\times S^2$ by
\eqref{boundary}. Reverse surgery attaches a second copy of
$D^2\times S^2$ by the map
\[
  (\theta,x)\longmapsto(\theta,R_\theta x),
  \qquad (\theta,x)\in S^1\times S^2,
\]
where the loop $R_\theta$ represents the framing class in
$\pi_1(SO(3))$. The resulting $S^2$-bundle over $S^2$ has the
belt sphere as a fiber. The constant loop gives the product bundle
with a section of square zero. For a full rotation about an axis,
the section at a pole has odd square since the normal clutching
map has degree $\pm1$.
The local surgery therefore expresses $M'$ as the connected sum
of $H$ with an $S^2$-bundle over $S^2$. Since $H_2(H;\Z)=0$,
the bundle has the same intersection form as $M'$, hence as $M$.
The parity of the form distinguishes the two bundles. Thus
$(M',F')\cong(M\#H,F)$.

Conversely, for every smooth homotopy four-sphere $H$, the pair
$(M\#H,F)$ is a smoothing of $(M,F)$. The exterior of a fiber
in $M$ is $D^2\times S^2$, so surgery on $F$ in $M\#H$ recovers
$H$ by \eqref{boundary}.
\end{proof}

Assume the separation theorem \cite[Theorem~1.3]{M} for the
sequence $(X_i)$ of Section~\ref{sec: connected sums}. For each
fixed $k\ge1$, the sums $\#^k X_i$ are pairwise nondiffeomorphic
as oriented manifolds. Blowing down $D_k$ in $(\#^k E_i,D_k)$
recovers $-(\#^k X_i)$. Hence the marked pairs $(\#^k E_i,D_k)$
are pairwise nondiffeomorphic as oriented pairs.
Under the stronger hypotheses of Theorem~\ref{thm:unmarked},
the ambient manifolds $\#^k E_i$ are pairwise
nondiffeomorphic.

For either oriented $S^2$-bundle $M$ over $S^2$, let $(M',F')$
be a smoothing of $(M,F)$. The marked sphere $F'$ has square
zero and represents a nonzero class in $H_2(M';\Q)$ since the
fiber $F$ meets a section transversely in a single point.
Suppose $M'$ admits a symplectic form inducing the bundle
orientation. Since $b_1(M')=0$ and $b_2^+(M')=b_2^-(M')=1$,
the existence of the square-zero sphere $F'$ implies by
\cite[Proposition~3.4]{Ham} that $M'$ is diffeomorphic to a
rational surface. Up to diffeomorphism, the only rational
surfaces with $b_2=2$ are
$S^2\times S^2$ and $\CP\#\CPb$, distinguished by the parity of
the intersection form. Thus $M'$ is diffeomorphic to the
standard bundle $M$.

Both standard bundles contain embedded spheres of positive and
negative square. In $S^2\times S^2$, let $a,b$ denote the factor
classes. The diagonal and the graph of a reflection represent
$a+b$ and $a-b$, respectively. Since $a^2=b^2=0$ and
$a\cdot b=1$, the self-intersection numbers are
$(a+b)^2=2$ and $(a-b)^2=-2$. In the twisted bundle, the pencil
of lines through the blown-up point of $\CP$ gives the ruling.
The exceptional sphere and the proper transform of a line
avoiding the point are disjoint sections of squares $-1$ and
$+1$, respectively.

Choose the connected-sum ball in $M$ disjoint from both spheres.
For the twisted bundle, blowing down the exceptional section in
$M\#(-X_i)$ gives $E_i$. Reversing the ambient
orientation changes the signs of both self-intersection numbers.
Thus $M$ and $M\#(-X_i)$ contain a sphere of positive square in
either orientation. By \cite[Theorem~1.4 and Example~3.2]{RW},
the ordinary skein lasagna modules of both manifolds vanish in
either orientation. Puncturing away from the two spheres preserves
the vanishing for every boundary link.

\begin{corollary}\label{compact}
Capping by $S^1\times D^3$ induces a bijection from the oriented
smoothings of $S^2\times D^2$ with unparametrized boundary to the
oriented smoothings of $S^4$. The inverse sends $\Sigma$ to
$(S^2\times D^2)\#\Sigma$. The same maps induce inverse bijections
on unoriented diffeomorphism classes.
\end{corollary}

\begin{proof}
Let $P=S^2\times D^2$ and let $W$ be an oriented smoothing of $P$.
Then $\pi_1(W)=1$ and $\chi(W)=2$. Moise's theorem \cite{Mo}
and uniqueness of smoothing for PL three-manifolds give
$\partial W\cong S^1\times S^2$.
Capping $W$ by $S^1\times D^3$ gives a homotopy four-sphere $H$.
Diffeomorphisms between smoothings of $P$ extend over the caps
with the same orientation sign.

Let $\gamma$ be the core circle of the cap attached to $W$.
The compact exterior of $\gamma$ in $H$ is $W$, since the cap
is a closed tubular neighborhood of $\gamma$. Form $S^4\#H$
using a ball in the interior of the $D^2\times S^2$ piece of
\eqref{boundary}. The resulting decomposition is
\[
  H\cong S^4\#H
  \cong (S^1\times D^3)\cup_{S^1\times S^2}
  \bigl((D^2\times S^2)\#H\bigr).
\]
Let $\gamma_0$ be the core circle of $S^1\times D^3$ in the
displayed decomposition. Since $\pi_1(H)=1$, the circles
$\gamma$ and $\gamma_0$ are freely homotopic and hence ambiently
isotopic by the general position argument preceding
Theorem~\ref{recover}. By uniqueness of tubular neighborhoods,
a further ambient isotopy carries the image of the original
cap onto the displayed $S^1\times D^3$. Since the boundary is
unparametrized, no matching of framings is required.
Restriction to the compact exteriors gives an
orientation-preserving diffeomorphism
$W\cong (D^2\times S^2)\#H\cong P\#H$.
Conversely, the displayed decomposition shows that capping
$P\#H$ by the product gluing recovers $H$.

Reflection in the $S^2$ factor gives an orientation-preserving
diffeomorphism $-P\cong P$. Consequently,
$-(P\#H)\cong P\#(-H)$ by an orientation-preserving diffeomorphism.
Both capping and connected sum with $P$ therefore descend to
unoriented diffeomorphism classes.
\end{proof}

\begin{corollary}\label{cor:marked-rank-two}
Assume the separation theorem \cite[Theorem~1.3]{M} for the
sequence $(X_i)$ of Section~{\rm \ref{sec: connected sums}}. For either
oriented $S^2$-bundle $M$ over $S^2$, let $F_i$ be a fiber in
the bundle summand of $M\#(-X_i)$ disjoint from the connected-sum
ball. The pairs $(M\#(-X_i),F_i)$ are pairwise nondiffeomorphic
as oriented pairs. The compact exteriors
$(S^2\times D^2)\#(-X_i)$ are pairwise nondiffeomorphic oriented
exotic smoothings of $S^2\times D^2$ with unparametrized boundary.
On a common infinite subsequence, both conclusions hold up to
arbitrary diffeomorphism.

For $M=S^2\times S^2$, the manifolds $M\#(-X_i)$ along a
further infinite subsequence are orientation-preservingly
diffeomorphic to a single smooth manifold $Y$ homeomorphic to
$S^2\times S^2$.
The images of the fibers in $Y$ can be oriented to represent
the same primitive class of square zero. The spheres are
topologically isotopic and have pairwise nondiffeomorphic compact
exteriors even up to orientation reversal. Each sphere
has a square-zero geometric dual. No pair of distinct spheres
admits a common square-zero geometric dual, even after independent
smooth isotopies.
\end{corollary}

\begin{proof}
The compact exterior of $F_i$ is $(S^2\times D^2)\#(-X_i)$.
Capping the exterior by $S^1\times D^3$ recovers $-X_i$
(Theorem~\ref{recover} and Corollary~\ref{compact}).
A diffeomorphism of marked pairs restricts to a diffeomorphism
of exteriors, and extension over the caps preserves the orientation
sign. By \cite[Theorem~1.3]{M}, the spheres $-X_i$ and the standard
sphere $S^4$ are pairwise nondiffeomorphic as oriented manifolds. A reflection of $S^4$
also excludes an orientation-reversing diffeomorphism
$-X_i\to S^4$. Thus the compact exteriors give infinitely many
exotic smoothings of $S^2\times D^2$ up to orientation-preserving
diffeomorphism.

Each unoriented diffeomorphism class contains at most two oriented
diffeomorphism classes. Hence an infinite subsequence of the
spheres $-X_i$ has pairwise distinct unoriented diffeomorphism
types. The corresponding compact exteriors and, for each choice
of bundle, the corresponding marked pairs remain pairwise
nondiffeomorphic without the orientation restriction.

Let $M=S^2\times S^2$. To identify the ambient manifolds
$M\#(-X_i)$, pass to a further infinite subsequence with
$(p_{i1},p_{i2})$ constant modulo $4$. In each knot bar,
the passage from the unknot $K(1)$ to $K(p)$ uses twists of
exponents
\[
  m=\frac{p-1}{2}\qquad\text{and}\qquad -4m
\]
about the two-strand braid axis and a small meridian of the
companion, respectively \cite[Section~3.1]{O}. The residue of
$p$ modulo $4$ determines the parity of $m$, and $-4m$ is even.
Thus corresponding twist coefficients in the two knot bars have
the same parity throughout the subsequence.

The axis and the meridian form a split unlink in $S^3$, since
the meridian lies in a ball disjoint from the unknotted axis.
Both circles have linking number zero with $K(1)$. For each
circle, choose a spanning disk disjoint from the other circle.
Tubing the disk along $K(1)$ removes pairs of intersection
points of opposite sign and gives an oriented surface disjoint
from the knot and the other circle. Similarly, $K(1)$ bounds a
Seifert surface disjoint from both circles. Remove a small ball
meeting $K(1)$ in a trivial arc and disjoint from both circles
and the two spanning surfaces. In the complementary ball, choose
the two zero-framed parallel strands sufficiently close to the
remaining arc to miss both surfaces. Thus the surgery circles
and the two spanning surfaces lie in the interior of $H(K(1))$.
Each twist is a Dehn surgery of
slope $\mu+n\lambda$ in the meridian--longitude basis of an
unknotted component. Since the unlink is split, any partial
sequence of twists preserves $S^3$. The Seifert surface for
$K(1)$ determines the preferred longitude at every stage,
so the parallel strands retain the zero framing and the
boundary marking is unchanged.
Likewise, after surgery on either circle, the surface bounded by the
remaining circle determines the preferred longitude of the remaining circle.
Thus every intermediate closed four-manifold is a homotopy
four-sphere by \cite[Proposition~2.3]{O}.

Fix three of the four twist coefficients in the two knot bars.
Let $C$ be the remaining surgery circle, with meridian $\mu$
and preferred longitude $\lambda$. After performing the three
fixed twists, remove $S^1\times\operatorname{int}\nu C$ from
the resulting closed four-manifold. The remaining boundary
is $S^1\times\partial\nu C\cong T^3$.
For a signed twist coefficient $n$, let $s=\mu+n\lambda$.
Let $N_n$ and $Z$ be the closed four-manifolds obtained by
gluing in $S^1\times(S^1\times D^2)$, keeping the first $S^1$
factor fixed and identifying the meridian of the solid torus
with $s$ and $\lambda$, respectively. The manifold $Z$ is
independent of $n$. The stabilized manifolds $N_n\#M$ and
$N_{n'}\#M$ can be compared by surgery on a fixed circle
in $Z$.

In a slice of the knot bar, the slopes $s$ and $\lambda$ have
geometric intersection number one. Choose product coordinates
on the filling solid torus of $N_n$ with meridian $s$ and
longitude $\lambda$. The product of the core circle with a
radius of the meridian disk is an annulus joining the core
to $\lambda$. Attaching the annulus to the surface bounded by
$\lambda$ gives a Seifert surface for the core in the slice.
The normal to the surface in the slice and the $S^1$ direction
of the knot bar frame the normal bundle of the surface in $N_n$.
Along the core, the inward normal in the annulus and the normal
to the annulus in the slice give a constant frame of the
meridian disk. Together with the $S^1$ direction, the two normal vectors
give the product framing of the core. The spin
structure of $N_n$ induces a spin structure on the normally
framed surface. Since the core is the sole boundary component
of the surface, the induced spin structure on the core is bounding.
The spin structure of $N_n$ therefore extends over the surgery
trace. Since $N_n$ is simply connected, the argument in the
proof of Theorem~\ref{recover} identifies the surgered manifold
with the connected sum of $N_n$ and an $S^2$-bundle over $S^2$.
The spin condition excludes the bundle with odd intersection form,
so surgery gives $N_n\#M$.

To express the same surgery in terms of $Z$, decompose the
$S^1$ factor of the knot bar into two arcs $I_+$ and $I_-$ with
common endpoints. Reserve a product collar of the common
boundary $T^3$ in each filling. In the remaining pieces,
let $D_s$ and $D_\lambda$ be disks with boundary
slopes $s$ and $\lambda$, respectively. The filling piece of
$N_n$ is $S^1\times\partial D_\lambda\times D_s$. Surgery on the
core circle over the midpoint of $I_+$ replaces
$I_+\times\partial D_\lambda\times D_s$ by
$\partial(I_+\times D_s)\times D_\lambda$. After reordering
the factors and rounding corners, the resulting piece is
\[
 (I_-\times\partial D_\lambda\times D_s)
 \ \cup\ (\partial I_+\times D_\lambda\times D_s)
 \ \cup\ (I_+\times D_\lambda\times\partial D_s).
\]
Since $\partial I_+=\partial I_-$, the first two terms form
$\partial(I_-\times D_\lambda)\times D_s$ up to reordering
the factors. Thus the same piece results from surgery on the
core circle over the midpoint of $I_-$ in the filling piece
$S^1\times D_\lambda\times\partial D_s$ of $Z$. The slope $s$
and the $S^1$ direction of the knot bar specify the framing.
The two descriptions agree in the product coordinates on the
outer boundary, so the identification extends by the identity
on the common exterior.

In the fixed $\lambda$-filling $Z$, use coordinates
$(z,w)\in D_\lambda\times S^1$ with longitude $s$. For $n'$,
the new longitude is $s'=\mu+n'\lambda=s+(n'-n)\lambda$.
The two parametrizations of the filling solid torus differ
by the map
\[
  (z,w)\longmapsto (w^{\,n'-n}z,w),
\]
a diffeomorphism fixing the core pointwise and taking the longitude $s$ to $s'$.
Along the core, the normal disk rotates $n'-n$ times while
the $S^1$ direction of the knot bar remains fixed. The inclusion
$SO(2)\hookrightarrow SO(3)$ induces reduction modulo two on
fundamental groups. Hence $n\equiv n'\pmod2$ gives homotopic
framings and an orientation-preserving diffeomorphism
\[
  N_n\#M\cong N_{n'}\#M.
\]
Applying the comparison successively to the four twist coefficients
gives $X_i\#M\cong X_j\#M$ for all indices in the subsequence.
Reversing orientations and reflecting a factor of $M$ gives
orientation-preserving diffeomorphisms
$M\#(-X_i)\cong Y$, where $Y=M\#(-X_j)$ for a fixed index $j$.
Since $X_j$ is a homotopy four-sphere, $Y$ is homeomorphic to $M$.

In each product summand, a complementary factor sphere disjoint
from the connected-sum ball meets $F_i$ transversely in a single
point. Under the diffeomorphism to $Y$, the complementary sphere
becomes a square-zero geometric dual to the image of $F_i$.

In the factor basis $a,b$ of $H_2(Y;\Z)$, the identity
$(ua+vb)^2=2uv$ implies $uv=0$ for a class of square zero.
Primitivity then gives $ua+vb\in\{\pm a,\pm b\}$. On a further
infinite subsequence, the images of the fibers can therefore be
oriented to represent the same homology class.

Since $Y$ and the compact exteriors $(S^2\times D^2)\#(-X_i)$
are simply connected, the homologous spheres are topologically
isotopic by Sunukjian's theorem \cite[Theorem~7.1]{Su}.
The spheres are also homotopic by the Hurewicz isomorphism
$\pi_2(Y)\cong H_2(Y;\Z)$. If two distinct spheres admitted a
common square-zero geometric dual after independent smooth
isotopies, Gabai's light bulb theorem \cite[Theorem~1.2]{Ga}
would give a smooth ambient isotopy between the resulting
spheres. The original compact exteriors would then be
diffeomorphic, a contradiction.
\end{proof}

\section{Surgery on a free basis}
\label{sec: surgery}

Let $H_0=S^4$ and recall that $H_g=\#^g(S^1\times S^3)$ for
$g\geq1$. The compact exterior of a product circle
$S^1\times\{p\}$ in $H_1$ is $S^1\times D^3$. By \eqref{boundary},
surgery with the product framing gives $S^4$. For simply
connected smooth four-manifolds $N$ and $N'$, Kawauchi
\cite[Section~3, Proposition]{Kaw} used circle surgery to prove
that $H_1\#N\cong H_1\#N'$ implies $N\cong N'$.

For $g>1$, a diffeomorphism can take a product circle to a
circle representing a product of several generators. Sliding the
attaching balls of the tubes in $H_g\#N'$ allows a change of
free basis before surgery.

\begin{proposition}\label{cancel}
Let $g\geq1$ and let $N$ be a closed simply connected oriented
smooth four-manifold. Suppose that disjoint oriented embedded
circles $C'_1,\ldots,C'_g$ in $H_g\#N$ represent the conjugacy
classes of a free basis of $\pi_1(H_g\#N)$. Surgery on
$C'_1,\ldots,C'_g$ with arbitrary oriented normal framings gives
a manifold orientation-preservingly diffeomorphic to $N$.

Let $N$ and $N'$ be closed connected oriented smooth four-manifolds
with $\pi_1(N)\cong\pi_1(N')\cong\Z/n$ for some $n\geq1$.
If $f:H_g\#N\to H_g\#N'$ is a diffeomorphism, then a
diffeomorphism $N\to N'$ exists with the same orientation sign as $f$.
\end{proposition}

\begin{proof}
First let $N$ be any closed connected oriented smooth four-manifold.
Let $C_i$ be a product circle in the $i$th $S^1\times S^3$
summand of $H_g\#N$. Surgery on $C_1,\ldots,C_g$ with the
product framings replaces each
$S^1\times S^3$ summand by $S^4$ and hence gives $N$.

The oriented normal bundle of each $C_i$ is trivial and has two
homotopy classes of framings since $\pi_1(SO(3))=\Z/2$.
Passing to the other framing composes the boundary gluing with
\[
  (t,x)\longmapsto(t,R_t x),\qquad (t,x)\in S^1\times S^2,
\]
where the loop $R_t$ represents the nontrivial class in
$\pi_1(SO(3))$. The same formula for $x\in D^3$ gives an
orientation-preserving diffeomorphism of the product exterior.
Choose the connected-sum balls in the product exteriors over
an interval where $R_t=\operatorname{id}$. The extension
fixes a neighborhood of each ball. Thus surgery on the product
circles gives $N$ with either framing on each circle.

To realize the Nielsen transformations by ball slides, describe
the same manifold $H_g\#N$ by attaching $g$ tubes to $N$.
Choose disjoint balls $B_1,\ldots,B_g$ in a single coordinate
ball $B\subset N$. In each $B_i$ remove two disjoint open
coordinate balls and join the boundary spheres by a tube
$S^3\times[0,1]$.

Let $\tau_i$ be the arc of the original product circle $C_i$
in the $i$th tube. Write $C_i=\tau_i\delta_i$, where $\delta_i$
is the portion of $C_i$ lying outside the attached tube and
running from the terminal attaching sphere back to the initial
attaching sphere. In $B$ minus the $2g$
open attaching balls, choose paths $\alpha_i,\beta_i$ from a
common base point outside the $B_i$ to the initial and terminal
points of $\tau_i$, respectively. The Seifert-Van Kampen theorem
gives $\pi_1(H_g\#N)\cong\pi_1(N)*F_g$ with $F_g$ freely
generated by $x_i=[\alpha_i\tau_i\beta_i^{-1}]$, $1\le i\le g$.
Since the punctured ball is simply connected,
$\delta_i\simeq\beta_i^{-1}\alpha_i$ relative to the endpoints.
Thus $[\alpha_i C_i\alpha_i^{-1}]=x_i$, so $C_i$ represents
the conjugacy class of $x_i$.

Fix $i$ and form $Y=N\#H_{g-1}$ using all the tubes except the
$i$th. Removing the interiors of the two remaining attaching
balls from $Y$ induces an isomorphism on fundamental groups.
Thus $\pi_1(H_g\#N)=\pi_1(Y)*\langle x_i\rangle$.

Slide the initial attaching ball of the $i$th tube around a
loop in $Y$ avoiding the base point and the terminal ball.
Choose an oriented frame along the loop with equal initial
and terminal frames. For a sufficiently small attaching ball,
the frame determines a motion of the ball and a collar back
to the original parametrizations. Isotopy extension gives an
ambient isotopy $\Phi_t$ of $Y$ fixing the base point
and a neighborhood of the terminal ball. The final
diffeomorphism fixes both attaching collars and extends by the
identity over the $i$th tube.

Let $\gamma$ be the loop traced by the endpoint of $\alpha_i$.
The two paths along the boundary of the square
$(s,t)\mapsto\Phi_t(\alpha_i(s))$ from $(0,0)$ to $(1,1)$
give $\Phi_1\circ\alpha_i\simeq\alpha_i\gamma$ in $Y$ relative
to the endpoints. Both endpoints of $\beta_i$ remain fixed,
so $\Phi_1\circ\beta_i\simeq\beta_i$ relative to the endpoints.
The inclusion isomorphism above allows the class of
$(\Phi_1\circ\alpha_i)\alpha_i^{-1}$ to be computed in $Y$.
Since $\Phi_t$ fixes the base point, the induced automorphism
fixes $\pi_1(Y)$ pointwise and sends
\[
  x_i\longmapsto [\alpha_i\gamma\alpha_i^{-1}]\,x_i.
\]
A slide of the terminal ball replaces $\beta_i$ by
$\beta_i\gamma$, where $\gamma$ now denotes the loop traced
by the endpoint of $\beta_i$. Since $x_i$ uses the reverse
path $\beta_i^{-1}$, the resulting automorphism sends
\[
  x_i\longmapsto x_i[\beta_i\gamma\beta_i^{-1}]^{-1}.
\]
A radial segment in the moving ball identifies the class of
$\gamma$ with the class of the loop traced by the center
under change of base point. Every loop based at the center
can be homotoped off the fixed base point and the other ball.
Reversing the loop inverts the multiplier. Hence the slides
realize $x_i\mapsto ax_i$ and $x_i\mapsto x_i a$ for every
$a\in\pi_1(Y)$.

For $j\ne i$, the slides give $x_i\mapsto x_jx_i$ and
$x_i\mapsto x_ix_j$ with all other generators fixed.
Permuting pairs of balls permutes the generators. Interchanging
the ends of the $i$th tube inverts $x_i$. Choose oriented ball coordinates so that the two
attaching maps differ by a reflection $\rho$ of $S^3$.
The interchange extends over the tube by
$(x,t)\mapsto(\rho(x),1-t)$ and preserves orientation since
both factors change orientation. Perform the permutations and interchanges in $B$
fixing the base point. Placing all attaching balls in $B$
keeps the paths $\alpha_i,\beta_i$ in a simply connected
region, so no factors from $\pi_1(N)$ occur in the based loops. Thus each Nielsen generator of
$\operatorname{Aut}(F_g)$ is realized by an orientation-preserving
diffeomorphism inducing the identity on $\pi_1(N)$.

Suppose $\pi_1(N)=1$. Order the given free basis according to
$C'_1,\ldots,C'_g$. By Nielsen's theorem, a composition of
Nielsen transformations takes the given basis to
$x_1,\ldots,x_g$. The corresponding orientation-preserving
diffeomorphism takes each $C'_i$ to a circle freely homotopic
to $C_i$. By the general position argument preceding
Theorem~\ref{recover}, a single ambient isotopy carries the ordered
union of the image circles to the ordered union of the product
circles. Transporting the prescribed framings to the product
circles proves the first assertion.

For the second assertion, let $A=\Z/n$. Use the product circles
in the source and target to identify both fundamental groups
with $A*F_g$. Changing the path from the target base point to
the image of the source base point changes $f_*$ by an inner
automorphism. Preservation of the conjugacy class of each $x_i$
suffices to match the product circles up to isotopy.
For $n=1$, postcompose $f$ with an orientation-preserving
diffeomorphism realizing the inverse change of basis.

Suppose $n\geq2$. Since $A$ is finite and nontrivial, $A$ is
freely indecomposable. The Fuchs--Rabinovich generating set
for $\operatorname{Out}(A*F_g)$
\cite[Notation~5.1 and Corollary~5.3]{Mar} consists of the Nielsen
transformations of $F_g$, the multiplications
$x_i\mapsto ax_i$ and $x_i\mapsto x_i a$ for $a\in A$,
automorphisms of $A$ extended by the identity on $F_g$, and
partial conjugations of $A$ by $x_i$ fixing $F_g$.
Postcomposing the partial conjugation $a\mapsto x_i a x_i^{-1}$
with conjugation of the whole group by $x_i^{-1}$ gives
\[
  a\longmapsto a\quad(a\in A),\qquad
  x_j\longmapsto x_i^{-1}x_jx_i\quad(1\leq j\leq g).
\]
Thus each partial conjugation represents the same outer
automorphism as a change of basis in $F_g$.

An automorphism $\varphi$ of $A$ extended by the identity on
$F_g$ commutes with the Nielsen transformations. Conjugation
by $\varphi$ replaces the multiplier $a$ in either multiplication
by $\varphi(a)$. Thus all factor automorphisms
can be moved to the right in a product of generators, giving
\[
  [f_*]=u[\varphi]\quad\text{in }\operatorname{Out}(A*F_g),
\]
where $u$ is a product of Nielsen transformations and
multiplications by elements of $A$. The ball motions in
$H_g\#N'$ realize $u^{-1}$ by an orientation-preserving
diffeomorphism. After postcomposition the induced outer
automorphism is $u^{-1}[f_*]=[\varphi]$, so the conjugacy
class of each $x_i$ is preserved.

In both cases the image of each product circle is freely
homotopic to the corresponding product circle in the target.
As in the first part of the proof, an ambient isotopy matches
the ordered parametrized circles. Transport the product tubular
neighborhoods by the resulting diffeomorphism. For an
orientation-preserving $f$, the map of exteriors extends
over the surgery caps by the identity in the transported
coordinates. For an orientation-reversing $f$, precompose each
transported tubular parametrization with a reflection of the
normal $D^3$ to obtain an oriented framing. The resulting
boundary map extends over $D^2\times S^2$ by the identity on
$D^2$ and the corresponding reflection on $S^2$. Surgery on
the product circles recovers $N$ and $N'$ for either choice
of framing. The induced diffeomorphism $N\to N'$ therefore
has the same orientation sign as $f$.
\end{proof}

For relatively prime integers $p,q$ with $p\geq2$, let
\[
  M_{p,q}=S^1\times L(p,q),\qquad N_{p,q}=M_{p,q}\#\CP.
\]
Both manifolds have fundamental group $G=\Z\oplus\Z/p$.
The K\"unneth formula gives $H_2(M_{p,q};\Z)\cong\Z/p$.
The triples $(b_2,\chi,\sigma)$ for $M_{p,q}$ and $N_{p,q}$
are $(0,0,0)$ and $(1,1,1)$, respectively. To apply
Proposition~\ref{cancel}, pass to a characteristic cover of
$M_{p,q}$ diffeomorphic to $H_1$.

\begin{corollary}\label{exotic-lens-products}
For each pair $p,q$ as above, the separation theorem
\cite[Theorem~1.3]{M} implies that an infinite subsequence
of $M_{p,q}\#(-X_i)$ consists of pairwise nondiffeomorphic
exotic smoothings of $M_{p,q}$, even after forgetting
orientation.
Under the closed-module calculation of
\cite[Theorems~1.1(1) and~1.2]{O}, the sum $N_{p,q}\#(-X_i)$
is an exotic smoothing of $N_{p,q}$ for every $i$.
Under the hypotheses of Theorem~{\rm\ref{thm:unmarked}}, the sums
$N_{p,q}\#(-X_i)$ for the entire sequence of
Section~{\rm\ref{sec: connected sums}} are pairwise
nondiffeomorphic exotic smoothings, even after forgetting
orientation.
\end{corollary}

\begin{proof}
The argument in the introduction gives orientation-preserving
homeomorphisms $M_{p,q}\#(-X_i)\to M_{p,q}$ and
$N_{p,q}\#(-X_i)\to N_{p,q}$. For a manifold $X$ with
fundamental group $G$, let $\widehat X$ be the connected cover
corresponding to $pG=p\Z\oplus 0$. Every automorphism of $G$
commutes with multiplication by $p$, so $pG$ is characteristic.
Since $G/pG\cong(\Z/p)^2$, the covering degree is $d=p^2$.

The product of the degree-$p$ cover of $S^1$ and the universal cover
$S^3\to L(p,q)$ has image $pG$ on fundamental groups. Hence
$\widehat M_{p,q}\cong H_1$. For a simply connected summand $P$,
each of the $d$ lifts of the connected-sum ball is replaced by a
copy of $P\setminus\mathring D^4$. Thus for any oriented
homotopy four-sphere $\Sigma$,
\[
\begin{aligned}
  \widehat{M_{p,q}\#\Sigma}&\cong H_1\#(\#^d\Sigma),\\
  \widehat{N_{p,q}\#\Sigma}&\cong H_1\#C_d\#(\#^d\Sigma).
\end{aligned}
\]
Since $pG$ is characteristic, every diffeomorphism between
the base manifolds lifts to a diffeomorphism of the covers
with the same orientation sign. All summands other than $H_1$ are simply
connected, so Proposition~\ref{cancel} applies with $g=n=1$.

For $i\ne j$, the sums $\#^d X_i$ and $\#^d X_j$ have no
index in common. Hence \cite[Theorem~1.3]{M} excludes an
orientation-preserving diffeomorphism between the two sums.
Comparison with the empty sum excludes an orientation-preserving
diffeomorphism $\#^d X_i\to S^4$. A reflection of $S^4$ also
excludes an orientation-reversing diffeomorphism. Each unoriented
diffeomorphism class contains at most two oriented classes.
Choose an infinite subsequence of the sums $\#^d X_i$ with
pairwise distinct unoriented diffeomorphism types. For
$\Sigma=-X_i$ and $\Sigma=S^4$, cancellation of $H_1$ in the
first formula gives $-(\#^d X_i)$ and $S^4$, respectively.
Hence the corresponding smoothings of $M_{p,q}$ are exotic
and pairwise nondiffeomorphic even after forgetting orientation.

A diffeomorphism $N_{p,q}\#(-X_i)\to N_{p,q}$ would lift to
a diffeomorphism of the corresponding covers. The second
formula and cancellation of $H_1$ would then give
\[
  \#^d E_i\cong C_d\#(\#^d(-X_i))\cong C_d.
\]
Corollary~\ref{cor:exotic-definite} with $k=d$ and
$i_1=\cdots=i_d=i$ excludes such a diffeomorphism under the
closed-module hypothesis.

Finally, a diffeomorphism between $N_{p,q}\#(-X_i)$ and
$N_{p,q}\#(-X_j)$ lifts to the characteristic covers. Applying
Proposition~\ref{cancel} to the second formula gives
\[
 C_d\#(-(\#^d X_i))\cong C_d\#(-(\#^d X_j)).
\]
For $i\ne j$ the two lists have disjoint supports $\{i\}$ and
$\{j\}$. Theorem~\ref{thm:unmarked} with $k=s=d$ excludes the displayed
diffeomorphism. With the second list empty, the same argument
also distinguishes each sum from $N_{p,q}$ under the hypotheses
of Theorem~\ref{thm:unmarked} alone.
\end{proof}

For the sphere $\Sigma$ of Corollary~\ref{cor:no-inverse},
the same covering argument gives an unconditional result.
A diffeomorphism $M_{p,q}\#(-\Sigma)\to M_{p,q}$ would
lift to a diffeomorphism
\[
 H_1\#(\#^{p^2}(-\Sigma))\longrightarrow H_1.
\]
Proposition~\ref{cancel} would give
$\#^{p^2}(-\Sigma)\cong S^4$, contradicting
Corollary~\ref{cor:no-inverse} after reversing orientations.
Thus $M_{p,q}\#(-\Sigma)$ is an exotic smoothing of $M_{p,q}$.

For $p=2$ and $q=1$, the covers in the proof of
Corollary~\ref{exotic-lens-products} have degree four.
Under the separation hypothesis, $S^1\times\mathbb{RP}^3$
admits infinitely many pairwise nondiffeomorphic exotic
smoothings. Under the closed-module hypothesis,
$(S^1\times\mathbb{RP}^3)\#\CP$ admits an exotic smoothing.
Under the hypotheses of Theorem~\ref{thm:unmarked}, the
degree-four cover distinguishes infinitely many smoothings
of $(S^1\times\mathbb{RP}^3)\#\CP$.

\begin{corollary}\label{exotic-hg}
Assume the separation theorem \cite[Theorem~1.3]{M}. Then for
some infinite subsequence of $(X_i)$ and every $g\geq1$,
the corresponding sums $H_g\#(-X_i)$ are pairwise nondiffeomorphic
exotic smoothings of $H_g$, even after forgetting orientation.
\end{corollary}

\begin{proof}
Choose an infinite subsequence as in the proof of
Corollary~\ref{cor:marked-rank-two}. The spheres $-X_i$ in the
subsequence and the standard $S^4$ are pairwise nondiffeomorphic
even after forgetting orientation. By Proposition~\ref{cancel},
the corresponding sums $H_g\#(-X_i)$ and $H_g\#S^4\cong H_g$
are pairwise nondiffeomorphic.
The connected-sum argument in the introduction gives
orientation-preserving homeomorphisms $H_g\#(-X_i)\to H_g$.
\end{proof}

The same surgery argument applies with a definite summand.
For fixed $g,k\geq1$, the manifolds $H_g\#C_k\#(-X_i)$ are
pairwise nondiffeomorphic exotic smoothings of $H_g\#C_k$
under the hypotheses of Theorem~\ref{thm:unmarked}. Indeed,
Proposition~\ref{cancel} removes $H_g$ in a comparison between
two such smoothings or with $H_g\#C_k$, and
Theorem~\ref{thm:unmarked} applies to the remaining summands.

\section{Yamabe invariants of the closed examples}
\label{sec: Yamabe}

Let $\Yam(N)$ denote the smooth Yamabe invariant of a closed
manifold $N$.

\begin{lemma}\label{yamabe}
Let $N$ be a closed connected oriented smooth four-manifold with
$\Yam(N)\leq0$. Then $\Yam(N\#H_g)=\Yam(N)$ for every $g\geq0$.
\end{lemma}

\begin{proof}
Petean \cite[Proposition~3]{P} proved the case $g=1$. Since
$H_0=S^4$ and $H_{g+1}\cong H_g\#H_1$, the general case follows
by induction on $g$.
\end{proof}

\begin{theorem}\label{main}
Let $g\geq1$. Suppose $\Sigma_j$ is an infinite sequence of
pairwise nondiffeomorphic smooth homotopy four-spheres with
$\Yam(\Sigma_j)\leq\csp$. Then the sums $H_g\#\Sigma_j$ are
pairwise nondiffeomorphic exotic smoothings of $H_g$ with
\[
  \Yam(H_g\#\Sigma_j)=\Yam(\Sigma_j)\leq\csp.
\]
If $E$ is a smooth homotopy four-sphere with $\Yam(E)=\csp$,
then $H_g\#E$ is an exotic smoothing of $H_g$ with
$\Yam(H_g\#E)=\csp$.
\end{theorem}

\begin{proof}
The connected-sum argument in the introduction gives
homeomorphisms $H_g\#\Sigma_j\to H_g$ and $H_g\#E\to H_g$.
By Proposition~\ref{cancel}, a diffeomorphism
$H_g\#\Sigma_i\to H_g\#\Sigma_j$ would give a diffeomorphism
$\Sigma_i\to\Sigma_j$, forcing $i=j$. Lemma~\ref{yamabe} gives
the stated Yamabe invariants.

For surgery along an embedded $S^0$ (a pair of points) in a
four-manifold, the constant $\Lambda_{4,0}$ in the Yamabe surgery
estimate equals $\Yam(S^4)$
\cite[Theorem~1.3 and Corollary~1.4]{ADH}. The standard $H_g$
is obtained from $S^4$ by $g$ such surgeries, so repeated
application of the estimate gives $\Yam(H_g)\geq\Yam(S^4)$.
The universal upper bound gives
\[
  \Yam(H_g)=\Yam(S^4)=8\sqrt{6}\,\pi>0.
\]
Thus the negative Yamabe invariants distinguish $H_g\#\Sigma_j$
and $H_g\#E$ from the standard $H_g$.
\end{proof}

The cancellation argument in the proof of Theorem~\ref{main}
also applies to connected sums of $H_g$ with spins of lens
spaces, since Proposition~\ref{cancel} allows the other summand
to have finite cyclic fundamental group.

Let $L$ be a closed oriented three-manifold and let
$L^\circ=L\setminus\mathring D^3$, where $D^3$ is a ball
centered at $p\in L$. The \emph{spin} of $L$ is the closed
four-manifold
\[
  \partial(L^\circ\times D^2)
  =(L^\circ\times S^1)\cup_{S^2\times S^1}(S^2\times D^2).
\]
The gluing by the product identification replaces $D^3\times S^1$
in $L\times S^1$ by $S^2\times D^2$. Thus the spin of $L$ is
obtained by surgery on $\{p\}\times S^1$ with the product framing.

\begin{corollary}\label{cor:yamabe}
Assume the results announced by OpenAI in \cite{PM,EY}.
Let $g\geq1$ and let $B_n$ be the spin of $L(n,1)$ for an odd
integer $n\geq3$. Each of the manifolds $H_g$ and $B_n\#H_g$
admits infinitely many pairwise nondiffeomorphic exotic smoothings
with Yamabe invariant at most $\csp$. No such smoothing admits
an Einstein metric. For the homotopy four-sphere $E$ of
\cite[Theorem~1.1]{EY},
\[
  \Yam(H_g\#E)=\Yam((B_n\#E)\#H_g)=\csp.
\]
\end{corollary}

\begin{proof}
The equality $\Yam(E)=\csp$ follows from \cite[Theorem~1.1]{EY}.
By
\cite[Theorem~1.1 and Section~4.1]{PM}, connected sums of copies
of $E$ give infinitely many pairwise nondiffeomorphic homotopy
four-spheres $\Sigma_j$ with $\Yam(\Sigma_j)\leq\csp$.
Theorem~\ref{main} gives the required smoothings $H_g\#\Sigma_j$
and the equality $\Yam(H_g\#E)=\csp$.

Let $L=L(n,1)$. The exterior $L^\circ\times S^1$ of
$\{p\}\times S^1$ in $L\times S^1$ has fundamental group
$(\Z/n)\times\Z$. Attaching $S^2\times D^2$ kills the $\Z$
factor, so $\pi_1(B_n)\cong\Z/n$ by the Seifert-Van Kampen theorem.
The surgery increases the Euler characteristic by two, so
$\chi(B_n)=2$. The product of the round quotient metric on $L$
and the standard metric on $S^1$ has positive scalar curvature.
By \cite[Theorem~A]{GL}, the circle surgery and connected sum
with $H_g$ preserve positive scalar curvature. Thus
$\Yam(B_n)>0$ and $\Yam(B_n\#H_g)>0$.

By \cite[Theorem~1.1 and Section~4.1]{PM}, connected sums of
$B_n$ with copies of $E$ give infinitely many pairwise
nondiffeomorphic smoothings $B_{n,j}$ of $B_n$ with
$\Yam(B_{n,j})\leq\csp$. Lemma~\ref{yamabe} gives
\[
  \Yam(B_{n,j}\#H_g)=\Yam(B_{n,j})\leq\csp.
\]
Hence the sums $B_{n,j}\#H_g$ are exotic smoothings of
$B_n\#H_g$. Since $\pi_1(B_{n,j})\cong\Z/n$, Proposition~\ref{cancel}
shows that the sums are pairwise nondiffeomorphic for each fixed $g$.

As observed in \cite[Section~4.1]{PM}, the upper bound
$\Yam(B_n\#E)\leq\csp$ is sharp. Indeed, $\Yam(B_n)>0$ and
Kobayashi's connected-sum inequality \cite{Ko} give
$\Yam(B_n\#E)\geq\Yam(E)=\csp$. Thus Lemma~\ref{yamabe} gives
\[
  \Yam((B_n\#E)\#H_g)=\Yam(B_n\#E)=\csp.
\]

Both $H_g$ and $B_n\#H_g$ have Euler characteristic $2-2g$.
For an Einstein metric on a smoothing with negative Yamabe
invariant, the Chern--Gauss--Bonnet formula \cite[Section~3]{P} would give
\[
  8\pi^2(2-2g)=\int\left(|W|^2+\frac{s^2}{24}\right)\,d\mathrm{vol},
\]
where $W$ is the Weyl curvature operator on two-forms and $s$
is the scalar curvature.
For $g>1$ the left-hand side is negative. For $g=1$ the integral
vanishes, so $s\equiv0$. The conformal class of a scalar-flat
metric has Yamabe constant zero, contradicting the negative
Yamabe invariant.
\end{proof}

\section{Circle surgery on the real Cartwright--Steger quotient}

Let $Y$ be the quotient of the Cartwright--Steger surface by the
real involution. Stipsicz and Szab\'o \cite[Theorem~1.1]{SS}
proved that $Y$ is homeomorphic to $\CP\#H_1$ and that the
descended Albanese map from $Y$ to the M\"obius band induces
an isomorphism on fundamental groups. Fix a homeomorphism
$h:Y\to\CP\#H_1$ and orient $Y$ so that $h$ preserves orientation.
Let $\gamma:S^1\hookrightarrow Y$ represent an Albanese generator
of $\pi_1(Y)\cong\Z$.

Let $f_0,f_1:S^1\times D^3\hookrightarrow Y$ be tubular embeddings
of $\gamma$ representing the two homotopy classes of oriented
normal framings. The core parametrizations satisfy
$f_0(s,0)=f_1(s,0)=\gamma(s)$. For example, let $f_1(s,v)=f_0(s,R_s v)$,
where $R_s$ rotates $D^3$ about a fixed axis through angle $2\pi s$
for $s\in\mathbb R/\Z$. The loop $s\mapsto R_s$ generates
$\pi_1(SO(3))\cong\Z/2$. For $i=0,1$, let
\[
  Z_i=\bigl(Y\setminus f_i(S^1\times\mathring D^3)\bigr)
       \cup_{f_i|_{S^1\times S^2}}(D^2\times S^2).
\]
Akhmedov and Yeung \cite[Propositions~6.4 and~6.6]{AY} proved
that both $Z_0$ and $Z_1$ are homeomorphic to $\CP$ and that
$Z_1$ is obtained from $Z_0$ by a Gluck twist along the belt
sphere $\{0\}\times S^2$.

Let $\ell$ be a projective line in $\CP$ disjoint from the
connected-sum ball. The inverse image $h^{-1}(\ell)$ represents
a spherical class $a\in H_2(Y;\Z)$ with $a^2=1$. Since surgery
on the belt sphere in $Z_0$ recovers $Y$, the theorem of
Akbulut and Yasui \cite[Theorem~1.1]{AkY} gives $Z_0\cong Z_1$.
An isotopy from $f_0$ to $f_1$ gives a diffeomorphism with
prescribed restriction to $D^2\times S^2$.

\begin{theorem}\label{framings}
The identity on $D^2\times S^2$ in the given
parametrizations extends to an orientation-preserving
diffeomorphism $Z_0\to Z_1$.
\end{theorem}

\begin{proof}
Since $a^2=1$, Wu's formula gives $\langle w_2(Y),a\rangle=1$.
The isotopy of $f_0$ and $f_1$ follows from Kosanovi\'c's
theorem \cite[Theorem~B(1)]{K} and can be constructed directly.

Let $T^2=S^1_s\times S^1_t$ and let $F_0(s,t)=\gamma(s)$.
Choose a disk $D\subset T^2$ disjoint from $S^1_s\times\{0\}$.
By a homotopy supported in a slightly larger disk, make $F_0$
constant on $D$ with value $y\in Y$. Replace the restriction
to $D$ by a representative $D/\partial D\cong S^2\to Y$ of $a$
mapping the collapsed boundary to $y$. Since the original map
factors through $S^1$, the resulting map $F:T^2\to Y$ satisfies
\[
  F_*[T^2]=a,\qquad F(s,t)=\gamma(s)\quad\text{for $t$ near $0$}.
\]
By smooth approximation and the general position argument
preceding Theorem~\ref{recover}, a homotopy fixed near $t=0$
makes $F$ smooth and each $F(\cdot,t)$ an embedding.

Let $\nu$ be the normal bundle of the family of circles, with
fiber $T_{F(s,t)}Y/\langle\partial_s F(s,t)\rangle$ at $(s,t)$.
Since $\partial_s F$ spans a trivial line subbundle of $F^*TY$,
\[
  \langle w_2(\nu),[T^2]\rangle
  =\langle w_2(Y),F_*[T^2]\rangle
  =\langle w_2(Y),a\rangle=1.
\]
Cut $T^2$ along $S^1_s\times\{0\}$ and extend the framing of
$f_0$ at $t=0$ over the cylinder $S^1_s\times[0,1]$. After
orthonormalization, the two end framings differ by a loop in
$SO(3)$. If the loop were nullhomotopic, a homotopy near $t=1$
would make the end framings agree and give a framing of $\nu$
over $T^2$, contrary to $w_2(\nu)\ne0$. Since
$\pi_1(SO(3))\cong\Z/2$, the framing at $t=1$ is homotopic
to the framing of $f_1$.

After adjusting the framing near $t=1$, use the normal exponential
map to obtain an isotopy of tubular embeddings with the prescribed
end framings. By compactness, a single sufficiently small radius
works for all $t\in[0,1]$. Radial shrinking
and uniqueness of tubular neighborhoods give an isotopy from
$f_0$ to $f_1$. The isotopy extension theorem gives an
ambient isotopy $\Phi_t$ of $Y$ with
\[
  \Phi_0=\operatorname{id}_Y,\qquad \Phi_1\circ f_0=f_1.
\]
Thus $\Phi_1$ identifies the two exteriors and restricts to the
identity in the boundary parametrizations. After straightening
on a collar relative to the boundary, the diffeomorphism of
exteriors extends by the identity on $D^2\times S^2$.
\end{proof}

Let $Z=Z_0\cong Z_1$. Since circle surgery preserves signature,
$\sigma(Z)=\sigma(Y)=1$.
Akhmedov and Yeung \cite[Question~9.3]{AY} ask whether $Z$ is
diffeomorphic to $\CP$. Stipsicz and Szab\'o \cite[Remark~1.3]{SS}
announce a diffeomorphism $Y\to\CP\#H_1$ and defer the proof to
subsequent work. Since $[\gamma]$ generates $\pi_1(Y)$,
the announced diffeomorphism would give $Z\cong\CP$ by
Proposition~\ref{cancel}, as in \cite[Corollary~6.5]{AY}.
The calculation for $\CPb$ in Appendix~\ref{app:skein-lasagna}
would then give
$V(-Z)=\Q e_{-Z}$ with $e_{-Z}\ne0$.

An independent computation of $V(-Z)$ is left for future work.
Suppose that $\dim V(-Z)\geq2$. For $1\leq r\leq k$, the connected-sum
formula in Appendix~\ref{app:skein-lasagna} gives an injection
\[
  V(-Z)^{\otimes r}\longrightarrow
  V\bigl(-((\#^r Z)\#C_{k-r})\bigr).
\]
For $r<k$, the injection is obtained by tensoring with the
nonzero empty filling $e_{-C_{k-r}}$ in the standard summand.
The target has dimension at least $2^r$, whereas $\dim V(-C_k)=1$.
Any diffeomorphism $(\#^r Z)\#C_{k-r}\to C_k$ would preserve
orientation since both signatures are $k>0$. Hence
$(\#^r Z)\#C_{k-r}$ is an exotic smoothing of $C_k$.

For the sums with $-X_i$, no assumption on $V(-Z)$ is needed.
If $\dim V(X_i)\geq2$, Theorem~\ref{definite} with
$W=Z$ and $\Sigma=X_i$ gives an exotic smoothing
$Z\#(-X_i)$ of $\CP$. In particular, the dimension
hypothesis holds if the empty filling $e_{X_i}$ and the
paired torus filling $[\mathcal F_i]$ of
Section~\ref{app:ordinary-torus} are linearly independent
in $V(X_i)$.

By the connected-sum argument in the introduction,
$Y\#(-X_i)$ is homeomorphic to $Y$ and hence to $\CP\#H_1$.
Choose the connected-sum ball in $Y$ disjoint from the tubular
neighborhood of $\gamma$. Surgery on $\gamma$ in $Y\#(-X_i)$
then gives $Z\#(-X_i)$. A diffeomorphism $Y\#(-X_i)\to\CP\#H_1$
would send $\gamma$ to a circle representing a generator of
$\pi_1(\CP\#H_1)$. By Proposition~\ref{cancel}, surgery on the
image circle would give $\CP$ for either framing, contradicting
the exoticity of $Z\#(-X_i)$. Hence $Y\#(-X_i)$ is an exotic
smoothing of $\CP\#H_1$.

\appendix
\section{Skein lasagna modules}
\label{app:skein-lasagna}

This appendix describes two applications of skein
lasagna modules to the study of smoothings of $C_k$.
The first application concerns distinguishing a given
smoothing from the standard smoothing of $C_k$.
The second concerns distinguishing exotic smoothings
of $C_k$ from one another and requires additional
information beyond the graded dimensions used in
the first application.

Sections~\ref{app:fillings}--\ref{app:ordinary-torus}
review the ordinary rational $\mathfrak{gl}_2$ skein
lasagna module and the calculations used in the main
text. The description of fillings and gradings follows
\cite[Lectures~5--6]{STOAT}. The connected-sum formula
and the class-zero calculation for $\CPb$ are due to
Manolescu and Neithalath \cite{MN}, with the grading
correction in \cite{MNerr}. The finiteness statement
follows from Ren and Willis
\cite[Proposition~6.16]{RW}.
Section~\ref{app:ordinary-torus} describes the paired
torus filling used in Corollary~\ref{cor:exotic-definite}.
The signed version of the theory is treated separately
in Appendix~\ref{app:signed}.

Sections~\ref{app:puncture-guide}--\ref{app:last-guide}
introduce the basic definitions and constructions of
\cite{O,OG,M} needed to distinguish exotic smoothings
pairwise. To illustrate the main ideas, the discussion
focuses on distinguishing $\CP\#(-X_i)$ and
$\CP\#(-X_j)$ for $i\ne j$.  
Sections~\ref{app:puncture-guide}--\ref{app:last-guide}
are needed only for the proof of
Theorem~\ref{thm:unmarked} in Appendix~\ref{app:unmarked}.

\subsection{Fillings}
\label{app:fillings}

Let $X$ be a compact oriented smooth four-manifold, and let
$L\subset\partial X$ be a framed oriented link, possibly empty.
The ordinary rational $\mathfrak{gl}_2$ skein lasagna module
$\Las(X;L)$ is defined from framed surfaces in $X$ and the
bigraded $\mathfrak{gl}_2$ link homology $\operatorname{KhR}_2$
\cite{MWW}, \cite[Lectures~5--6]{STOAT}.
A \emph{framing} of a link in a three-manifold or of a surface
in a four-manifold is a trivialization of the normal bundle of the link or surface.
A \emph{link cobordism} from $K$ to $L$ in $S^3\times[0,1]$
is a properly embedded surface with incoming link $K$ and
outgoing link $L$, product near the two ends. In the framed
oriented theory the boundary orientations give $-K$ and $L$,
and the framings agree with the prescribed framings at the ends.
A framed oriented link cobordism induces a linear map from the homology of $K$
to the homology of $L$. A product cylinder induces the identity, and
stacking cobordisms composes the induced maps.

Choose pairwise disjoint four-balls $B_1,\ldots,B_m\subset\operatorname{int}X$.
A filling $\mathcal F=(F;(B_i,v_i)_{i=1}^m)$ consists of a properly
embedded framed oriented surface $F$ and vectors $v_i$ satisfying
\[
 \begin{gathered}
 F\subset X\setminus\bigcup_{i=1}^m\operatorname{int}B_i,
 \qquad F\cap\partial X=L,\qquad K_i=F\cap\partial B_i,\\
 v_i\in\operatorname{KhR}_2(K_i;\Q),\qquad
 \partial F=L-\sum_{i=1}^m K_i
 \quad\text{as oriented boundary chains}.
 \end{gathered}
\]
The framing of $F$ restricts to the prescribed framing of $L$
and induces the framing of each $K_i$.
The balls $B_i$ are called input balls, and the vectors $v_i$ are
called labels. A label can record the contribution of a surface
inside the ball. More generally, any vector in the link homology
of $K_i$ is allowed. The vector space $\Las(X;L)$ is generated over $\Q$ by fillings, subject to
isotopy, linearity in each $v_i$, and substitution inside an input ball.

To describe substitution, let $s$ be the number of new smaller
input balls in the interior of $B_i$.
Let $G$ be a framed oriented surface inside $B_i$ with the $s$
smaller input balls removed, framed outer boundary $K_i$, and input links
$J_1,\ldots,J_s$. The link cobordism map of $G$ sends labels
$u_j\in\operatorname{KhR}_2(J_j;\Q)$ to a vector in
$\operatorname{KhR}_2(K_i;\Q)$. The relation allows replacement of
the ball labelled $v_i$ by $G$ with labels $u_j$ if
\[
 \operatorname{KhR}_2(G)(u_1\otimes\cdots\otimes u_s)=v_i.
\]
When $s=0$, no smaller balls are removed and $G$ has boundary
$K_i$ with no input links. The cobordism map then has domain
$\operatorname{KhR}_2(\varnothing;\Q)=\Q$, the link homology of
the empty link. Evaluating $G$ means applying the map to the
generator $1\in\Q$ to obtain the label
$\operatorname{KhR}_2(G)(1)\in\operatorname{KhR}_2(K_i;\Q)$.
In particular, the same rule
allows evaluation of an entire filling in a four-ball and gives
$\Las(B^4;L)\cong\operatorname{KhR}_2(L;\Q)$
\cite[Lemma~6.4.1]{STOAT}.

\subsection{Gradings}\label{app:ordinary-gradings}
The complex computing $\operatorname{KhR}_2(K_i;\Q)$ has two
integer gradings. The homological degree $h$ gives the position
in the complex. The quantum degree $q$ is an additional grading
on the generators of the complex. The differential raises $h$
by one and preserves $q$, so homology can be taken separately
in each quantum degree. For example, the zero-framed unknot has
two generators in homological degree zero, with quantum degrees
$-1$ and $1$ \cite[Section~2.1, equation~(2)]{MN}.

For the construction of the complex and the normalization for
framed links, see \cite[Lectures~1--2]{STOAT},
\cite[Section~2.3, equation~(9)]{RW}. 
A nonzero label $v_i$ is homogeneous of bidegree $(h,q)$ if
$v_i\in\operatorname{KhR}_2^{h,q}(K_i;\Q)$. For such a label, write
$h(v_i)=h$ and $q(v_i)=q$.
Linearity permits restriction to nonzero homogeneous labels
$v_i$ and, in the substitution relation, to nonzero homogeneous
input labels $u_j$. For each $i$, choose a two-chain $C_i$
in $B_i$ with $\partial C_i=K_i$. The tridegree of the filling
$\mathcal F$ is given by
\[
 h=\sum_{i=1}^m h(v_i),\qquad
 q=\sum_{i=1}^m q(v_i)-\chi(F),\qquad
 \alpha=\Bigl[F+\sum_{i=1}^m C_i\Bigr]\in H_2(X,L;\Z).
\]
The equality $H_1(B_i;\Z)=0$ gives existence of $C_i$, and
$H_2(B_i;\Z)=0$ gives independence of $\alpha$ from the choice
of $C_i$. Substitution inside $B_i$ changes the capped cycle by
a two-cycle supported in $B_i$, so $\alpha$ is unchanged. 
Note that the chains $C_i$ are needed for the definition of $\alpha$ only.

The cobordism map for $G$ preserves $h$ and has quantum degree
$-\chi(G)$. For a nonzero homogeneous output $v_i$,
$q(v_i)=\sum_j q(u_j)-\chi(G)$. Gluing along the
components of $K_i$ adds Euler characteristics,
$\chi(F\cup_{K_i}G)=\chi(F)+\chi(G)$, and gives the same total
quantum degree. If the output is zero, the substitution relation
sets the expanded homogeneous filling equal to zero.

For $L=\varnothing$, set $\Las(X)=\Las(X;\varnothing)$. A closed
surface $F$ with no input balls has $(h,q,\alpha)=(0,-\chi(F),[F])$.
In particular, $F=\varnothing$ represents $e_X$ in
$V(X)=\Las^{0,0}(X;0)$. For example, a framed sphere in $B^4$ with no input balls has
$q=-2$ and represents zero because $\Las(B^4;\varnothing)\cong\Q$
is concentrated in bidegree $(0,0)$.

\smallskip
\noindent\emph{Circles and dots.}
The two basis vectors for the zero-framed unknot have a useful
description in the ordinary Khovanov calculation. In the
quantum convention above, write $1$ for the label of a disk
and $X$ for the label of a disk with one dot. The quantum
degrees of $1$ and $X$ are $-1$ and $1$, respectively. In the circle algebra
$\Q[X]/(X^2)$, adding a dot acts by multiplication by $X$,
so the \emph{operation} of adding a dot raises degree by two.
A saddle merging two circles acts by multiplication, and the
reverse saddle acts by comultiplication. In ordinary circle
coordinates the splitting and capping maps are
\[
 \Delta(1)=X\otimes1+1\otimes X,\qquad
 \Delta(X)=X\otimes X,\qquad
 \epsilon(1)=0,\quad \epsilon(X)=1
\]
\cite[Definitions~2.4--2.5]{Sano}.
For example, composing a disk with a cap gives an undotted
sphere with value $\epsilon(1)=0$. Adding one dot gives
a sphere with value $\epsilon(X)=1$.

A \emph{resolution} of a link diagram replaces each crossing
by one of the two planar smoothings. For a diagram with $n$
crossings the $2^n$ choices are the vertices of a cube.
A resolution with $c$ circles contributes a tensor product of
$c$ copies of the circle algebra, with grading shifts.
Changing one smoothing gives a saddle. The signed sum of
the edge maps is the differential in the Khovanov complex.
A sequence of diagrams describing a cobordism by births,
deaths, saddles and Reidemeister moves is called a \emph{movie}.
Section~\ref{app:matching} compares the maps of several movies
with the same outgoing link in a single Khovanov complex.

\subsection{Connected sums}\label{app:ordinary-sums}
Let $X$ and $Y$ be closed connected oriented smooth four-manifolds.
The modules $\Las(X)$ and $\Las(Y)$ have empty boundary links.
Given a filling $\mathcal F_X$ in $X$ and a filling $\mathcal F_Y$
in $Y$, choose the connected-sum balls disjoint from the two
surfaces and all input balls. The disjoint union
$\mathcal F_X\sqcup\mathcal F_Y$ is then a filling in $X\#Y$,
with the same input balls and labels as in the two summands.
Manolescu and Neithalath prove that disjoint union gives an
isomorphism
\[
 \Psi:\Las(X)\otimes_{\Q}\Las(Y)\longrightarrow\Las(X\#Y),
 \qquad
 [\mathcal F_X]\otimes[\mathcal F_Y]
 \longmapsto[\mathcal F_X\sqcup\mathcal F_Y]
\]
\cite[Corollary~7.3]{MN}, \cite[Section~6.3]{STOAT}.

The inverse of $\Psi$ is obtained by cutting fillings
across the connected-sum neck. A \emph{cut} along a
properly embedded hypersurface $U$ with a product
neighborhood replaces $U$ by two boundary copies of $U$,
one for each side. In the boundary connected-sum model,
the neck is $B^3\times[-1,1]$. After shrinking the input
balls, choose a slice $B^3\times\{t\}$ disjoint from the
input balls and transverse to the surface of the filling.
The intersection is a framed link $K$. The cobordism in
a small neighborhood of the slice gives a label for the
split union $K\sqcup\overline K$, where $\overline K$ is
the mirror of $K$ with the orientation induced on the
opposite side of the cut \cite[Lemma~7.2]{MN}.
The tensor-product formula for the homology of a split
link expresses the label of $K\sqcup\overline K$ as a sum
of simple tensors. Each tensor supplies one label for
each side of the cut, giving a sum of pairs of fillings
in the two summands \cite[proof of Theorem~1.4]{MN}.

The homological degrees add under disjoint union. The quantum
degrees also add because the labels from the two fillings are
combined and the Euler characteristics of the two surfaces add.
Under the isomorphism
\[
 H_2(X\#Y;\Z)\cong H_2(X;\Z)\oplus H_2(Y;\Z),
\]
the homology class of the union is the ordered pair of classes
of the two fillings. Thus $\Psi$ sends a tensor of classes of
tridegrees $(h,q,\alpha)$ and $(h',q',\alpha')$ to a class of
tridegree $(h+h',q+q',(\alpha,\alpha'))$.

Let $e_Y\in V(Y)$ denote the class of the filling in $Y$ with
empty surface and no input balls. Define $e_X$ in the same way.
The union of the two empty fillings is the empty filling in
$X\#Y$, so $\Psi(e_X\otimes e_Y)=e_{X\#Y}$.

Suppose $e_Y\ne0$. Choose a linear functional
$\lambda:\Las(Y)\to\Q$ with $\lambda(e_Y)=1$. Then
\[
 (\operatorname{id}_{\Las(X)}\otimes\lambda)(a\otimes e_Y)=a
 \quad \mathrm{for\ } a\in\Las(X).
\]
Consequently $a\mapsto\Psi(a\otimes e_Y)$ is injective.
Since $e_Y$ has tridegree $(0,0,0)$, the map $a\mapsto\Psi(a\otimes e_Y)$ restricts to an
injection $V(X)\to V(X\#Y)$.

In Theorem~\ref{definite}, the connected-sum map followed by the
map induced by the assumed diffeomorphism
$(-W)\#\Sigma\to-C_k$ sends $e_{-W}\otimes e_\Sigma$ to
$e_{-C_k}\ne0$. Hence $e_{-W}\ne0$, and tensoring with $e_{-W}$
in the first factor gives the injection used in the proof.

\subsection{Cable presentation}\label{app:cable-presentation}
For $n\in\Z$, the $n$-framed unknot trace $D(n)$ is obtained
by attaching a two-handle $D^2\times D^2$ to $B^4$ along the
unknot with framing $n$. The core and cocore of the handle are
$D^2\times\{0\}$ and $\{0\}\times D^2$.
Consider a filling of $D(-1)$ with empty boundary link and
underlying surface $F$. An isotopy puts the input balls in $B^4$
and makes $F$ transverse to the cocore. Near each intersection point
$(0,p)$, transversality expresses $F$ as a graph over a small disk
in the first factor. An isotopy makes the graph constant at $p$
near the cocore. After shrinking the two-handle in the first factor
and absorbing the intervening collar into $B^4$, the part of $F$
in the two-handle consists of one disk parallel to the core for each
intersection point. At a positive intersection the disk has the
core orientation, and at a negative intersection the disk has the
opposite orientation.

Choose a slightly smaller ball $B\subset\operatorname{int}B^4$
containing all the original input balls. Arrange the part of $F$
between $\partial B$ and $\partial B^4$ to consist of 
annuli extending the core-parallel disks to $\partial B$.
The surface $F\cap B$ gives a cobordism from the original input
links to the link $F\cap\partial B$. Applying the cobordism map
to the tensor product of the original labels gives a single label
on $F\cap\partial B$. By the substitution relation, the portion of
the filling inside $B$ can be replaced by the single input ball $B$
with the resulting label
\cite[proof of Theorem~1.1]{MN}, \cite[Lecture~7]{STOAT}.

Cap the input links of $F$ by two-chains $C_i$ in the input balls.
The resulting cycle represents the homology class
\[
 \alpha=\Bigl[F+\sum_i C_i\Bigr]\in H_2(D(-1);\Z).
\]
Use the capped core disk as the generator of $H_2(D(-1);\Z)\cong\Z$
and orient the cocore so that the generator has intersection
number $+1$ with the cocore. Since the capping chains lie in
$B^4$, only $F$ contributes to the intersection number. If $k_+$
and $k_-$ count the positive and negative intersections of $F$
with the cocore, then $\alpha$ corresponds to $k_+-k_-$.

For a class-zero filling, the two counts agree. Let
$r=k_+=k_-$ be the number of core-parallel disks of each
orientation. Transport the boundary circles of the $2r$ disks
along the annuli to $\partial B$. Let $L_r$ be the resulting
framed cable of the attaching unknot, oriented as the input
link, so that $\partial(F\setminus\operatorname{int}B)=-L_r$.
The cable $L_r$ has $r$ copies in each orientation.
When $r=0$, there are no core-parallel disks, so
$L_0=\varnothing$ and $\operatorname{KhR}_2(L_0;\Q)=\Q$
in bidegree $(0,0)$.

\subsection{Grading shift, braid map, and two annulus maps}
After evaluation inside $B$, a filling is represented by one
label on $L_r$ and $2r$ disks outside $B$. Each disk has Euler
characteristic one, so the grading formula subtracts $2r$ from
the quantum degree of the label and leaves the homological
degree unchanged. Write
\[
 A_r=\operatorname{KhR}_2(L_r;\Q)\{-2r\},
 \qquad
 A_r^{h,q}=\operatorname{KhR}_2^{h,q+2r}(L_r;\Q),
\]
where the braces denote a shift of the quantum grading by $-2r$.

Represent a braid $b$ by a motion of the $2r$ intersection
points in the cocore, keeping the points distinct throughout.
At the end of the motion, the positive points occupy the
original positive positions and the negative points occupy
the original negative positions. As the core-parallel disks
follow the moving points, the boundary circles trace a framed
cobordism from $L_r$ to $L_r$. The induced map on the shifted
link homology is denoted by $b_*:A_r\to A_r$.

An additional positive intersection and an additional negative
intersection give two new cable components in $L_{r+1}$. The
cobordism from $L_r$ to $L_{r+1}$ consists of product cylinders
on the original components and an annulus with boundary on the
two new components. A dot on the annulus means removing a small
disk and inserting an input ball with the standard quantum-degree-one
label of the zero-framed unknot \cite[Remark~2.9]{RW}. Denote the
maps on the shifted spaces by
\[
 \psi_r^{(0)},\psi_r^{(1)}:A_r\longrightarrow A_{r+1},
\]
with superscripts $0$ and $1$ for the undotted and once-dotted
annuli, respectively.

The undotted annulus has Euler characteristic zero. Removing a
disk increases $-\chi$ by one, and the dot label adds one more
to the quantum degree. Thus, before the cable shifts, the two
maps change the quantum degree by $0$ and $2$, respectively.
The shift changes from $-2r$ to $-2(r+1)$, so $\psi_r^{(0)}$
lowers $q$ by two and $\psi_r^{(1)}$ preserves $q$.
Both maps preserve $h$.

The class-zero part of $\Las(D(-1))$ is the quotient of
$\bigoplus_{r\geq0}A_r$ obtained by imposing, for every $v\in A_r$
and every braid $b$ preserving the signs, the relations
\[
 b_*v=v,\qquad
 \psi_r^{(0)}(v)=0,\qquad
 \psi_r^{(1)}(v)=v
\]
\cite[Theorem~1.1 and Definition~3.4]{MN}, \cite[Lecture~7]{STOAT}.
In the last relation, $\psi_r^{(1)}(v)$ lies in $A_{r+1}$ and
$v$ lies in $A_r$. The two classes agree in the quotient.
The proof of the two annulus relations compares adding the
annulus with capping an auxiliary unknot. The cap sends the
undotted unknot label to $0$ and the once-dotted label to $1$,
giving $0$ and $v$, respectively, on the right-hand sides
\cite[proof of Theorem~1.1]{MN}.

\subsection{Class-zero calculation for
\texorpdfstring{$\CPb$}{-CP2}}\label{app:ordinary-cable}

For $r\geq1$, the mirror $\overline{L}_r$ is the closure of one
positive full twist on $2r$ strands. The sign of the full twist
refers to the braid. The link orientations are obtained by
reversing $r$ of the $2r$ components of the braid closure. To compute the framed writhe, take the linking number
of $L_r$ with a framed push-off of $L_r$. Before reversing
orientations, every component links every push-off component by
$-1$. If $\varepsilon_j\in\{1,-1\}$ denotes the orientation sign of
component $j$, the signed sum is
\[
w(L_r)
=-\sum_{i,j=1}^{2r}\varepsilon_i\varepsilon_j
=-\bigg(\sum_{i=1}^{2r}\varepsilon_i\bigg)^2
=-(r-r)^2=0.
\]
The corrected comparison with ordinary Khovanov homology
\cite[equation~(6)]{MN}, \cite{MNerr} gives
\[
 A_r^{h,q}\cong\operatorname{Kh}^{h,-q-2r}(\overline{L}_r;\Q).
\]
For the indicated orientations, the full-twist calculation gives
$h\leq0$ and
\[
 \min\{j:\operatorname{Kh}^{0,j}(\overline{L}_r;\Q)\ne0\}=-2r,
 \qquad \dim_{\Q}\operatorname{Kh}^{0,-2r}(\overline{L}_r;\Q)=1
\]
\cite[Section~6.4]{MN}, \cite[Theorems~1 and~3 and equation~(7)]{Stosic}.
Thus $A_r^{0,q}=0$ for $q>0$ and $\dim_{\Q}A_r^{0,0}=1$.
For instance, $\overline{L}_1$ is a Hopf link with the previously described
orientations. In homological degree zero, the two Khovanov
quantum degrees $-2,0$ give the lines $A_1^{0,0}$ and
$A_1^{0,-2}$, respectively. The dotted annulus sends $1\in A_0$
to a generator of $A_1^{0,0}$, and the undotted annulus sends $1$
to a generator of $A_1^{0,-2}$. The quotient identifies the
first generator with the empty filling and sets the second
generator equal to zero \cite[Sections~6.4 and~6.6]{MN}.

In general, the undotted maps into bidegree $(0,0)$ have zero
source because $A_r^{0,2}=0$. The braid maps act trivially on
$A_r^{0,0}$, and the dotted maps
$\psi_r^{(1)}:A_r^{0,0}\to A_{r+1}^{0,0}$ are isomorphisms
\cite[Section~6.6]{MN}. 
Let $u_0=1\in A_0^{0,0}=\Q$. For $r\geq0$, define
$u_{r+1}=\psi_r^{(1)}(u_r)$. Since the dotted maps are isomorphisms,
$u_r$ generates $A_r^{0,0}$ for every $r$. The quotient in
bidegree $(0,0)$ and homology class zero is therefore
\[
 \Las^{0,0}(D(-1);0)\cong
 \frac{\displaystyle\bigoplus_{r\geq0}\Q u_r}
      {\displaystyle\operatorname{span}_{\Q}
        \{u_{r+1}-u_r:r\geq0\}}.
\]
Every $u_r$ represents the same class as $u_0$ in the quotient.
The functional $\sum_r c_ru_r\mapsto\sum_r c_r$ vanishes on
every relation and takes $u_0$ to $1$. Thus $[u_0]$ is nonzero.
Since $u_0$ represents the empty filling, the quotient is the
one-dimensional space $\Q e_{D(-1)}$.

For a fixed $r$ and negative quantum degree $q$,
$A_r^{0,q}$ is nonzero precisely for $q=-2,-4,\ldots,-2r$
\cite[Section~6.4]{MN}.
Generators of $A_r^{0,-2k}$
are indexed by choices of $k$ disjoint pairs of oppositely
oriented strands \cite[Section~6.6]{MN}. Up to sign, the undotted
map appends the last pair of strands to a choice of $k-1$
pairs. Braiding among strands of the same orientation can move
any selected pair to the last pair. Thus each generator in
negative quantum degree becomes an undotted image in the
quotient and vanishes.
Attaching a four-handle to $D(-1)$ gives $\CPb$ and preserves the
module \cite[Proposition~2.1]{MN}. Hence
\[
 \Las^{h,*}(\CPb;0)=0\quad(h>0),\qquad
 \Las^{0,*}(\CPb;0)=\Q e_{\CPb},\qquad e_{\CPb}\ne0.
\]
Moreover,
$\dim_{\Q}\bigl(\bigoplus_{h\geq h_0}\Las^{h,*}(\CPb;0)\bigr)<\infty$
for every $h_0\in\Z$ \cite[Proposition~6.16]{RW}.

\subsection{Paired torus filling}\label{app:ordinary-torus}

Let $X_i$ be the $i$th homotopy four-sphere in the sequence
described in Section~\ref{sec: connected sums}. The closed manifold $X_i$ is obtained by
attaching a copy of $T^2\times D^2$ to each of the four boundary
components of the corresponding exterior. Let
$T_i=T^2\times\{0\}$ denote the core torus of the cap attached
to the boundary component indexed by polygon~$0$.

Choose distinct points $p_+,p_-$ in the
interior of the normal disk $D^2$. Let $T_i^+$ be the copy
$T^2\times\{p_+\}$ with the orientation of $T_i$, and let $T_i^-$
be the copy $T^2\times\{p_-\}$ with the opposite orientation.
Use the product normal framing on $T_i^+$ and reverse one
vector of the product framing on $T_i^-$, as in Section~\ref{sec: connected sums}.
The paired torus filling $\mathcal F_i$ has surface
$F_i=T_i^+\sqcup T_i^-$ and no input balls.

To compute the homology class of $F_i$, let $I\subset D^2$ be an
arc oriented from $p_-$ to $p_+$. Taking the product with $T^2$
gives a three-chain with oriented boundary
\[
 \partial(T^2\times I)=T_i^+\sqcup T_i^-=F_i.
\]
Thus $[F_i]=0$ in $H_2(X_i;\Z)$.

Since $\mathcal F_i$ has no input labels, the homological degree is zero
and the quantum degree is $-\chi(F_i)$. Each torus has Euler
characteristic zero. The tridegree of $\mathcal F_i$ is therefore
\[
 (h,q,\alpha)=(0,-\chi(F_i),[F_i])=(0,0,0).
\]
The paired torus class $[\mathcal F_i]$ and the empty-filling
class $e_{X_i}$ both belong to $V(X_i)$.

The proof of \cite[Theorem~1.1(1)]{O} uses the map from ordinary
fillings to cohomology constructed in \cite[Theorem~1.1(4)]{OG}.
The matching equations of \cite[Sections~3.3 and~10.1]{O}
require the curves associated to each polygon to have
the same squared trace. Recall from
Section~\ref{sec: connected sums} that the two self circles
of the knot bar $03$ are meridians of the two parallel
strands in $H(K_0)$. Each meridian encircles one strand
once. The boundary marking assigns one meridian to
seam~$0$ and the other to seam~$3$
\cite[Section~2.4]{O}. The meridian at seam~$0$ is one
of the curves associated to polygon~$0$.
Parallel transport around the meridian defines a projective
transformation of the fiber at the starting point, called
the \emph{projective holonomy}. Choose a basis at the
starting point and let $G$ be an invertible $2\times2$
matrix representing the projective holonomy.
The common squared trace on polygon~$0$ is
\[
 t=\operatorname{tr}(G)\operatorname{tr}(G^{-1})
   =\frac{\operatorname{tr}(G)^2}{\det G}.
\]
Changing the basis conjugates $G$, and changing the
representative multiplies $G$ by a nonzero scalar.
Both operations preserve $t$. In terms of the eigenvalues
$\lambda,\mu$ of $G$,
\[
 t=(\lambda+\mu)(\lambda^{-1}+\mu^{-1})
   =2+\lambda/\mu+\mu/\lambda.
\]
Thus $t$ depends only on the ratio of the eigenvalues
up to inversion.
In the proof of \cite[Theorem~1.2]{O}, after extension of
scalars and localization, the filling with $j$ parallel
pairs and the function $t^j$ have the same image under
two maps to a common cohomology group. In particular,
the empty filling and the paired torus filling correspond
to $1$ and $t$, respectively.
Corollary~\ref{cor:exotic-definite} uses the announced
closed-module calculation for fillings with any number
of parallel pairs, including the empty filling for zero pairs.

\subsection{Evaluations of punctured four-manifolds}
\label{app:puncture-guide}

Consider the case $k=1$ and $I=(i)$, $J=(j)$ with
$i\ne j$ in Theorem~\ref{thm:unmarked}.
The goal is to distinguish the two smoothings
$\CP\#(-X_i)$ and $\CP\#(-X_j)$ of $\CP$.
Under the closed-module hypothesis of
Corollary~\ref{cor:exotic-definite},
\[
 \dim_{\Q}V(\CPb)=1,\qquad
 \dim_{\Q}V(\CPb\#X_i)
 =\dim_{\Q}V(\CPb\#X_j)=\infty.
\]
The dimension calculation establishes the exoticity
of both smoothings but leaves open whether the two
smoothings are diffeomorphic.
Suppose that such a diffeomorphism exists.
Since both manifolds have signature one, reversing
orientations gives an orientation-preserving
diffeomorphism
\[
 \varphi\colon\CPb\#X_i\longrightarrow\CPb\#X_j.
\]
If $\varphi$ carried the chosen projective line in
$\CPb\#X_i$ to the chosen projective line in
$\CPb\#X_j$, blowing down both lines would give
an orientation-preserving diffeomorphism
$X_i\to X_j$ by Theorem~\ref{recover}.
The difficulty is that $\varphi$ need not preserve
the chosen projective lines.

For a closed oriented four-manifold $W$, let $W^\circ$
denote the complement of an open coordinate ball in $W$.
Removing a ball allows the use of additional operations
supported in a collar of the boundary three-sphere.
The construction in Section~\ref{app:puncture-splitting}
uses the assumed diffeomorphism $\varphi$ to define a
comparison map from the evaluation of $X_i^\circ$ to
the evaluation of $X_j^\circ$. The proof applies the
comparison map to the integral trace class $w(1_{a_0})$
of Section~\ref{app:color-guide}, where $1_{a_0}$ is
the indicator function of the point $a_0=(4,4)$ at which
both squared holonomy traces equal $4$.
Let $z$ denote the resulting class after filling
$X_j^\circ$ and applying the final evaluation.
The contradiction arises from two calculations of
the reduction of $z$ at the prime $\ell$ chosen in
the construction of the sequence $(X_i)$ in
Section~\ref{sec: connected sums}.
As explained in Section~\ref{app:separation}, the
holonomy traces give the nonzero class of the empty
filling, whereas the boundary action gives zero.

The gluing theory of \cite{OG} assigns to a compact oriented
four-manifold with prescribed boundary data a bigraded
cochain complex, called the \emph{evaluation} of the
four-manifold with the prescribed boundary data. A main
feature of the theory is that the evaluation of a
four-manifold can be computed by cutting the manifold
into simpler pieces and applying a gluing formula to
the evaluations of the pieces.

A complex $P$ here has a differential
$d:P^{h,q}\to P^{h+1,q}$ with $d^2=0$, and
\[
 H^{h,q}(P)=
 \frac{\ker(d:P^{h,q}\to P^{h+1,q})}
      {\operatorname{im}(d:P^{h-1,q}\to P^{h,q})}.
\]
A map inducing isomorphisms on all groups $H^{h,q}$ is a
\emph{quasi-isomorphism}. 
Every quasi-isomorphism is invertible in the derived category
of complexes. In the gluing formulas, $P\simeq Q$ means that
$P$ and $Q$ are isomorphic in the derived category. In
particular, $H^{h,q}(P)\cong H^{h,q}(Q)$ for every $h$ and $q$.

\smallskip
\noindent\emph{Boundary data and lifts.}
In the gluing theory of \cite{OG}, the boundary data include
a framed oriented link and a choice of \emph{integral lift},
namely, a trivialization of the integral two-cocycle dual
to the link. 
In the present application, the surfaces under consideration
are closed and lie in the interior of $W^\circ$. Thus the
boundary link is empty. The integral two-cocycle dual to
the empty link can be taken to be zero. Choose the
zero one-cochain on $\partial W^\circ$ as a trivialization of the zero two-cocycle.
The resulting lift is called the \emph{constant boundary lift}.

Let $F$ be a closed oriented surface in the interior of
$W^\circ$, and let $\eta_F$ be an integral relative
two-cocycle representing the Poincar\'e dual of $[F]$.
An integral lift of $F$ extending the prescribed boundary
lift amounts to a choice of a relative one-cochain
$\xi\in C^1(W^\circ,\partial W^\circ;\Z)$ satisfying
\[
 d\xi=\eta_F.
\]
A cochain $\xi$ satisfying $d\xi=\eta_F$ exists if and only if
$[\eta_F]=0$ in $H^2(W^\circ,\partial W^\circ;\Z)$ or,
equivalently, $[F]=0$ in $H_2(W^\circ;\Z)$ by
Poincar\'e--Lefschetz duality.

For example, the two tori in Section~\ref{app:ordinary-torus} together
bound $T^2\times[0,1]$. More generally, a common lift for several
groups of surfaces requires the sum of the homology classes
of all the surfaces to vanish. Separate lifts require the
total homology class of each group to vanish.
On a solid torus the analogous condition for
links is vanishing of the signed winding. Two oppositely
oriented cores have total winding zero, but the individual
windings are $1$ and $-1$.

Let $P(W)$ denote the evaluation of $W^\circ$ with
empty boundary link and constant boundary lift, and let
$\Ev(W)$ denote the evaluation of the closed four-manifold
$W$. Gluing back the deleted ball with the empty surface
induces the \emph{filling map}
\[
 F_W\colon P(W)\longrightarrow\Ev(W).
\]
The empty filling of $W^\circ$ determines a distinguished
cycle $\vac_W\in P(W)^{0,0}$, called the \emph{vacuum}.
The symbol $\vac_W$ also denotes the corresponding
cohomology class in $H^{0,0}(P(W))$.
The closed complex $\Ev(W)$ is distinct from the ordinary
vector space $V(W)=\Las^{0,0}(W;0)$ with empty-filling
class $e_W$.

\smallskip
\noindent\emph{Changing coefficients.}
The trace calculation takes place in characteristic zero
and the boundary calculation in characteristic $\ell$.
The valuation ring $\OO$ of
Section~\ref{app:hemispheres} has fraction field $K$ of
characteristic zero and residue field
$\kappa=\OO/\mathfrak m_{\OO}$ of characteristic $\ell$,
where $\mathfrak m_{\OO}$ is the maximal ideal.
The elementary model is $\Z_{(\ell)}\subset\Q$, consisting of
fractions with denominator prime to $\ell$. Fractions in $\Z_{(\ell)}$
can also be reduced modulo $\ell$.

Let $P$ be a cochain complex of $R$-modules, and let
$S$ be an $R$-algebra. The \emph{derived tensor product}
$P\Lot_R S$ computes the change of coefficients from
$R$ to $S$.
For a bounded complex of free $R$-modules, tensor each
term with $S$ and use the induced differentials. In general,
first replace the complex by a suitable resolution.
For $R=\OO$ the choices $S=K,\kappa$ give the \emph{generic
fiber} and the \emph{residue fiber}, respectively.
For instance, the two-term free complex
\[
 \Z\xrightarrow{\ \ell\ }\Z\qquad (h=-1,0)
\]
has zero cohomology in degree $-1$. After tensoring with
$\Z/\ell$ the differential vanishes and degree $-1$ contributes
a copy of $\Z/\ell$. Thus a vanishing needed after reduction
requires verification, motivating the freeness assertion
in Lemma~\ref{lem:gap}.

\subsection{Insertion, projection and the boundary action}
\label{app:projection-guide}

Section~\ref{app:ordinary-sums} used a functional taking the
empty filling to $1$. For the punctured projective plane
$(\CPb)^\circ$, the corresponding construction starts with
the vacuum map $R\to P(\CPb)$, $1\mapsto\vac_{\CPb}$.
A \emph{normalized projection} is a map
$\pi_{\CPb}\colon P(\CPb)\to R$ of bidegree zero such that the
composite with the vacuum map is the identity.
Using the punctured connected-sum formula of
Lemma~\ref{lem:projective-split}, the resulting map
$\Phi\colon P(X_i)\to P(X_j)$ has the following effect
on classes over a field.
\[
 w\longmapsto \vac_{\CPb}\otimes w
 \longmapsto \varphi_*(\vac_{\CPb}\otimes w)
 \longmapsto (\pi_{\CPb}\otimes1)\varphi_*(\vac_{\CPb}\otimes w)=\Phi(w).
\]
Here $\varphi_*$ includes the choice of corresponding coordinate
balls. Only the middle map comes from $\varphi$. The argument
requires no inverse for $\Phi$.

To identify the compatibility required of $\pi_{\CPb}$, consider the boundary
$S^3$ of $W^\circ$. Gluing a collar to $W^\circ$ preserves
the diffeomorphism type of $W^\circ$. Operations in the collar with the lifted empty
link at both ends therefore act on $P(W)$.
Composition gives the endomorphism algebra $B$ of
Section~\ref{app:puncture-splitting}. Write $P(W)_R$ for the
evaluation of $W^\circ$ with coefficients in $R$, empty
boundary link and constant boundary lift. Over $\kappa$
the distinguished boundary class $b$ of \cite[Section~6]{OG}
acts on the right by
\[
 H^{h,q}(P(W)_\kappa)\longrightarrow H^{h-1,q-2}(P(W)_\kappa),
 \qquad w\longmapsto wb.
\]
The condition $wb=0$ means that the product $wb$ represents zero
in cohomology. The significance of $wb=0$ for filling the puncture
is explained in Section~\ref{app:last-guide}.

When specifying the coefficient ring $R$, write
$\pi_{\CPb,R}\colon P(\CPb)_R\to R$ for the normalized
projection. For $R=\OO,K,\kappa$, Proposition~\ref{prop:onecolor}
gives
\[
 H^{h,*}(P(\CPb)_R)=0\quad(h>0\ \text{or}\ h=-1),\qquad
 H^{0,*}(P(\CPb)_R)=R\vac_{\CPb}.
\]
Each assertion has a separate use. Since positive cohomology
vanishes, truncate the complex by retaining the cycles
in degree zero, all lower terms and no higher terms. The
inclusion of the truncation is a quasi-isomorphism. Passing
from the cycles to cohomology classes and sending $\vac_{\CPb}$ to
$1$ gives $\pi_{\CPb,R}$. Over $\kappa$ the gap at $-1$ gives
$\vac_{\CPb}b=0$. Also $\pi_{\CPb,\kappa}(cb)=0$ for every
$c\in H^{*,*}(P(\CPb)_\kappa)$, since
a product $cb$ of degree zero would require $h(c)=1$.

For homogeneous classes $c\in H^{*,*}(P(\CPb)_\kappa)$
and $y\in H^{*,*}(P(X_j)_\kappa)$, the action in
Lemma~\ref{lem:projective-split} is
\[
 (c\otimes y)b=(-1)^{h(y)}cb\otimes y+c\otimes yb .
\]
The sign arises because $b$ has odd homological degree and
passes across $y$ to act on $c$. The same formula holds
with $X_i$ in place of $X_j$. If $w\in H^{*,*}(P(X_i)_\kappa)$
satisfies $wb=0$, then $(\vac_{\CPb}\otimes w)b=0$ since both
terms vanish. Since $\varphi_*$ respects the boundary action,
$\varphi_*(\vac_{\CPb}\otimes w)b=0$.
Applying $\pi_{\CPb,\kappa}\otimes1$ to the preceding equality annihilates
the terms with $b$ acting on the first factor. The remaining terms
give $\Phi(w)b=0$. The calculation explains the two requirements in
\eqref{eq:two-boundary-tests} in Section~\ref{app:puncture-splitting}. 
For $-C_k=\#^k\CPb$, the same calculation uses
$\pi_{-C_k}=(\pi_{\CPb})^{\otimes k}$ under the equivalence
$P(-C_k)\simeq P(\CPb)^{\otimes k}$.

\subsection{Gluing the two balls and the matching annuli}
\label{app:annulus-guide}

To compute $P(\CPb)$, identify $(\CPb)^\circ$ with the
disk bundle $D(-1)$. Over each hemisphere of the base $S^2$
the disk bundle is a four-ball. The two
balls meet in the solid torus $U=S^1\times D^2$ over the
equator. A link in $U$ has \emph{winding number} equal to
the signed intersection of the link with a meridian disk
$\{*\}\times D^2$. The lift requires winding zero. In particular,
a collection of parallel cores must contain $m$ cores of each orientation.
Let $U_m$ be the resulting $2m$ cores ordered alternately,
and let $e=U_0$.

\smallskip
\noindent\emph{Gluing over a category.}
The category $\cat$ of Section~\ref{app:hemispheres}
has objects $U_m$ and complexes $\cat(U_m,U_n)$ of
morphisms from $U_m$ to $U_n$. Stacking operations gives
composition. The two balls with boundary link $U_m$ give
complexes $N(U_m)$ and $T(U_m)$, respectively.
A morphism $a:U_m\to U_n$ acts in opposite directions on
the two sides. For a degree-zero operation the gluing relation is
\[
 N(a)x\otimes y\ \sim\ x\otimes T(a)y,\qquad
 x\in N(U_n),\quad y\in T(U_m).
\]
The operation can be performed on either side of the cut.

The ordinary tensor product imposes the gluing relations
with grading signs on the sum of the $N(U_m)\otimes T(U_m)$.
The \emph{bar complex} computing $N\Lot_{\cat}T$ also includes
strings of composable morphisms between the two factors.
For a string of length one the differential includes the
difference of the two sides above. For longer strings the differential
also composes adjacent morphisms. A string of length $s$
lowers the sum of the homological degrees by $s$.

\smallskip
\noindent\emph{Closing a matching.}
Cut the solid torus along a meridian disk. A \emph{planar
matching} pairs the $2m$ ends by disjoint arcs in a disk.
Each arc joins opposite signs in the alternating list.
Carrying an arc around $S^1$ gives an annulus with the
corresponding two cores as boundary. A dot on the arc gives
a dot on the annulus.

The \emph{arc algebra} $H^m$ is the direct sum of the morphism
spaces between planar matchings \cite{BHPW,KhArc}. Multiplication
is composition for composable morphisms and zero otherwise.
Here $m$ counts pairs of ends. Moving the cut around a closed
composite interchanges the order of the factors. In degree
zero the resulting quotient is the
\emph{cocenter}, or zeroth Hochschild homology,
\[
 \HH_0(H^m)=H^m/[H^m,H^m],\qquad
 [H^m,H^m]=\operatorname{span}\{ab-ba:a,b\in H^m\}.
\]
In the quotient $ab$ and $ba$ have the same class.
The image of an endomorphism in the quotient is called the
trace of the endomorphism. The trace takes values in a module, whereas the
matrix trace in Section~\ref{app:ordinary-torus} is a scalar.
Section~\ref{app:hemispheres} identifies the cocenter with
$H^{0,*}\cat(e,U_m)$. The map $\eta_m$ of \eqref{eq:two-caps} in Section~\ref{app:hemispheres}
applies a closed operation to the empty filling of the
second ball.

The case $m=1$ illustrates the relationship between the
ordinary cable calculation in Section~\ref{app:ordinary-cable}
and the calculation of the map $\eta_m$ in
Section~\ref{app:matching}. The Hopf link for $m=1$
also appears in the initial step of the induction in
Lemma~\ref{lem:gap}.

For $m=1$ the matching is unique. For the calculation, write $X$
for the dot in the circle algebra. The identity
and dotted identity give the basis $1,X$ of the commutative algebra
$R[X]/(X^2)$, so both basis elements survive in the cocenter. 
To see how the Hopf link arises, choose distinct points
$p_+,p_-\in\operatorname{int}D^2$. In the product coordinates
of the first four-ball, the two cores
$S^1\times\{p_+\}$ and $S^1\times\{p_-\}$ are zero-framed
parallel copies of the unknot and hence form an unlink.
Since the disk bundle has Euler number $-1$, the transition
function along the equator introduces one negative full
twist in the fiber disk. More explicitly, in the coordinates
of Section~\ref{app:hemispheres}, the fiber coordinates
satisfy $u_T=t^{-1}u_N$. Thus, as $t=e^{i\theta}$ traverses
the equator, the two points in the fiber disk of the second
ball are $e^{-i\theta}p_+$ and $e^{-i\theta}p_-$. The two
cores therefore form the closure of the braid
$\sigma_1^{-2}$. The closure is the Hopf link underlying the
framed cable $L_1$.

The following table compares the two gradings of the annulus
classes in homological degree zero over $\Q$.
\[
\begin{array}{c|c|c|c}
 \text{matching class} & \text{image under }\eta_1
     & q\text{ in }H^{0,*}T(U_1) & q\text{ in }A_1\\ \hline
 1 & \text{undotted annulus} & 0 & -2\\
 X & \text{dotted annulus} & 2 & 0
\end{array}
\]
Attaching the two disks from the first ball subtracts two
from both degrees. The ordinary quotient of
Section~\ref{app:ordinary-cable} annihilates the first class and
identifies the second with the empty filling. The map
$\eta_1$ is computed before attaching the disks and needs
both classes.

For larger $m$, Lemma~\ref{lem:annuli} uses the Lee deformation
to prove that the annulus classes span. Replacing $X^2=0$
by $X^2=1$ gives two elements $e_\pm=(1\pm X)/2$ satisfying
$e_\pm^2=e_\pm$, $e_+e_-=0$ and $e_++e_-=1$.
The elements $e_+$ and $e_-$ are complementary \emph{idempotents}.
The idempotents separate the two choices of orientation in the Lee calculation.
The deformed complex has a filtration, an increasing sequence
of subcomplexes indexed by the reversed quantum degree.
Passing to the successive quotients recovers the ordinary
complex. The count in the lemma checks that the independent
vectors occur at the required filtration levels.

\smallskip
\noindent\emph{From the annuli to the projection.}
The operations out of $e$ form the module $\cat(e,-)$.
Applying the operations to the vacuum gives a map $\cat(e,-)\to T$.
The induced maps on degree-zero cohomology are the $\eta_m$.
The \emph{mapping cone} of a map of complexes $A\to B$
has terms $B^h\oplus A^{h+1}$ and fits into the exact sequence
\[
 H^h(A)\longrightarrow H^h(B)\longrightarrow
 H^h(\operatorname{Cone})\longrightarrow H^{h+1}(A)
 \longrightarrow H^{h+1}(B).
\]
For the map $\cat(e,U_m)\to T(U_m)$ induced by the vacuum,
both complexes have zero positive cohomology. At $h=-1$,
Lemma~\ref{lem:gap} gives the initial zero in
\[
 0\longrightarrow H^{-1,*}(\operatorname{Cone})
 \longrightarrow H^{0,*}\cat(e,U_m)
 \xrightarrow{\ \eta_m\ } H^{0,*}T(U_m).
\]
Since $\eta_m$ is injective, $H^{-1,*}(\operatorname{Cone})=0$.
Since $\eta_m$ is surjective and
$H^{1,*}\cat(e,U_m)=0$, exactness also gives
$H^{0,*}(\operatorname{Cone})=0$.
Thus the cohomology of the cone lies in $h\leq-2$.

In the first ball $U_m$ is an unlink, so $N(U_m)$ has
cohomology only in $h=0$. Since the morphism complexes
have no positive cohomology, the bar calculation preserves
the bound $-2$ upon gluing to $N$.
Moreover, the derived Yoneda formula gives $N\Lot_{\cat}\cat(e,-)\simeq N(e)=R$.
On ordinary tensors the Yoneda map sends
$x\otimes a$ to $N(a)x$ for $a:e\to U_m$, with inverse
$y\mapsto y\otimes\operatorname{id}_e$. Thus after gluing,
the map with cone in degrees at most $-2$ is precisely
the vacuum map $R\to P(\CPb)_R$. The exact sequence of the vacuum map gives the degree-zero
line and the gap at $-1$ used in Section~\ref{app:projection-guide}.

\subsection{Trace functions and two ways of varying the colors}
\label{app:color-guide}

Recall the normalized projection
$\pi_{\CPb}\colon P(\CPb)\to R$ of Section~\ref{app:projection-guide}.
In the construction of $\Phi\colon P(X_i)\to P(X_j)$, the map
$\pi_{\CPb}\otimes1$ removes the factor $P(\CPb)$.
The separation argument of \cite[Section~5]{M} also requires
versions of $\pi_{\CPb}$ compatible with the collision and
separation of colors. The following discussion explains
both operations and the effect of each operation on the trace classes.

In accordance with the direction of $\Phi$, call $X_i$ the
\emph{donor} and $X_j$ the \emph{recipient}.
A knot bar of $X_i$ with
parameter $p$ contributes the finite set
\[
 \{4\}\ \cup\
 \{2+\zeta_p^s+\zeta_p^{-s}:1\le s\le (p-1)/2\},
\]
where $\zeta_p$ is a primitive $p$th root of unity.
The displayed values follow from the trace calculation
in Section~\ref{app:ordinary-torus} with eigenvalue ratio $1$
or $\zeta_p^s$. The allowed ratios for the knot bars are
part of the input from \cite{O,M}. The value $4$ is called
\emph{inactive}. The two knot bars of $X_i$ give a product
$\mathcal D$ of two such sets, with all-inactive point
$a_0=(4,4)$.

For $a\in\mathcal D$, the \emph{indicator} $1_a$ is the
function equal to $1$ at $a$ and zero elsewhere. Every
function $f$ on $\mathcal D$ is a sum $\sum_a f(a)1_a$.
Part~I of \cite[Section~5.1]{M} associates a trace class
$w(f)$ to $f$, with coefficients extended to an algebraic closure $K^{\mathrm{alg}}$
as needed. In particular,
\[
 w(1)=\sum_{a\in\mathcal D}w(1_a)=\vac_{X_i}.
\]
Among the summands in the preceding decomposition,
the trace class $w(1_{a_0})$ associated to the
all-inactive point $a_0=(4,4)$ is of particular
importance. By Parts~I and~III of
\cite[Section~5.1]{M}, the class $w(1_{a_0})$
is defined over $\OO$ and satisfies
$w(1_{a_0})b=0$ after reduction to $\kappa$.

In the $\mathfrak{gl}_2$ theory, blue strands carry the
\emph{fundamental representation}, namely the standard
two-dimensional representation $V$, and red strands carry
the \emph{determinant representation} $\Lambda^2 V$.
A matrix $g\in\mathrm{GL}_2$ acts on $V$ by $v\mapsto gv$
and on the one-dimensional space $\Lambda^2 V$ by
multiplication by $\det(g)$.
The construction of \cite[Section~3]{OG} uses disks with
only blue endpoints on the boundary. Red edges may occur
in the interiors of the disks.

Let $\mathcal I$ be a finite set of additional labels, called
\emph{colors}, and associate to each color $c\in\mathcal I$
a parameter $z_c$, called the \emph{weight} of $c$. Each blue
strand is assigned a color $c$ and carries the
corresponding weight $z_c$. No independent weights
are assigned to red edges.

To study the simultaneous insertion of two functions
$f,g$ on $\mathcal D$, take $\mathcal I=\{1,2\}$ and use
color $1$ for the insertion of $f$ and color $2$ for the
insertion of $g$. Denote the resulting class by $w(f,g)$.
Collision of the weights $z_1,z_2$ gives $w(fg)$,
whereas separation gives $w(f)\otimes w(g)$.

\smallskip
\noindent\emph{Collision.}
At $z_1=z_2$, the product $fg$ is the pointwise product
$(fg)(a)=f(a)g(a)$. For example, $1_a1_{a'}=0$ for
$a\ne a'$.
After inverting $z_1-z_2$, the coefficient ring contains
the fraction $1/(z_1-z_2)$. Consequently, the substitution
$z_1=z_2$ cannot be defined on the entire localized ring,
since the denominator $z_1-z_2$ would vanish.
Section~\ref{app:affine} constructs the projection
$\rho_{\mathcal I}\colon P(\CPb)_{\mathcal I,*}\to S_{\mathcal I}$
over $S_{\mathcal I}=K[z_1,z_2]$ before localization.
The subscript $*$ indicates a common lift for both colors.

\smallskip
\noindent\emph{Separation.}
To describe the separation of the two weights, introduce
an indeterminate $r$ of bidegree $(-2,2)$ and let $A=K[r]$.
Choose distinct constants $\alpha_1,\alpha_2\in K$. After inverting $r$,
consider the one-parameter family of weights
\[
 (z_1,z_2)=r^{-1}(\alpha_1,\alpha_2),
\]
called a \emph{separated ray}. The coefficients
$\alpha_1,\alpha_2$ of $r^{-1}$ are called the
\emph{slopes} of the corresponding weights.
The slopes remain fixed while $r$ varies.  Since
\[
 (z_1-z_2)^{-1}=\frac{r}{\alpha_1-\alpha_2},
\]
the reciprocal of the difference of the two weights
extends to $r=0$ and vanishes there.

To study the specialization at $r=0$, use a complex of
$A$-modules, called the \emph{lattice}, with a separate
integral lift for each color. For the punctured projective
plane, Section~\ref{app:ray} denotes the lattice by
$P(\CPb)_{\mathrm{lat}}$.
After extending coefficients from $A$ to $K[r,r^{-1}]$,
the lattice is quasi-isomorphic to the evaluation with
weights $z_1=\alpha_1/r$ and $z_2=\alpha_2/r$.

Working over $A$ allows specialization of the lattice
at $r=0$ even if an individual weight is undefined at $r=0$. The resulting
complex, called the \emph{fiber at $r=0$}, is obtained
by taking the derived tensor product of the lattice
with $A/(r)\cong K$. In the fiber at $r=0$ the two colors
are independent. For the donor $X_i$, the class $w(f,g)$
specializes to the tensor product $w(f)\otimes w(g)$.

For example, the function $1_a\otimes1_{a'}$ on
$\mathcal D^2$ is the indicator function of the point
$(a,a')$, even when $a\ne a'$. Restriction of $1_a\otimes1_{a'}$
to the diagonal of $\mathcal D^2$ gives the pointwise
product $1_a1_{a'}$, equal to zero for $a\ne a'$.

\smallskip
\noindent\emph{Why the projection extends.}
The cohomology $H^{0,0}$ of the derived mapping complex
$\Rh_S(P,Q)$ consists of the maps $P\to Q$ of bidegree zero in the derived
category. To lift a map through a quotient, apply $\Rh_S(P,-)$
to the exact sequence of the quotient. For maps into the
kernel, degree one contains the obstruction to lifting and
degree zero measures the ambiguity.

For the affine projection $\rho_{\mathcal I}$ each weight
has homological degree $2$. Terms of order $a\geq1$ in the
weights therefore have degree $2a$. The fiber $P(\CPb)_K$
at the origin has cohomology in
$h\leq0$, so neither degree zero nor degree one can contribute
to the lifting problem for terms of positive order
(Lemma~\ref{lem:positive}). On the ray $r$ has degree $-2$.
The possible poles $r^{-j}$, $j\geq1$, again have degree
at least two. The bound on $P(\CPb)_{\mathrm{lat}}$ in
Proposition~\ref{prop:lattice} rules out a polar part of the
projection (Lemma~\ref{lem:ray}).

The complex containing a class depends on the weights.
To differentiate a class, first transport the class at
$z_i+t_i$ back to the complex at $z_i$, then take the
coefficient of $t_i$ modulo $t_i^2$. The resulting operation
is the \emph{covariant derivative} $\nabla_i$. An affine class
is \emph{horizontal} if the class is invariant under simultaneous
translation of the weights and all covariant derivatives
$\nabla_i$ of the class vanish.
On the ray the operator $\partial$ compares simultaneous
first-order transport with uniform translation. A horizontal
lattice lift lies in the kernel of $\partial$. Since the projection
commutes with transport and translation, the profile results
of \cite{O} apply after projection.

\needspace{12\baselineskip}
\subsection{Profiles and the last filling}\label{app:last-guide}

Let $z$ be the image of the integral class $w(1_{a_0})$
under the composition over $\OO$
\begin{equation}\label{eq:composite}
 P(X_i)\xrightarrow{\ \Phi\ }P(X_j)
       \xrightarrow{\ F_{X_j}\ }\Ev(X_j)
       \longrightarrow W_{\OO},
\end{equation}
where $W_{\OO}$ is the final integral recipient complex
for $X_j$ and the last arrow is the final evaluation of
Section~\ref{app:separation}.
To rule out the assumed diffeomorphism
\[
 \varphi\colon\CPb\#X_i\longrightarrow\CPb\#X_j,
 \qquad i\ne j,
\]
of Section~\ref{app:puncture-guide}, compare two calculations
of the reduction of $z$ in $H^{0,0}(W_\kappa)$.
The first calculation gives the nonzero vacuum,
while the second calculation gives zero.

\smallskip
\noindent\emph{The two profile coordinates.}
Each point of $\mathcal D$ records a pair of trace values,
one for each of the two knot bars of the donor $X_i$.
The cable bar of the recipient $X_j$ gives two choices,
labeled by $+1$ and $-1$. Let $\Omega=\{+1,-1\}$.

In the final evaluation of $X_j$, each horizontal class
of bidegree $(0,0)$ determines a function on $\Omega$,
called the \emph{profile} of the class. The ordered pair of
values at $+1$ and $-1$, respectively, represents the
profile. For example, the profile of
the vacuum is the constant function $1$, represented
by the pair $(1,1)$.

Let $f$ be a function on $\mathcal D$ with values in
$K^{\mathrm{alg}}$. After extending coefficients to
$K^{\mathrm{alg}}$, apply the composite above to the trace
class $w(f)$. The resulting class has a profile on
$\Omega$. Fix $\omega\in\Omega$ and, following
Section~\ref{app:separation}, denote the value of the
profile at $\omega$ by $M_1(f;0)$.
The subscript $1$ in $M_1(f;0)$ indicates that only
one color is used. The zero refers to an additional
grading, called the \emph{charge}, described below.

At each of the specified cuts, the two holonomy eigenvalues
are the roots of a quadratic polynomial. Choosing a square
root of the discriminant of the polynomial determines an ordering
of the two eigenvalues. The intermediate evaluation obtained
by choosing the square roots is called the \emph{rooted evaluation}.
The choices of square roots are independent of the
cable-bar choices recorded by $\Omega$.

In the rooted evaluation, each color carries a grading
by a finitely generated abelian group $\Gamma$, called
the \emph{charge group}, constructed in
\cite[Section~5]{O}. With $n$ colors, the space of
classes decomposes as a direct sum indexed by tuples
\[
 (c_1,\ldots,c_n)\in\Gamma^n,
\]
where $c_i$ is called the \emph{charge} in color $i$.
When two colors collide, the charges add.
In particular, two colors with charges $c$ and $-c$
give a single color of charge zero.

To compute $M_1(f;0)$, consider the image of $w(f)$
in the rooted evaluation after applying $\Phi$ and
$F_{X_j}$. Decompose the image of $w(f)$ according to
charge and retain only the component of charge zero.
Average over the auxiliary choices of square roots
and evaluate the resulting profile at the fixed point
$\omega\in\Omega$.

To record the charges algebraically, choose a
group homomorphism
\[
 t_i:\Gamma\longrightarrow (K^{\mathrm{alg}})^\times
\]
for each color $i$. Write
$t_i^{c_i}=t_i(c_i)$. Since $t_i$ is a homomorphism,
\[
 t_i^{c+c'}=t_i^c t_i^{c'},\qquad t_i^0=1.
\]
Thus addition of charges corresponds to multiplication
of the associated factors.

In two colors there are two distinct ways to obtain charge
zero. Keeping charge zero in each color before collision
selects only $(0,0)$. The independent-color formula gives
the product of the two profile coordinates. Keeping charge
zero after collision selects all pairs $(c,-c)$ and gives
the coordinate for $fg$. In the notation of
Section~\ref{app:separation}, the two identities are
\[
 \begin{aligned}
 M_2(f,g;0,0)&=M_1(f;0)M_1(g;0),\\
 \sum_{c\in\Gamma}M_2(f,g;c,-c)&=M_1(fg;0).
 \end{aligned}
\]
For $f=g=1_a$, the second expression is $M_1(1_a;0)$ and
the first expression is $M_1(1_a;0)^2$. The terms with
$c\ne0$ account for the difference.

\smallskip
\noindent\emph{Reduction of the profile.}
The finite multiplicities lemma of \cite[Section~5.2]{M}
uses the identities for varying numbers of colors.
For one recipient the subgroup of elements of finite order
in $\Gamma$ has order $32$. At each sign the lemma gives
integers $m_a\geq0$, possibly depending on the sign, with
\[
 M_1(f;0)=\frac1{32}\sum_{a\in\mathcal D}m_a f(a),
 \qquad \sum_{a\in\mathcal D}m_a=32 .
\]
The orbit $\operatorname{Orb}(a)$ consists of the conjugates
of $a$ over $K$. Since the composition (\ref{eq:composite}) is defined over $K$,
conjugation preserves the integers $m_a$. Each $a\ne a_0$
has an active coordinate. By the choice of primes and the
disjointness of the indices, $\ell$ divides $|\operatorname{Orb}(a)|$.
Summing over one representative per orbit other than $\{a_0\}$ gives
\[
 32-m_{a_0}
 =\sum_{\text{orbits other than }\{a_0\}}
       |\operatorname{Orb}(a)|\,m_a
 \equiv0\pmod\ell .
\]
The preceding argument applies separately to each
$\omega\in\Omega$. Let $m_{a_0}^+$ and $m_{a_0}^-$
denote the multiplicities corresponding to the two
signs. Taking $f=1_{a_0}$ gives the two profile
coordinates of $z$,
\[
 \lambda_+=\frac{m_{a_0}^+}{32},\qquad
 \lambda_-=\frac{m_{a_0}^-}{32}.
\]
Since $m_{a_0}^\pm\equiv32\pmod\ell$ and $\ell$ is odd,
the denominator $32$ is invertible modulo $\ell$.
Hence both $\lambda_+$ and $\lambda_-$ reduce to $1$
in the residue field $\kappa$. 
Recall that $z$ is the image of $w(1_{a_0})$ under
the composition (\ref{eq:composite}).
The profile of $z$ therefore reduces to $(1,1)$,
the profile of the vacuum.

To pass from the two values to the class, let
$v(\omega)=\omega$. The function with values $\lambda_+$
and $\lambda_-$ is
\[
 \frac{\lambda_++\lambda_-}{2}\,1+
 \frac{\lambda_+-\lambda_-}{2}\,v .
\]
The functions $1,v$ have integral representatives, with the
vacuum representing $1$. Section~\ref{app:separation} uses injectivity
on horizontal classes over $K$ and torsion-freeness over
$\OO$ to obtain the same equality for $z$ in cohomology.
The two coefficients reduce to $1$ and $0$, respectively.
Hence $z$ reduces to the nonzero vacuum.

\smallskip
\noindent\emph{Reduction before filling.}
Part~III of \cite[Section~5.1]{M} gives
$w(1_{a_0})b=0$ over $\kappa$. By
Section~\ref{app:projection-guide} the image
$y=\Phi(w(1_{a_0}))\in H^{0,0}(P(X_j)_\kappa)$ satisfies
$yb=0$. The filling result
\cite[Proposition~6.8]{OG} now gives
\[
 F_{X_j}(y)=\beta x,\qquad
 (h(\beta),q(\beta))=(2,2).
\]
The operator $\beta$ raises $\delta=h+q$ by four.
Since $y$ has bidegree $(0,0)$ and filling preserves
bidegree, $\delta(x)=0-(2+2)=-4$. The final evaluation over
$\kappa$ vanishes in negative $\delta$ and commutes with
$\beta$ by \cite[Theorem~15.2(4)]{O}. Consequently the
reduction of $z$ is zero, contradicting the first calculation.

For $J=(j_1,\ldots,j_r)$ with $r\geq1$, the recipient is
$X_J=X_{j_1}\#\cdots\#X_{j_r}$. The profile has $2^r$
coordinates and the denominator is $32^r$. After filling
and evaluating the first $r-1$ factors over $\kappa$,
each class $y_a\in H^{*,*}(P(X_{j_r})_\kappa)$ in the
decomposition of Section~\ref{app:separation} satisfies
$y_a b=0$ and $\delta(y_a)\leq0$. The same argument gives
$F_{X_{j_r}}(y_a)=\beta x_a$ with
$\delta(x_a)=\delta(y_a)-4<0$.

\section{The signed skein lasagna argument for
Theorem~\ref{thm:paired-tori} and Corollary~\ref{cor:no-inverse}}
\label{app:signed}

The proofs of Theorem~\ref{thm:paired-tori} and
Corollary~\ref{cor:no-inverse} use the same obstruction.
For the marked pair of parallel tori $\mathcal F$ in
the homotopy four-sphere $\Sigma$, the Lean formalization
of \cite{OL} establishes the inequality
\begin{equation}\label{eq:mathcalF}
 [\mathcal F]\ne 4e_\Sigma^{\mathrm s}.
\end{equation}
The main goal of this appendix is to prove that
$e_{\CPb}^{\mathrm s}\ne0$ and that every pair of
disjoint framed tori in $\CPb$ represents
$4e_{\CPb}^{\mathrm s}$.

Suppose that $W\#\Sigma$ is diffeomorphic to $\CPb$
for some oriented smoothing $W$ of $\CPb$.
The connected-sum formula of Section~\ref{app:lean}
then gives $e_W^{\mathrm s}\ne0$, so tensoring with
$e_W^{\mathrm s}$ preserves inequality (\ref{eq:mathcalF}),
giving a contradiction. Taking $W=\CPb$ proves the
exoticity assertion of Theorem~\ref{thm:paired-tori}.
Taking $W=\CPb\#\Sigma'$ rules out a connected-sum
inverse $\Sigma'$ of $\Sigma$, as asserted in
Corollary~\ref{cor:no-inverse}.

Sections~\ref{app:signed-lee} and~\ref{app:signed-cables}
develop the Lee filtration and cable calculations
needed to prove the nonvanishing of the empty class
in Section~\ref{app:signed-vacuum} and to evaluate
the two tori in Section~\ref{app:signed-tori}.
The argument is independent of
Sections~\ref{app:puncture-guide}--\ref{app:last-guide}
and Appendix~\ref{app:unmarked}.

\subsection{Signed fillings and connected sums}
\label{app:lean}

Orient the capped manifold $\Sigma$ of \cite{OL} as in
\emph{MarkedPair}, lines~\leanlines{ExoticSphere/MarkedPair}{19}{25}.
For the homeomorphism with $S^4$ see \emph{Recognition},
lines~\leanlines{ExoticSphere/Recognition}{120}{122}.
The pair $\mathcal F$ consists of copies of the marked torus
at two distinct points of the normal disk. The normal frames
of the two copies induce opposite orientations. The class $[\mathcal F]$ is
denoted by \texttt{marked} in \emph{ClosedSkein}
\cite[\emph{MarkedPair}, lines~\leanlines{ExoticSphere/MarkedPair}{33}{67},
and \emph{ClosedSkein}, lines~\leanlines{ExoticSphere/ClosedSkein}{22}{31}]{OL}.

For an oriented smooth four-manifold $W$ let $\mathcal L(W)$
be the complex vector space generated by fillings with compact
support in the interior of $W$. As in Section~\ref{app:fillings},
the surface may have boundary on input balls. In the signed
theory, the input balls are parametrized and ordered. The
defining relations are linearity in each label, ambient isotopy,
reparametrization of the balls
with the corresponding maps on labels, and substitution using
the signed ball operations of \cite{OL}. Interchanging adjacent
labels of homological degrees $h_1,h_2$ introduces the sign
$(-1)^{h_1h_2}$ \cite[\emph{LasagnaModule},
lines~\leanlines{Skein/LasagnaModule}{49}{146}]{OL}.
For a surface $F$ with homogeneous labels $v_i$ the degrees are
\[
 h=\sum_i h(v_i),\qquad q=\sum_i q(v_i)-\chi(F),\qquad
 \alpha=\Bigl[F+\sum_i C_i\Bigr]\in H_2(W;\Z),
\]
where $C_i$ caps the input link in the $i$th ball.
A ball operation for a surface $S$ has bidegree $(0,-\chi(S))$
\cite[\emph{EulerShift}, lines~\leanlines{Skein/EulerShift}{79}{84},
and \emph{EvaluationTransport},
lines~\leanlines{Skein/EvaluationTransport}{352}{353}]{OL}.
Thus the argument of Section~\ref{app:ordinary-gradings} gives
a well-defined summand $\mathcal L^{h,q}(W;\alpha)$.
An orientation-preserving diffeomorphism transports the framed
surface and the ball parametrizations. The input links and labels
in the transported coordinates are unchanged, so the map respects the
relations and preserves the empty class $e_W^{\mathrm s}$.

\begin{applemma}\label{lem:signed-sum}
For closed connected oriented smooth four-manifolds $W_1,W_2$,
disjoint union gives an isomorphism
\[
 \Psi^{\mathrm s}:\mathcal L(W_1)\otimes_{\mathbb C}\mathcal L(W_2)
       \longrightarrow\mathcal L(W_1\#W_2).
\]
If $e_{W_1}^{\mathrm s}\ne0$, the map
$v\mapsto\Psi^{\mathrm s}(e_{W_1}^{\mathrm s}\otimes v)$
is injective and sends $e_{W_2}^{\mathrm s}$ to
$e_{W_1\#W_2}^{\mathrm s}$.
\end{applemma}

\begin{proof}
The proof follows the cutting argument of
\cite[Section~7]{MN}. See also
\cite[Propositions~2.3.1--2.3.2 and Lemma~2.3.7]{RenThesis}.
Consider a separating $S^3$ in a closed oriented
four-manifold $W$ and fix a product collar
$S^3\times(-1,1)$. A \emph{cut} $\gamma=(t_\gamma,K_\gamma)$
specifies a level $t_\gamma\in(-1,1)$ and a framed link
$K_\gamma\subset S^3$ at that level.
Let $\mathcal L_{\mathrm{up}}(\gamma)$ and
$\mathcal L_{\mathrm{low}}(\gamma)$ denote the signed
relative skein modules of the portions of $W$ above
and below the cut $\gamma$, respectively. Near the cut,
the surface and the framing of a relative filling
agree with the product extension of $K_\gamma$.
The ambient isotopies defining the relative skein
modules are fixed in a neighborhood of each cut.
For $t_\gamma<t_\delta$, let $C(\gamma,\delta)$ denote
the signed relative skein module of the region between
the two cuts, with prescribed boundary links $K_\gamma$
and $K_\delta$.
Gluing along the common boundary gives
\[
 zc\in\mathcal L_{\mathrm{up}}(\gamma),\qquad
 ck\in\mathcal L_{\mathrm{low}}(\delta),
\]
for $z\in\mathcal L_{\mathrm{up}}(\delta)$,
$c\in C(\gamma,\delta)$ and
$k\in\mathcal L_{\mathrm{low}}(\gamma)$.

By signed excision
\cite[\emph{SeparatingCut/Coend},
lines~\leanlines{Skein/SeparatingCut/Coend}{139}{155}
and~\leanlines{Skein/SeparatingCut/Coend}{248}{253},
and \emph{SeparatingCut/Excision},
lines~\leanlines{Skein/SeparatingCut/Excision}{441}{458}]{OL},
$\mathcal L(W)$ is the quotient of
\[
 \bigoplus_\gamma
 \mathcal L_{\mathrm{up}}(\gamma)\otimes_{\mathbb C}
 \mathcal L_{\mathrm{low}}(\gamma)
\]
by the relations
\[
 (zc)\otimes k=z\otimes(ck).
\]
The inputs above a cut precede the inputs below the
cut. Reordering the inputs contributes the product
of the signs $(-1)^{h_i h_j}$ over all reversed pairs.

Call a cut $\gamma$ \emph{empty} if $K_\gamma=\varnothing$.
For empty cuts $f,e$ with $t_f<t_e$, the empty
cylinder spans $C(f,e)$. Indeed, the support of a
filling, including the input balls, is compact and
misses both ends of the region between the cuts.
By an isotopy supported in the interior, shrink the
input balls about their centers so that the projections
of the balls miss an open subset of $S^3$.
Since the projection of the surface has measure zero
in $S^3$, the entire support misses a vertical interval
$\{b\}\times(t_f,t_e)$. The complement of the interval
in the open region is diffeomorphic to $\mathbb R^4$,
so a coordinate ball contains the support.
Substitution gives the assertion since the empty-link
label space is spanned by the evaluation of the empty
filling \cite[\emph{TubeEvaluation},
lines~\leanlines{Skein/TubeEvaluation}{100}{119}]{OL}.

Next, $\mathcal L_{\mathrm{up}}(\gamma)$ is spanned by
classes $ua$ with $u\in\mathcal L_{\mathrm{up}}(e)$
and $a\in C(\gamma,e)$ for empty cuts $e$ above $\gamma$.
Choose a short open product collar above $\gamma$
containing no input balls. Remove a point of $S^3$
outside $K_\gamma$ and reparametrize the collar interval
by $\mathbb R$, with the middle level corresponding
to zero. In the resulting coordinates on
$\mathbb R^3\times\mathbb R$, choose a round ball
of radius $R$ centered at the origin containing
$K_\gamma\times\{0\}$ in the interior.
Every point $(x,s)$ of the intersection of
$K_\gamma\times\mathbb R$ with the boundary sphere
satisfies
\[
 s^2=R^2-\|x\|^2>0.
\]
Since the derivative of $\|x\|^2+s^2$ in the
$s$-direction is $2s\ne0$, the intersection is
transverse and disjoint from the equator.

Straighten the surface and the framing near the
boundary sphere, away from the equator.
The split-link spanning property expresses the
resulting label as a linear combination of evaluations
of fillings of the same bidegree for which both the
surface and the input balls miss the equatorial disk
\cite[\emph{BallSplitting},
lines~\leanlines{Skein/BallSplitting}{205}{217},
and \emph{EvaluationRelations},
lines~\leanlines{Skein/EvaluationRelations}{678}{690}]{OL}.
Substitution therefore gives a sum of fillings
admitting an empty cut at the middle level.
Similarly, $\mathcal L_{\mathrm{low}}(\gamma)$ is spanned
by classes $bv$ with $b\in C(f,\gamma)$ and
$v\in\mathcal L_{\mathrm{low}}(f)$ for empty cuts
$f$ below $\gamma$.

Consequently, bilinear maps $E_e$ on
$\mathcal L_{\mathrm{up}}(e)\times
\mathcal L_{\mathrm{low}}(e)$ for empty cuts $e$,
with values in a fixed vector space, define a linear
map on $\mathcal L(W)$ whenever adjoining an empty
cylinder to either side gives the same value.
Indeed, define
\[
 T_\gamma(ua,k)=E_e(u,ak).
\]
For a spanning element $k=bv$,
\[
 E_e(u,a(bv))=E_e(u,(ab)v)
 =E_f(u(ab),v)=E_f((ua)b,v),
\]
since $ab\in C(f,e)$ is a multiple of the empty
cylinder. In particular, if $\sum_i u_i a_i=0$,
where $a_i\in C(\gamma,e_i)$ for possibly different
empty cuts $e_i$, then
\[
 \sum_i E_{e_i}(u_i,a_i(bv))
 =E_f\Big(\Big(\sum_i u_i a_i\Big)b,v\Big)=0.
\]
Since the classes $bv$ span
$\mathcal L_{\mathrm{low}}(\gamma)$, the definition
of $T_\gamma$ is independent of the expansion in
$\mathcal L_{\mathrm{up}}(\gamma)$.
For $z=ua\in\mathcal L_{\mathrm{up}}(\delta)$,
associativity of gluing gives
\[
 T_\gamma(zc,k)
 =E_e(u,(ac)k)
 =E_e(u,a(ck))
 =T_\delta(z,ck).
\]
For an empty cut $\gamma$, compatibility with adjoining
empty cylinders gives $T_\gamma=E_\gamma$.

For a closed coordinate ball $B\subset W$, let
$W^\circ=W\setminus\operatorname{int}B$.
Inclusion induces an isomorphism
\[
 \mathcal L(W^\circ)\longrightarrow\mathcal L(W).
\]
Indeed, an ambient isotopy in the interior of
$W^\circ$ extends near the compact trace of a
filling to an ambient isotopy of $W$ by multiplying
the generating vector field by a cutoff function.
Choose a collar of concentric spheres just outside
$B$, with height increasing outwards.
At an empty cut $e$, extend the exterior filling
by the empty filling to $W^\circ$ and multiply by
the coefficient of the empty label obtained by
evaluating the interior ball.
The signed disk relations and the product cylinder
identity give well-defined maps $E_e$ satisfying
the preceding compatibility condition
\cite[\emph{DiskReading},
lines~\leanlines{Skein/DiskReading}{316}{323},
and \emph{EvaluationRelations},
lines~\leanlines{Skein/EvaluationRelations}{684}{690}]{OL}.

For a finite sum of fillings in $W^\circ$, choose
the collar disjoint from the supports.
The resulting map from $\mathcal L(W)$ to
$\mathcal L(W^\circ)$ recovers the original sum
after inclusion, proving injectivity.
Every class in $\mathcal L(W)$ is a sum of classes
glued at empty cuts since
$(ua)\otimes k=u\otimes(ak)$.
Substitution inside each bounding ball gives
surjectivity. Moving the interior labels past the
exterior labels contributes no sign whenever the
interior evaluation is nonzero, since the total
homological degree of the interior labels is then
zero. Inclusion preserves the empty class and all
three gradings, using the excision isomorphism
$H_2(W^\circ;\Z)\to H_2(W;\Z)$.

Apply the inclusion isomorphism to both summands
to define $\Psi^{\mathrm s}$ by disjoint union,
with the inputs in $W_1$ first.
Choose the height coordinate on the connected-sum
neck so that $W_1^\circ$ lies above $W_2^\circ$.
Every empty cut in the neck can be moved to the
middle level by an isotopy of the height coordinate,
so $\Psi^{\mathrm s}$ is surjective.
At an empty cut $e$, let $E_e$ be the tensor product
of the two classes obtained by adjoining empty caps
in $W_1$ and $W_2$. Using the fixed connected-sum
charts extended along the collar, adjoining an empty
cylinder leaves both capped classes unchanged.
The resulting linear map is a left inverse to
$\Psi^{\mathrm s}$ by cutting a disjoint union at
the middle level.

Finally, if $e_{W_1}^{\mathrm s}\ne0$, choose a
linear functional $\lambda$ with
$\lambda(e_{W_1}^{\mathrm s})=1$. Then
\[
 (\lambda\otimes\operatorname{id})
 (\Psi^{\mathrm s})^{-1}
 \bigl(\Psi^{\mathrm s}(e_{W_1}^{\mathrm s}\otimes v)\bigr)
 =v,
\]
proving injectivity. The disjoint union of two
empty fillings is the empty filling.
\end{proof}

\subsection{The Lee filtration and the signed maps}
\label{app:signed-lee}

To determine the signs of the maps between one-dimensional
Khovanov homology groups, choose a distinguished generator
of each group using Lee cohomology. The following calculation
also gives the coefficients needed for the evaluation of
two disjoint framed tori in
Section~\ref{app:signed-tori}.

\smallskip
\noindent\emph{The Lee complex and the Lee filtration.}
For a framed oriented link $K$, the \emph{Lee complex}
$C(K)$ is obtained from the cube of resolutions in
Section~\ref{app:ordinary-gradings} by replacing
$\mathbb C[X]/(X^2)$ with the \emph{Lee circle algebra}
\[
 A_{\mathrm{Lee}}=\mathbb C[X]/(X^2-1)
 =\mathbb C\,1\oplus\mathbb C\,X.
\]
As in \cite{Lee} and \cite[Definition~2.4]{Sano}, the
multiplication $m$, unit $\eta$, comultiplication $\Delta$
and counit $\epsilon_{\mathrm{Lee}}$ of the commutative
Frobenius algebra $A_{\mathrm{Lee}}$ are given by
\[
\begin{aligned}
 m(a\otimes b)&=ab, & \eta(1)&=1,\\
 \Delta(1)&=1\otimes X+X\otimes1,
 & \epsilon_{\mathrm{Lee}}(1)&=0,\\
 \Delta(X)&=X\otimes X+1\otimes1,
 & \epsilon_{\mathrm{Lee}}(X)&=1.
\end{aligned}
\]
The two new contributions to the Lee differential come
from $m(X\otimes X)=1$ and from the summand $1\otimes1$
in $\Delta(X)$. Both contributions lower the quantum degree by four.
Consequently, the subspaces $F_d C(K)$ spanned by the
generators of quantum degree at most $d$ form an
increasing \emph{filtration} by subcomplexes
\[
 \cdots\subseteq F_{d-1}C(K)\subseteq F_d C(K)
 \subseteq F_{d+1}C(K)\subseteq\cdots.
\]
The \emph{associated graded complex} in quantum degree $q$
is the quotient
\[
 \operatorname{gr}_q C(K)=F_q C(K)/F_{q-1}C(K).
\]
Passing to the quotient eliminates the terms of the
differential lowering the quantum degree, leaving the
Khovanov differential. Write
\[
 H^{h,q}(K)=H^h(\operatorname{gr}_q C(K))
\]
for the resulting Khovanov homology group
\cite[\emph{LeeDeformation},
lines~\leanlines{Skein/Khovanov/LeeDeformation}{338}{386}]{OL}.

The induced filtration on Lee cohomology is given by
\[
 F_d H^h(C(K))=
 \operatorname{im}\bigl(H^h(F_d C(K))\longrightarrow
 H^h(C(K))\bigr).
\]
The \emph{filtration degree} of a nonzero class is the
smallest integer $d$ such that the class has a cocycle
representative in $F_d C(K)$.

For example, the crossingless diagram of the zero-framed
unknot $U$ gives a complex with zero differential and
\[
 F_{-1}C(U)=F_0C(U)=\mathbb C\,1,\qquad
 F_1C(U)=A_{\mathrm{Lee}}.
\]
The classes represented by $1+X$ and $1-X$ both have
filtration degree $1$, with degree-one parts $X$ and
$-X$, respectively.

\smallskip
\noindent\emph{Maps induced by cobordisms.}
A movie describing a framed oriented cobordism
$S:K\to K'$ determines a filtered chain map $C(S)$
of shift $-\chi(S)$, meaning that
\[
 C(S)(F_q C(K))\subseteq F_{q-\chi(S)}C(K').
\]
For example, a cylinder has shift zero, a disk has
shift $-1$, and a pair of pants has shift $1$.
Passing to the associated graded complexes and taking
cohomology gives the \emph{projected map}
\[
 H_{\mathrm{proj}}(S):H^{h,q}(K)\longrightarrow
 H^{h,q-\chi(S)}(K').
\]
For a surface with no input balls, the projected label
is the class of the degree-$(-\chi(S))$ part of $C(S)(1)$
\cite[\emph{EvaluationTransport},
lines~\leanlines{Skein/EvaluationTransport}{340}{353}
and~\leanlines{Skein/EvaluationTransport}{391}{411}]{OL}.

Let $\Kh_{\mathrm s}^{h,q}(K)$ denote the Khovanov homology
of $K$ over $\mathbb C$ in bidegree $(h,q)$, with the
normalization of \cite{OL}. The group $\Kh_{\mathrm s}^{h,q}(K)$
is the space of labels of bidegree $(h,q)$ for an input ball
with boundary link $K$. The subscript $\mathrm s$ indicates that the signs
of the cobordism maps are fixed consistently.
Let
\[
 G_{K,h,q}:H^{h,q}(K)\longrightarrow
 \Kh_{\mathrm s}^{h,q}(K)
\]
be the isomorphism called \texttt{gradedEquiv} in \cite{OL}.

The signed map satisfies
\[
 H_{\mathrm{signed}}(S)=G_{K',h,q-\chi(S)}\,
 H_{\mathrm{proj}}(S)\,G_{K,h,q}^{-1}.
\]
For several input balls, each input requires one inverse
change of coordinates. The same formula holds for
reparametrizations with shift zero
\cite[\emph{EvaluationTransport},
lines~\leanlines{Skein/EvaluationTransport}{137}{187},
\leanlines{Skein/EvaluationTransport}{224}{292}
and~\leanlines{Skein/EvaluationTransport}{727}{756}]{OL}.
Since the changes of coordinates cancel at each common
boundary under composition, applying $G$ to every label
identifies the two presentations of $\mathcal L(W)$
and leaves fillings without input balls unchanged.
The subsequent calculations use projected coordinates.

\smallskip
\noindent\emph{Lee orientation classes.}
The elements $p_\sigma=(1+\sigma X)/2$ for $\sigma=\pm1$
form a basis of orthogonal idempotents in $A_{\mathrm{Lee}}$.
Indeed, $X^2=1$ and the formulas above give
\[
\begin{gathered}
 p_\sigma p_\tau=\delta_{\sigma,\tau}p_\sigma,\qquad
 \epsilon_{\mathrm{Lee}}(p_\sigma)=\frac{\sigma}{2},\\[3pt]
 \Delta(p_\sigma)
 =\frac12\bigl(\Delta(1)+\sigma\Delta(X)\bigr)
 =\frac{\sigma}{2}(1+\sigma X)\otimes(1+\sigma X)
 =2\sigma\,p_\sigma\otimes p_\sigma.
\end{gathered}
\]

A \emph{Lee state} consists of a resolution of the link
diagram as in Section~\ref{app:ordinary-gradings} together
with a label $p_\sigma$ on each resolution circle.
Thus merging circles of different signs gives zero,
while splitting a circle preserves the sign of the original
circle on both resulting circles.
A state is \emph{isolated} if the differential of the state
is zero and the coefficient of the state in the differential
of every other state is zero. The isolated states correspond
to choices of orientations on the components of $K$. For each
choice of orientations, resolve the crossings in the orientation-preserving
manner and assign signs to the resulting circles by the
checkerboard coloring rule of \cite[Algorithm~2.8]{Sano}.
The remaining states form a contractible complex.
Consequently, for a link with $n$ components, the $2^n$
Lee orientation classes form a basis of Lee cohomology
\cite[Section~4.4]{Lee},
\cite[\emph{MatchedDifferential},
lines~\leanlines{Skein/Lee/MatchedDifferential}{279}{322}]{OL}.

Let $\epsilon$ assign $0$ or $1$ to each component of
$K$, with $1$ indicating reversal of the given orientation
of the component.
Write $x_K(\epsilon)$ for the corresponding orientation
class with the normalization of \cite{OL}, and let
$x_K=x_K(0)$. In particular, $x_K$ has homological
degree zero.

For a single circle, normalize the basis vectors $p_\sigma$
with respect to the Frobenius bilinear pairing
$\langle a,b\rangle=\epsilon_{\mathrm{Lee}}(ab)$.
Since
\[
 \langle p_\sigma,p_\tau\rangle
 =\delta_{\sigma,\tau}\frac{\sigma}{2},
\]
the vectors $r_\sigma p_\sigma$ form an orthonormal basis
provided that $r_\sigma^2=2\sigma$. Following \cite{OL},
choose
\[
 r_1=\sqrt{2},\qquad r_{-1}=\mathrm i\sqrt{2},
 \qquad \mathrm i^2=-1.
\]
The change of basis at each cube vertex includes an
additional nonzero scalar. Thus the normalization fixes
a particular generator of each Lee orientation line
\cite[\emph{ColoringFiltration},
lines~\leanlines{Skein/Lee/ColoringFiltration}{17}{65},
\emph{OrientedDiagrams},
lines~\leanlines{Skein/Lee/OrientedDiagrams}{422}{437},
and \emph{CubeComparison},
lines~\leanlines{Skein/SignedMovie/CubeComparison}{198}{302}]{OL}.

\smallskip
\noindent\emph{Coefficients of the surface maps.}
For a fixed diagram of $K$, each orientation assignment
$\epsilon$ has an associated \emph{phase}
\[
 \theta_K(\epsilon)\in\{1,-1,\mathrm i,-\mathrm i\},
 \qquad \theta_K(0)=1.
\]
The phase records the normalization relative to the
original orientation state and is computed from the
cups, caps and crossings of the diagram
\cite[\emph{RelativePhase},
lines~\leanlines{Skein/LeePhase/RelativePhase}{84}{121}]{OL}.

For a cobordism $S:K\to K'$, an \emph{extension} of
orientation assignments $\epsilon,\epsilon'$ on the
boundary links is a choice of $0$ or $1$ on each
connected component of $S$ agreeing with the prescribed
boundary assignments. Let $S_1$ be the union of the
components assigned $1$. The coefficient of
$x_{K'}(\epsilon')$ in the image of $x_K(\epsilon)$
in Lee cohomology is given by the \emph{state sum}
\[
 \sum_{\text{extensions}}
 \frac{\theta_K(\epsilon)}{\theta_{K'}(\epsilon')}\,
 \mathrm i^{-\chi(S_1)}
\]
\cite[\emph{MovieStateSum},
lines~\leanlines{Skein/Lee/MovieStateSum}{501}{509},
\leanlines{Skein/Lee/MovieStateSum}{808}{811}
and~\leanlines{Skein/Lee/MovieStateSum}{878}{887}]{OL}.
The general state-sum formula in \cite{OL} includes
an additional term in the exponent accounting for
orientation reversals at the endpoints of a tangle.
Since $K$ and $K'$ are closed links, there are no
endpoints, and the additional term vanishes.
The same formula applies to ball operations since
straightening the collars and perturbing the movie
relative to the ends of the movie preserve the connected
components and the Euler characteristic of each component
\cite[\emph{ConicalMovies},
lines~\leanlines{Skein/Projection/ConicalMovies}{496}{504},
and \emph{ClosedMovieMap},
lines~\leanlines{Skein/Projection/ClosedMovieMap}{377}{395}]{OL}.

If every component of $S$ meets the incoming link $K$,
the zero assignment on $K$ extends uniquely to the
zero assignment on $S$. Both phases are then $1$ and
$S_1=\varnothing$, so
\[
 H^0(C(S))(x_K)=x_{K'}.
\]
The formula applies in particular to motions of framed links.

If $S$ has no input balls, each choice of $S_1$
contributes
\[
 \mathrm i^{-\chi(S_1)}
 \frac{x_{K'}(\epsilon')}{\theta_{K'}(\epsilon')}.
\]
For example, let $S$ be an annulus with both boundary
circles $K_1$ and $K_2$ outgoing. Since $S$ is connected,
$S$ admits precisely two orientations.
Retaining the given orientation induces
$\epsilon'(K_1)=\epsilon'(K_2)=0$, while reversing the
orientation induces $\epsilon'(K_1)=\epsilon'(K_2)=1$.
Since the annulus has
Euler characteristic zero, both coefficients are $1$
in the rescaled basis
$x_{K'}(\epsilon')/\theta_{K'}(\epsilon')$.
Adding a handle changes the Euler characteristic to
$-2$, so the coefficient of the reversed orientation
becomes $\mathrm i^2=-1$. The change of coefficient explains
the signs in Section~\ref{app:signed-tori}.

\smallskip
\noindent\emph{Passage to Khovanov homology.}
The following lemma recovers a distinguished Khovanov
label from a Lee orientation class by extracting the part
of highest quantum degree from a representative.

\begin{applemma}\label{lem:signed-leading}
Suppose $x_K$ has filtration degree $d$ and
$\dim_{\mathbb C}H^{0,d}(K)=1$. The degree-$d$ part
of any cocycle in $F_d C^0(K)$ representing $x_K$
determines the same nonzero class $u_K\in H^{0,d}(K)$.
More generally, if a cocycle $y\in F_d C^0(K)$ satisfies
\[
 [y]\equiv a x_K\pmod{F_{d-1}H^0(C(K))},
\]
the degree-$d$ part of $y$ represents $a u_K$.
\end{applemma}

\begin{proof}
Choose a cocycle $x\in F_d C^0(K)$ representing $x_K$.
If the image of $x$ in $\operatorname{gr}_d C(K)$ were a
coboundary, some $z\in F_d C^{-1}(K)$ would satisfy
\[
 x-\partial_{\mathrm{Lee}}z\in F_{d-1}C^0(K).
\]
A representative in $F_{d-1}C^0(K)$ would
contradict the filtration degree of $x_K$.
Let $u_K$ be the resulting nonzero class in $H^{0,d}(K)$.

By one-dimensionality, the degree-$d$ part of $y$
represents $b u_K$ for some $b\in\mathbb C$. The
degree-$d$ part of $y-bx$ is therefore a coboundary.
The same argument gives
$[y]-b x_K\in F_{d-1}H^0(C(K))$. Subtracting the
assumed congruence gives
\[
 (a-b)x_K\in F_{d-1}H^0(C(K)).
\]
Since $x_K$ has filtration degree $d$, $a=b$.
Taking $y$ to be another representative of $x_K$
proves independence of the representative.
\end{proof}

Suppose the hypotheses of Lemma~\ref{lem:signed-leading}
hold for $K$ and $K'$ in degrees $d$ and $d'=d-\chi(S)$,
respectively. Suppose further that every connected component
of $S$ meets the incoming link $K$. By the state sum above,
if $x\in F_dC^0(K)$ is a cocycle representing $x_K$, then
$C(S)(x)\in F_{d'}C^0(K')$ represents $x_{K'}$.
Taking the degree-$d'$ part of $C(S)(x)$ and applying
Lemma~\ref{lem:signed-leading} gives
\[
 H_{\mathrm{proj}}(S)u_K=u_{K'}.
\]
In particular, the coefficient of the distinguished
generator $u_{K'}$ is exactly $1$, a fact needed in
Section~\ref{app:signed-vacuum}.

\subsection{The extreme quantum degree of the cables}
\label{app:signed-cables}

Recall from Section~\ref{app:cable-presentation} that the
disk bundle $D(-1)$ is obtained by attaching a two-handle
along the $(-1)$-framed unknot. Let $L_r$ be the cable
consisting of $r$ parallel copies of the unknot in each
orientation, with $L_0=\varnothing$.

In the calculation of $\mathcal L^{0,0}(\CPb;0)$, a surface
meeting the cocore in $r$ points of each sign contributes
$2r$ core disks. Since the disks contribute $-2r$ to
the quantum degree, the corresponding label in the
zero-handle must have quantum degree $2r$. The next lemma
shows that the space of labels in the required bidegree
is one-dimensional, and Lemma~\ref{lem:signed-leading}
supplies a distinguished generator.

The analogous calculation is also needed for $L_r\sqcup U$,
where $U$ is a split zero-framed unknot. Let
\[
 D_r:L_r\sqcup U\longrightarrow L_r
\]
be the cobordism consisting of product cylinders on $L_r$
and a disk capping $U$.

\begin{applemma}\label{lem:signed-cables}
Let $d=2r$ for $K=L_r$ and $d=2r+1$ for
$K=L_r\sqcup U$. Then
\[
 H^{0,q}(K)=0\quad(q>d),\qquad
 \dim_{\mathbb C}H^{0,d}(K)=1,
\]
and the Lee orientation class $x_K$ has filtration
degree $d$.
\end{applemma}

\begin{proof}
First consider $K=L_r$ with $r>0$.

\smallskip
\noindent\emph{Grading conventions.}
As explained in Section~\ref{app:ordinary-cable}, the
total framing of $L_r$ is $-(r-r)^2=0$. Thus the
quantum grading requires no framing correction.
The cube of resolutions in \cite{OL} uses the mirror
diagram and reverses the classical quantum grading
\cite[\emph{Resolution},
lines~\leanlines{Skein/Khovanov/Resolution}{52}{69}
and~\leanlines{Skein/Khovanov/Resolution}{631}{642},
\emph{Cube},
lines~\leanlines{Skein/Khovanov/Cube}{188}{203},
and \emph{Framing},
lines~\leanlines{Skein/SignedMovie/Framing}{489}{501}]{OL}.

To check the crossing sign, first orient all strands in
the braid direction. Choose positively oriented coordinates
$(x,y,z)$ with $x$ along the braid and $z$ the height.
Near a crossing, write the two strands as
\[
 \gamma_1(x)=(x,y_1(x),z_1(x)),\qquad
 \gamma_2(x)=(x,y_2(x),z_2(x)),
\]
with the upper strand listed first. Let
\[
 a(x)=y_1(x)-y_2(x),\qquad b(x)=z_1(x)-z_2(x).
\]
At the crossing, $a=0$ and $b>0$.
The determinant of the tangent vectors projected onto
the $xy$-plane is
\[
 \det\begin{pmatrix}
 1&1\\
 y_1'&y_2'
 \end{pmatrix}
 =y_2'-y_1'=-a'.
\]
On the other hand, the angular velocity of the relative
position vector $a+\mathrm i b$ at the crossing is
\[
 \frac{d}{dx}\arg(a+\mathrm i b)
 =\operatorname{Im}\left(
 \frac{a'+\mathrm i b'}{a+\mathrm i b}\right)
 =\frac{ab'-ba'}{a^2+b^2}
 =-\frac{a'}{b}.
\]
Since $b>0$, the determinant and the angular velocity
have the same sign. In the standard braid diagram of a
negative full twist, the relative position vector of each
pair of strands rotates through an angle of $-2\pi$ with
negative angular velocity. Hence every crossing has negative
sign. Taking the mirror interchanges the upper and lower
strands at each crossing. The resulting exchange of the
two columns reverses the sign of the determinant.
Consequently, the negative full twist becomes a positive
full twist in the mirror convention
\cite[\emph{Resolution},
lines~\leanlines{Skein/Khovanov/Resolution}{52}{56}]{OL}.

Let $T(2r,2r)_{r,r}$ denote the closure of a positive
full twist on $2r$ strands with the orientations of
$r$ components reversed. The mirror convention gives
\[
 H^{h,q}(L_r)\cong
 \Kh^{h,-q}(T(2r,2r)_{r,r};\mathbb C).
\]
Similarly, $F_d C(L_r)$ corresponds to the subcomplex
of the classical Lee complex of the mirror consisting
of terms of quantum degree at least $-d$.

\smallskip
\noindent\emph{The Khovanov homology calculation.}
Let $n_+$ and $n_-$ denote the numbers of positive and
negative crossings in a link diagram. In the classical
Khovanov convention, the normalization shifts the
homological and quantum degrees by $-n_-$ and
$n_+-2n_-$, respectively. Consequently, changing a
positive crossing to a negative crossing by reversing
the orientation of one strand changes the normalization
by $(-1,-3)$.

In the positive full twist, every pair of components
crosses twice. Reversing the orientations of $r$ of the
$2r$ components changes the signs of exactly $2r^2$
crossings, since $r^2$ pairs have exactly one component
reversed. The total change in bidegree
is therefore
\[
 (-2r^2,-6r^2).
\]

For the original braid orientation, the least quantum
degree in homological degree $2r^2$ is $6r^2-2r$, and
the group in the resulting bidegree has rank one
\cite[Theorem~2.1(i) and Corollary~2.2]{RenLee}.
Applying the grading shift gives
\[
 (2r^2,6r^2-2r)+(-2r^2,-6r^2)=(0,-2r).
\]
Reversing the quantum grading now gives
\[
 H^{0,q}(L_r)=0\quad(q>2r),\qquad
 \dim_{\mathbb C}H^{0,2r}(L_r)=1.
\]

\smallskip
\noindent\emph{The Lee filtration degree.}
By definition, $x_{L_r}$ is the Lee class associated with
the prescribed orientation of $L_r$. Under the mirror
convention, the prescribed orientation corresponds to
the orientation of $T(2r,2r)_{r,r}$. By
\cite[Theorem~1.1 and Section~2.2]{RenLee}, the classical
filtration degree of $x_{L_r}$ is
\[
 s(T(2r,2r)_{r,r})-1=(1-2r)-1=-2r,
\]
where $s$\/ denotes the Beliakova--Wehrli extension of
Rasmussen's $s$-invariant to oriented links \cite{BW}.
Reversing the quantum grading gives filtration degree
$2r$ in the mirror convention.

For $r=0$, the complex of the empty link is $\mathbb C$
concentrated in bidegree $(0,0)$, with
$x_\varnothing=1$. The assertions therefore hold
for all $r\geq0$.

\smallskip
\noindent\emph{Adding a split unknot.}
The split-link isomorphism and the two quantum degrees
$-1$ and $1$ of the zero-framed unknot give
\[
 H^{0,q}(L_r\sqcup U)\cong
 H^{0,q+1}(L_r)\oplus H^{0,q-1}(L_r).
\]
Consequently, the largest quantum degree in homological
degree zero is $2r+1$, and the corresponding group is
one-dimensional.

To determine the filtration degree of
$x_{L_r\sqcup U}$, first observe that the vanishing of
$H^{0,q}(L_r\sqcup U)$ for $q>2r+1$ implies that every
Lee cohomology class in homological degree zero has a
representative in $F_{2r+1}C(L_r\sqcup U)$. Indeed,
if the highest quantum degree of a representative
exceeds $2r+1$, the highest-degree part is a coboundary
in the associated graded complex. Subtracting a suitable
Lee coboundary removes the highest-degree part, as in the proof of
Lemma~\ref{lem:signed-leading}. Repeating the procedure
gives the desired representative.

On the other hand, every connected component of the
capping cobordism $D_r$ meets the incoming link
$L_r\sqcup U$.  Hence
Section~\ref{app:signed-lee} gives
\[
 H^0(C(D_r))(x_{L_r\sqcup U})=x_{L_r}.
\]
Since $\chi(D_r)=1$, the map $C(D_r)$ lowers the
filtration by one. A representative of $x_{L_r\sqcup U}$
in $F_{2r}C(L_r\sqcup U)$ would therefore give a
representative of $x_{L_r}$ in $F_{2r-1}C(L_r)$,
contradicting the filtration degree $2r$ established
above. Thus $x_{L_r\sqcup U}$ has filtration degree
$2r+1$.
\end{proof}

\subsection{The empty filling of \texorpdfstring{$\CPb$}{-CP2}}
\label{app:signed-vacuum}

\begin{appprop}\label{prop:signed-vacuum}
In the signed theory,
$\mathcal L^{0,0}(\CPb;0)=\mathbb C e_{\CPb}^{\mathrm s}$, and\/ 
$e_{\CPb}^{\mathrm s}\ne0$.
\end{appprop}

\begin{proof}
The strategy is to associate a scalar $c\in\mathbb C$
to each filling of tridegree $(0,0,0)$ by evaluating
the filling in the four-ball that is complementary to a small open
tubular neighborhood of a projective line
$H_\infty\subset\CPb$.
The main step is to prove that $c$ remains unchanged
under the creation or cancellation of a pair of
oppositely signed intersection points with $H_\infty$.
The resulting linear functional takes the value $1$
on $e_{\CPb}^{\mathrm s}$, proving nonvanishing.
The same local calculation shows that every filling
of tridegree $(0,0,0)$ represents $c\,e_{\CPb}^{\mathrm s}$.

Let $\rho$ denote the radial coordinate in the fibers
of the normal disk bundle $D(-1)$ of $H_\infty$.
For sufficiently small $a>0$, let $B_a$ be the
four-ball that is complementary to $\{\rho<a\}$.
Choose compatible parametrizations so that $B_a$
is a concentric subball of $B_b$ whenever $0<b<a$.
The boundary circles of the normal disks are Hopf
fibers in $\partial B_a$. Moving the base point
slightly in $H_\infty$ gives a nearby Hopf fiber
as a push-off of the original fiber. Reversing
the complex orientation changes the linking number
of the fiber and the push-off from $1$ to $-1$,
so the induced framing coefficient is $-1$.

\smallskip
\noindent\emph{The coefficient.}
Move the centers of the input balls off $H_\infty$ by a
small ambient isotopy, then shrink the balls until all
input balls are disjoint from $H_\infty$.
Make the surface transverse to $H_\infty$ and choose
$a>0$ sufficiently small. Near each intersection point
the surface is a graph over the normal disk to $H_\infty$.
Straighten the graphs to fibers using disjoint
neighborhoods and a radial cutoff. Contraction of each
disk to the center in a local trivialization deforms
the normal frame to a constant frame, with the
adjustment made in a collar.

All input balls now lie in $\operatorname{int}B_a$.
Choose a closed disk $\Delta\subset H_\infty$ containing
all intersection points in the interior. The bundle
over $\Delta$ is a two-handle attached to $B_a$,
with cocore $\Delta$ and fiber disks parallel to the
core. 

For a filling of tridegree $(0,0,0)$, the algebraic
intersection number with $H_\infty$ is zero, giving
$r$ fibers of each sign. Move the signed points and
frames to prescribed positions and evaluate the filling
inside $B_a$ in the projected coordinates of
Section~\ref{app:signed-lee}. Since the exterior disks
contribute $-2r$ to the quantum degree,
Lemmas~\ref{lem:signed-leading} and~\ref{lem:signed-cables}
give a unique label of the form
\[
 c\,u_{L_r}\in H^{0,2r}(L_r),\qquad c\in\mathbb C.
\]
Assign the coefficient $c$ to the filling and assign
zero to fillings of every other tridegree.

\smallskip
\noindent\emph{Regular intervals.}
Changing the radius after straightening adds product
cylinders. The graph straightening can be performed
in families by restricting to smaller disks.
Different choices of positions and frames differ by
a motion of the framed cable $L_r$. Every component
of the resulting cylinder cobordism meets the incoming
link $L_r$, so the projected map fixes $u_{L_r}$ by
Section~\ref{app:signed-lee} and
Lemma~\ref{lem:signed-leading}. Thus substitution
leaves $c$ unchanged.

During an isotopy between transverse fillings, the
paths of the centers of the input balls can be
perturbed relative to the endpoints to miss $H_\infty$
by general position, since $1+2<4$.
By compactness, shrink the input balls to remain
disjoint from $H_\infty$ throughout the isotopy.
Let $F_t$ denote the surface at time $t\in[0,1]$.
For a generic isotopy, the \emph{trace}
\[
 \bigcup_{t\in[0,1]} F_t\times\{t\}
 \subset\CPb\times[0,1]
\]
meets $H_\infty\times[0,1]$ transversely in a compact
one-manifold on which the time coordinate is a Morse
function with distinct critical values.
On each interval of regular values, the intersection
points move with their signs and frames, so the
preceding cylinder calculation preserves the
coefficient $c$.

\smallskip
\noindent\emph{Invariance across a tangency.}
Translate the critical value to $t=0$ and reverse
time if necessary. Choose local base and normal
coordinates $(x,v;u,w)$ with $H_\infty=\{u=w=0\}$
and $\rho^2=u^2+w^2$. Since the normal projection
has rank one at the tangency, the family of surfaces
can be written locally as
\[
 (u,v)\longmapsto(g(u,v,t),v;u,h(u,v,t)).
\]
Transversality of the trace gives
$\partial_t h(0,0,0)\ne0$, so the implicit function
theorem gives the intersection curve as
$u=0$ and $t=\varphi(v)$.
Since the restriction of time to the intersection
curve has a nondegenerate local minimum at the origin,
the Morse lemma gives $\varphi(v)=v^2$ after a change
of the base coordinate $v$.
Hence
\[
 h(0,v,t)=\lambda(v,t)(v^2-t),
\]
where $\lambda(v,t)>0$ after choosing the sign of $w$.

Let $\beta(u,v)$ be a smooth cutoff function supported
in the coordinate neighborhood, with $0\leq\beta\leq1$
and $\beta=1$ near the origin. For $s\in[0,1]$, let
\[
 (g_s,h_s)=(1-s\beta)(g,h)+s\beta\,(u,v^2-t).
\]
The surfaces remain graphs over $(u,v)$, and on $u=0$,
\[
 h_s(0,v,t)=\lambda_s(v,t)(v^2-t),\qquad
 \lambda_s(v,t)=(1-s\beta(0,v))\lambda(v,t)
                  +s\beta(0,v)>0.
\]
At each intersection point the Jacobian determinant
of the normal projection is
\[
 \det\begin{pmatrix}
 1&0\\
 \partial_u h_s&\partial_v h_s
 \end{pmatrix}
 =2v\lambda_s(v,t).
\]
Thus all regular intersections remain transverse
with unchanged signs. Isotopy extension transports
the normal frames, and the regular-interval argument
preserves the coefficient at each regular endpoint.
The local model near the tangency is therefore
\[
 (u,v)\longmapsto(u,v;u,v^2-t).
\]

After shortening the time interval, straighten the
remaining $2r$ transverse intersections and their
normal frames simultaneously away from the tangency.
By the regular-interval argument, the corresponding
framed fibers may be held fixed.

Choose $a>0$ sufficiently small and then choose
$0<b<\delta<a$ so that the local calculation for
$|t|\leq\delta$ and $\rho\leq a$ takes place where
$\beta=1$. For every $|t|\leq\delta$, the portion
of the local model over the normal disk of radius
$a$ is a disk. Indeed,
\[
 u^2+(v^2-t)^2\leq a^2
 \iff
 \frac{u^2}{a-t+v^2}+v^2\leq a+t,
\]
and the change of coordinates
$(u,v)\mapsto(u/\sqrt{a-t+v^2},v)$ identifies
the region with a disk. Since
\[
 \nabla\bigl(u^2+(v^2-t)^2\bigr)
 =(2u,4v(v^2-t)),
\]
the only possible critical values of the squared
normal radius are $0$ and $t^2$, both less than
$a^2$. Thus the surface remains transverse to
$\partial B_a$.

The boundary of the disk is a graph over a simple
closed curve in the base, and the normal direction
misses $(0,-a)$ on the circle of radius $a$.
Hence the boundary is a split unknot $U$ in a
three-ball disjoint from the old parallels.
The framing is zero since the disk at $t=-\delta$
is framed and lies in a local four-ball with boundary
containing the three-ball.

The boundary links on $\partial B_a$ form a framed
isotopy of $L_r\sqcup U$. Extend the inverse boundary
motion to a collar of $\partial B_a$ disjoint from
$\partial B_b$ and all input balls. After straightening
the product collars, the restrictions of the two
fillings to $B_a$ are isotopic relative to the
boundary and give the same label, as in the disk
move of \cite[Section~4, Figure~2]{MN}.

At radius $b$ the local model is empty for
$t=-\delta$. For $t=\delta$, the portion over
$u^2+w^2\leq b^2$ consists of two disks given by
\[
 v=\pm\sqrt{\delta+w}.
\]
The Jacobian determinant $2v$ gives opposite
intersection signs. Straighten the two graphs and
their normal frames over the disk of radius $b$,
using a cutoff supported in a disk of radius $b'$
with $b<b'<\delta$. The resulting fiber disks give
the two new framed parallels in $L_{r+1}$ without
changing the filling in $B_a$.

Thus in $B_b\setminus\operatorname{int}B_a$ the
circle $U$ is capped by a disk before the change
and joined by a pair of pants to the two new circles
afterwards. Together with the product cylinders on
$L_r$, the disk and the pair of pants give the
respective cobordisms
\[
 D_r:L_r\sqcup U\longrightarrow L_r,\qquad
 Z_r:L_r\sqcup U\longrightarrow L_{r+1}.
\]
Before the change, the $2r+1$ exterior disks
contribute $-(2r+1)$ to the quantum degree.
Consequently, evaluation inside $B_a$ gives a
common label
\[
 w_0=c_0u_{L_r\sqcup U}\in H^{0,2r+1}(L_r\sqcup U)
\]
by Lemmas~\ref{lem:signed-leading}
and~\ref{lem:signed-cables}.

Every component of both cobordisms meets the incoming
link $L_r\sqcup U$. The disk and the pair of pants
have Euler characteristics $1$ and $-1$, giving
quantum degree shifts $-1$ and $1$, respectively.
By Section~\ref{app:signed-lee} and
Lemma~\ref{lem:signed-leading},
\[
 H_{\mathrm{proj}}(D_r)w_0=c_0u_{L_r},\qquad
 H_{\mathrm{proj}}(Z_r)w_0=c_0u_{L_{r+1}}.
\]
Hence the coefficient is unchanged across the
critical value, including when $r=0$.

\smallskip
\noindent\emph{Descent and nonvanishing.}
For substitution in an input ball $B_i$, arrange
the original filling as above and apply the same
ambient isotopy to the filling obtained by substitution.
Since $B_i\subset\operatorname{int}B_a$, both fillings
agree outside $B_a$ and have the same evaluation
inside $B_a$ by substitution in the four-ball.
A common cut also gives linearity in each label
and invariance under reparametrization.
Interchanging two adjacent input labels of
homological degrees $h_1,h_2$ multiplies the
evaluation, and hence $c$, by the Koszul sign
$(-1)^{h_1h_2}$ prescribed in Section~\ref{app:lean}.
Since all defining relations preserve the tridegree,
the coefficient $c$ defines a linear functional
on $\mathcal L(\CPb)$.
The empty filling has no intersections with
$H_\infty$ and has label $u_\varnothing=1$.
Hence the functional takes the value $1$ on
$e_{\CPb}^{\mathrm s}$, proving that
$e_{\CPb}^{\mathrm s}\ne0$.

\smallskip
\noindent\emph{Spanning.}
Let $E_r$ denote the filling obtained by restoring
the $2r$ fiber disks to the label $u_{L_r}$.
Changing the radius or moving the signed points
and frames leaves $[E_r]$ unchanged by the
cylinder calculation above.

For each $r$, choose a base disk disjoint from
the $2r$ prescribed points and repeat the local
model at a critical value over the chosen disk.
Keep the original $2r$ fiber disks fixed.
After the preceding collar adjustment, the framed
surfaces agree on a common product collar of
$\partial B_a$. Relative isotopy extension gives
an ambient isotopy of $\CPb$ equal to the identity
on a neighborhood of $B_a$.

Let $F_t$ denote the resulting filling with
$B_a$ as the single parametrized input ball
and with label $u_{L_r\sqcup U}$ throughout
the isotopy. Then
\[
 [E_r]=[F_{-\delta}]=[F_\delta]=[E_{r+1}].
\]
The middle equality follows from ambient isotopy.
The first and last equalities follow from substitution
inside $B_b$ and the respective calculations of
$H_{\mathrm{proj}}(D_r)$ and $H_{\mathrm{proj}}(Z_r)$.
Since $[E_0]=e_{\CPb}^{\mathrm s}$, induction and
substitution express every filling of tridegree
$(0,0,0)$ as $c\,e_{\CPb}^{\mathrm s}$.
\end{proof}

\subsection{The class of two disjoint framed tori}
\label{app:signed-tori}

\begin{appprop}\label{prop:signed-tori}
Let $T_1,T_2$ be disjoint smoothly embedded framed tori in
$\CPb$. With no input balls, the corresponding filling satisfies
$[T_1\sqcup T_2]=4e_{\CPb}^{\mathrm s}$
in $\mathcal L(\CPb)$.
\end{appprop}

\begin{proof}
Both tori have square zero because both normal bundles are
trivial. Since the intersection form of $\CPb$ is $(-1)$,
each torus represents zero in $H_2(\CPb;\Z)$.
Make $T_1\sqcup T_2$ transverse to $H_\infty$ and straighten
the surfaces and normal frames as in
Proposition~\ref{prop:signed-vacuum}.
Choose a closed disk $\Delta\subset H_\infty$ containing
all intersection points in the interior of $\Delta$.
In product coordinates $D^2\times D^2$ on the two-handle
attached to $B_a$, the cocore is $\Delta=\{0\}\times D^2$.
Each $T_j$ meets $\Delta$ in equal numbers $r_j$ of
positive and negative points. Let $r=r_1+r_2$.
Pair the positive and negative points separately on each torus.
Number all pairs from $1$ to $r$ and let $I_j$ be the set of
indices belonging to $T_j$.

The portions of $T_1,T_2$ in the zero-handle give a surface
with outgoing link $L_r$. To calculate the surface label, first
compare the Lee orientation classes obtained by reversing
both circles in any collection of pairs. For
$J\subseteq\{1,\ldots,r\}$ let $\epsilon_J$ reverse exactly
the pairs indexed by $J$ and write
\[
 v_J=\frac{x_{L_r}(\epsilon_J)}{\theta_{L_r}(\epsilon_J)},
 \qquad v_\varnothing=x_{L_r}.
\]
Using the same outgoing diagram of $L_r$ throughout fixes
the phases in the definition of $v_J$. Each reversal preserves the
number of components of each orientation, giving homological
degree zero by the calculation in Lemma~\ref{lem:signed-cables}.

\smallskip
\noindent\emph{Auxiliary annuli.}
Using the $(-1)$-framing, identify a tubular neighborhood
of the attaching unknot with $S^1\times D^2$.
For each $i\in I_j$, let $(0,p_i^+)$ and $(0,p_i^-)$
be the positive and negative intersection points of $T_j$
with the cocore $\{0\}\times D^2$ in the $i$th pair.
The corresponding core-parallel disks
$D^2\times\{p_i^\pm\}$ have boundary circles
$S^1\times\{p_i^\pm\}$ meeting the normal disk
$\{1\}\times D^2$ at $(1,p_i^\pm)$.
Identifying the normal disk with $D^2$ by projection
onto the second factor, join $p_i^+$ to $p_i^-$ by
an embedded arc $\gamma_i$ in the interior of $D^2$.
Choose the arcs successively for $i=1,\ldots,r$.
Since a finite collection of disjoint embedded arcs
lying entirely in the interior of a disk does not
separate the disk, each new arc can be chosen to avoid
the previously chosen arcs and all remaining points.
The products $S^1\times\gamma_i$ give $r$ disjoint
annuli. The union of the annuli has boundary $L_r$.
Push the interiors of the annuli into the zero-handle,
keeping $L_r$ fixed.

For $S\subseteq\{1,\ldots,r\}$, add a trivial handle
to the interior of each annulus indexed by $S$, using
pairwise disjoint four-balls. Each handle increases
the genus of the annulus from zero to one without changing
the boundary or the prescribed boundary framing.

The obstruction to extending the prescribed framing over
each connected component is the relative normal Euler
number. In the four-ball, the relative normal Euler number
equals the linking number of the oriented boundary with
the prescribed push-off.
Each of the two boundary circles has framing $-1$.
Since the two circles are oppositely oriented parallels
of the $(-1)$-framed unknot, the mutual linking number
is $+1$. Thus the relative normal Euler number is
$(-1)+(-1)+2(+1)=0$.
Consequently, the prescribed boundary framing extends
over each component, regardless of whether a handle
has been added.

Let $g_S\in H^0(C(L_r))$ be the degree-zero Lee
cohomology class obtained by evaluating the resulting
framed surface on the empty input.
The framed surface has Euler characteristic
$-2|S|$, so $g_S\in F_{2|S|}H^0(C(L_r))$. 
Assign $1$ to the components indexed by $J$ and $0$
to the remaining components. Among the components
indexed by $J$, precisely $|S\cap J|$ have an added
handle and hence Euler characteristic $-2$.
The remaining components indexed by $J$ are annuli
of Euler characteristic zero. Thus the union of the
components assigned $1$ has Euler characteristic
$-2|S\cap J|$.

By the state sum in Section~\ref{app:signed-lee},
\[
 g_S=\sum_J\mathrm i^{2|S\cap J|}v_J
     =\sum_J(-1)^{|S\cap J|}v_J,
\]
where $J$ ranges over all subsets of $\{1,\ldots,r\}$.
To invert the formula for $g_S$, fix $J$, multiply both sides
by $(-1)^{|S\cap J|}$ and sum over all subsets $S$
of $\{1,\ldots,r\}$. The resulting identity is
\[
 \sum_S(-1)^{|S\cap J|}g_S
 =\sum_{J'}\left(
 \sum_S(-1)^{|S\cap J|+|S\cap J'|}
 \right)v_{J'}.
\]
If $J=J'$, every term in the inner sum equals $1$,
giving $2^r$. Otherwise, choose an index belonging to
exactly one of $J$ and $J'$. Adding the index to $S$ or
removing the index from $S$ reverses the sign of the
summand, so the terms cancel in pairs. Consequently,
\[
 2^r v_J=\sum_S(-1)^{|S\cap J|}g_S.
\]

If $|S|<r$, then $2|S|\leq 2r-2$, so
$g_S\in F_{2r-1}H^0(C(L_r))$. Thus modulo
$F_{2r-1}H^0(C(L_r))$ only the term
$S=\{1,\ldots,r\}$ contributes, giving
\[
 2^r v_J\equiv(-1)^{|J|}g_{\{1,\ldots,r\}}.
\]
Taking $J=\varnothing$ and using
$v_\varnothing=x_{L_r}$ gives
\[
 2^r x_{L_r}\equiv g_{\{1,\ldots,r\}}.
\]
Substituting the second congruence into the first
and dividing by $2^r$ gives
\[
 v_J\equiv(-1)^{|J|}x_{L_r}
 \pmod{F_{2r-1}H^0(C(L_r))}.
\]

\smallskip
\noindent\emph{The two tori.}
Removing the $2r_j$ core disks from $T_j$ leaves a
connected surface of Euler characteristic $-2r_j$ in
the zero-handle. Each of the two surfaces can be assigned
either $0$ or $1$, giving four possible assignments.
For each assignment, let $J$ be the union of the sets
$I_j$ corresponding to the surfaces assigned $1$.
Since $|I_j|=r_j$ and $I_1\cap I_2=\varnothing$, the
union of the surfaces assigned $1$ has Euler characteristic $-2|J|$.
By the state sum and the preceding congruence, the
contribution of each of the four orientation assignments
on the two surfaces is
\[
 \mathrm i^{2|J|}v_J
 =(-1)^{|J|}v_J
 \equiv(-1)^{|J|}(-1)^{|J|}x_{L_r}
 =x_{L_r}
 \pmod{F_{2r-1}H^0(C(L_r))}.
\]
If $r_j=0$, then $I_j=\varnothing$, so changing the
assignment on $T_j$ leaves $J$ unchanged. Nevertheless,
the two assignments are counted separately in the state
sum. Hence all four assignments contribute $x_{L_r}$
modulo $F_{2r-1}H^0(C(L_r))$, even when $r=0$.

The portion of $T_1\sqcup T_2$ in the zero-handle has
Euler characteristic $-2r_1-2r_2=-2r$. Evaluating the
surface in the zero-handle therefore gives a cocycle in
$F_{2r}C^0(L_r)$. The cohomology class of the cocycle is
congruent to $4x_{L_r}$ modulo $F_{2r-1}H^0(C(L_r))$. By
Lemma~\ref{lem:signed-leading}, the degree-$2r$ part of
the cocycle represents $4u_{L_r}$.

Restoring the $2r$ core disks gives a filling with label
$4u_{L_r}$. As shown in the proof of
Proposition~\ref{prop:signed-vacuum}, pairs of oppositely
oriented core disks can be removed successively, replacing
$4u_{L_k}$ by $4u_{L_{k-1}}$ at each step without
changing the filling class. After $r$ steps, only an
input ball with label $4u_\varnothing$ remains.
By linearity in the input label, the resulting filling
represents four times the class of the filling with label
$u_\varnothing$. Since $u_\varnothing$ is the evaluation
of the empty filling in a four-ball, the substitution
relation gives
$[T_1\sqcup T_2]=4e_{\CPb}^{\mathrm s}$.
\end{proof}

\section{Proof of Theorem~\ref{thm:unmarked}}\label{app:unmarked}

The proof of Theorem~\ref{thm:unmarked} follows the
outline in Sections~\ref{app:puncture-guide}--\ref{app:last-guide}
and adapts the separation argument of \cite[Section~5]{M}
to connected sums with $C_k$. The main difficulty is that
a diffeomorphism between $C_k\#(-X_I)$ and $C_k\#(-X_J)$
need not preserve the chosen projective lines.
Consequently, blowing down the chosen lines need not
induce a diffeomorphism between $X_I$ and $X_J$.

The strategy is to remove the contribution of the
projective-plane summands at the level of the
punctured evaluations. After reversing orientations,
Section~\ref{app:puncture-splitting} reduces the construction
of a comparison map $\Phi\colon P(X_I)\to P(X_J)$
to the construction of a normalized projection for
a single punctured $\CPb$.
Sections~\ref{app:hemispheres} and~\ref{app:matching}
construct the projection by cutting the disk bundle
into two four-balls and computing the action of the
matching annuli. Sections~\ref{app:affine} and~\ref{app:ray}
establish compatibility with collision and separation
of colors.

Finally, Section~\ref{app:separation} applies $\Phi$ to
the integral trace class $w(1_{a_0})$.
Let $z$ denote the resulting class after filling and
final evaluation. The profile calculation gives
$\overline z=\vac_{W_\kappa}\ne0$, whereas reduction
before filling and the boundary relation
$w(1_{a_0})b=0$ give $\overline z=0$.
The contradiction rules out the assumed diffeomorphism.

\subsection{Comparison of punctured four-manifolds}
\label{app:puncture-splitting}

Use the notation $P(W)$, $\vac_W$ and $F_W:P(W)\to\Ev(W)$
of Section~\ref{app:puncture-guide}, with empty boundary link
and constant lift \cite[Theorem~1.1 and Proposition~3.5]{OG},
\cite[Section~6.1]{M}. Tensor products of complexes are derived,
and $\delta=h+q$. The endomorphism algebra $B$ of the lifted
empty link on $S^3$ acts on the right of $P(W)$, with boundary
class $b\in H^{-1,-2}(B)$ over $\kappa$ \cite[Section~6]{OG}.

Let $I,J$ be the lists in Theorem~\ref{thm:unmarked},
interchanging $I$ and $J$ if necessary so that $J$ is nonempty.
The donor is $X_I$ and the recipient is $X_J$, in the
terminology of Section~\ref{app:color-guide}. Recall that
$-C_k=\#^k\CPb$.

Suppose that there exists an oriented diffeomorphism
\[
 \varphi\colon (-C_k)\#X_I\longrightarrow(-C_k)\#X_J.
\]
The goal is to construct a map $\Phi\colon P(X_I)\to P(X_J)$
of the form
\begin{equation}\label{eq:unmarked-comparison}
 P(X_I)\xrightarrow{\vac_{-C_k}\otimes 1} P(-C_k)\Lot P(X_I)
 \xrightarrow{\ \varphi_*\ }P(-C_k)\Lot P(X_J)
 \xrightarrow{\pi_{-C_k}\otimes1}P(X_J).
\end{equation}
The first arrow inserts the vacuum $\vac_{-C_k}$, and the
middle arrow is induced by $\varphi$ using the
connected-sum formula of Lemma~\ref{lem:projective-split}
below. The main task is to construct the normalized
projection $\pi_{-C_k}\colon P(-C_k)\to R$ over the coefficient
ring $R$, with the compatibility properties needed
for the separation argument.

To define $\varphi_*$, an isotopy matches the parametrized
balls and collars by shrinking and straightening the charts
and joining the centers and oriented frames by paths
\cite[Section~6.1]{M}. The induced equivalence respects the
boundary action. Use the same isotopy and decomposition
changes for all coefficients and colors. The diffeomorphism
need not preserve the summands.

The construction requires $\pi_{-C_k}(\vac_{-C_k})=1$ and, over $\kappa$,
\begin{equation}\label{eq:two-boundary-tests}
 \vac_{-C_k} b=0,\qquad \pi_{-C_k}(c b)=0
 \quad\text{for all }c\in H^{*,*}(P(-C_k)_\kappa).
\end{equation}
The following lemma reduces the construction to finding a normalized
projection $\pi_{\CPb}\colon P(\CPb)\to R$ with the required
properties. Then take $\pi_{-C_k}=(\pi_{\CPb})^{\otimes k}$.

\begin{applemma}\label{lem:projective-split}
For the punctured four-manifolds $\bigl((-C_k)\#X_I\bigr)^\circ$
and $(-C_k)^\circ$, the chosen connected-sum presentations
give vacuum-preserving equivalences
\[
 P\bigl((-C_k)\#X_I\bigr)\simeq P(-C_k)\Lot P(X_I),\qquad
 P(-C_k)\simeq P(\CPb)^{\otimes k},
\]
compatible with the coefficient and color comparisons.
The same formula holds with $X_J$ in place of $X_I$.
Over the residue field the boundary class $b$ acts on each
tensor product by the signed sum of the actions of $b$ on the factors.
\end{applemma}

\begin{proof}
Let $W$ be a compact four-manifold with boundary, and
suppose that
\[
 W=W_1\cup_U W_2,\qquad W_1\cap W_2=U,
\]
where $U$ is a properly embedded three-manifold with
$\partial U=U\cap\partial W$. Assume that $U$ has a
product neighborhood $U\times(-\varepsilon,\varepsilon)$
in $W$, with $W_1$ and $W_2$ lying on opposite sides
of $U$.
For $V=W,W_1,W_2$ or $U$, let
\[
 H^j_\partial(V)=H^j(V,\partial V;\Z)
\]
denote the relative cohomology of $V$ with respect to
the entire boundary $\partial V$. In particular, the boundary of
each $W_i$ includes a copy of $U$.

The long exact cohomology sequence of the triple
$(W,\partial W\cup U,\partial W)$, together with
excision, gives
\[
 H^1_\partial(U)\longrightarrow
 \bigoplus_i H^2_\partial(W_i)\longrightarrow H^2_\partial(W)
 \longrightarrow H^2_\partial(U)\longrightarrow
 \bigoplus_i H^3_\partial(W_i).
\]
For $U=B^3$,
$H^1_\partial(U)=H^2_\partial(U)=0$.
Consequently, the second arrow is an isomorphism
\[
 H^2_\partial(W_1)\oplus H^2_\partial(W_2)
 \xrightarrow{\;\cong\;} H^2_\partial(W).
\]

Let $F\subset\operatorname{int}W$ be a closed oriented
surface transverse to $U$, and let $\eta_F$ be an
integral relative two-cocycle representing the
Poincar\'e dual of $F$, as in Section~\ref{app:puncture-guide}.
The restriction $\eta_F|_U$ represents the Poincar\'e
dual of the intersection link $L=F\cap U$.
Since $H^2_\partial(U)=0$, there exists a relative
one-cochain $\xi_U\in C^1(U,\partial U;\Z)$ satisfying
\[
 d\xi_U=\eta_F|_U.
\]
Use the integral lift $\xi_U$ of $L$ as the
prescribed boundary lift on $U$ for both $W_1$ and $W_2$.

Under the above isomorphism, the pair of obstruction classes to
extending the prescribed lifts over $W_1$ and $W_2$
maps to the obstruction class for $W$.
Thus a lift exists over $W$ if and only if a lift
exists over each piece.
In particular, for each summand $\CPb$ of $-C_k$ the
obstruction class in $H^2_\partial\bigl((\CPb)^\circ\bigr)=\Z$
must vanish separately.
Since $H^0_\partial(U)=H^1_\partial(U)=0$, the relative lift
on the cut is unique up to contractible choice for each group
of colors. The closed outer sphere retains the full algebra $B$.

As in \cite[Section~6.1]{M}, cut a four-ball with two interior
balls removed along a separating three-ball meeting only the
outer sphere. The pieces are collars on the inner spheres.
Since the outer boundary link is empty, the tangles
in $U=B^3$ have no endpoints. Every object of the
cut category can be obtained, up to equivalence,
from the empty tangle $\varnothing$ by taking finite
direct sums, grading shifts, mapping cones and direct
summands. Moreover,
\[
 \operatorname{End}(\varnothing)\simeq R,
\]
where $R$ is the coefficient ring. Consequently,
gluing along $U$ reduces to taking the derived
tensor product over $R$.

Attaching $(-C_k)^\circ$ and $X_I^\circ$ to the two inner
boundary spheres and applying the gluing formula along
$U=B^3$ gives
\[
 P\bigl((-C_k)\#X_I\bigr)\simeq P(-C_k)\Lot P(X_I).
\]
Applying the same gluing formula repeatedly to $-C_k=\#^k\CPb$
gives
\[
 P(-C_k)\simeq P(\CPb)^{\otimes k}.
\]
Both equivalences preserve the vacuum and are
compatible with the coefficient and color comparisons
by \cite[Theorem~1.1, Section~2 on integral coefficients,
and Proposition~3.5]{OG}.

Before attachment, the lifted empty link represents each
collar module with variable inner link. By derived Yoneda the
value of the outer action of $b$ on the two identities determines
the action. The value is a class in $H^{-1,-2}(B\otimes B)$. By \cite[Section~6]{OG},
$H^{h,*}(B)=0$ for $h>0$ and $H^{0,*}(B)=\kappa\cdot1$.
By the K\"unneth formula the class has the form
$b_1\otimes1+1\otimes b_2$. Filling either inner ball applies
the augmentation to the corresponding factor and recovers $b$ on the other factor.
Thus $b_1=b_2=b$. 

After gluing $(-C_k)^\circ$ and $X_I^\circ$ to the two inner
boundary spheres, the boundary class $b$ acts on the tensor
product of homogeneous classes $c\in H^{*,*}(P(-C_k)_\kappa)$
and $x\in H^{*,*}(P(X_I)_\kappa)$ by
\[
 (c\otimes x)b
 =(-1)^{h(x)}cb\otimes x+c\otimes xb.
\]
As explained in Section~\ref{app:projection-guide},
the Koszul sign $(-1)^{h(x)}$ arises from interchanging
$b$ and $x$ in the graded tensor product, since
$h(b)=-1$. The same argument applies to $X_J^\circ$.
\end{proof}

\subsection{Cutting the disk bundle}
\label{app:hemispheres}

Choose generic active knot characters and matching data
as in \cite[Propositions~3.3 and~14.2]{O} independently for
each occurrence of a summand of $X_J$, even for repetitions.
For each occurrence, use the same data for every color.
Use the common field of constants $K$ of
\cite[Section~5.1]{M} before completion or algebraic closure,
the valuation ring $\OO$ of \cite[Proposition~3.3(2)]{O}
and the residue field $\kappa$ of $\OO$. The characteristic of $\kappa$ is $\ell$.
Keep the remaining matching parameters generic after reduction.
The exclusions of \cite[Section~5.1]{M} give
$\Lambda=\Z[1/b_0]\to\OO$ for the fixed even integer $b_0$
of \cite[Section~2]{OG}.

Identify the punctured projective plane $(\CPb)^\circ$ with
the disk bundle $D(-1)$ and cut along $U=S^1\times D^2$ as
in Section~\ref{app:annulus-guide}. Since both pieces are
four-balls, the two direct sums in the proof of
Lemma~\ref{lem:projective-split} vanish, giving
$H^2_\partial(D(-1))\cong H^2_\partial(U)$.
Restriction sends the obstruction to the signed winding of
the intersection link. The constant exterior lift therefore
selects winding zero. 
Since $H^0_\partial(U)=H^1_\partial(U)=0$, the space
of integral lifts of a link $L\subset U$ of winding
number zero, with the prescribed lift on $\partial U$,
is contractible. In particular, the only possible
change of lift represents the zero class in
$H^1_\partial(U)$. Thus the decomposition of the
morphism complex in \cite[Section~1, Integral lifts]{OG}
has a single summand.

Use the product framing of the first ball and the full
subcategory $\cat$ on the alternating blue cores $U_m$ of
Section~\ref{app:annulus-guide}, with $e=U_0$. For the two
ball evaluations $N$ (contravariant) and $T$ (covariant),
gluing and the vacuum give
\begin{equation}\label{eq:two-caps}
 P(\CPb)=N\Lot_{\cat}T,\qquad
 \eta_m:H^{0,*}\cat(e,U_m)\longrightarrow H^{0,*}T(U_m),
 \quad a\longmapsto T(a)\vac .
\end{equation}

\smallskip
\noindent\emph{The solid torus.}
The generation argument of \cite[Section~4, pp.~37--38]{O}
and \cite[Section~6]{OG} applies to the subcategory of
winding number zero. To compute the winding number, count
signed intersections with a meridian disk, counting each
blue strand once and each red strand twice.
Resolving annular crossings and removing contractible
circles preserve the winding number and leave only
parallel cores. Let $S$ denote the splitting of a red
core into two like-oriented blue cores and $M$ the
reverse merging operation. At the representation level,
the corresponding maps are
\[
 S(v\wedge w)=v\otimes w-w\otimes v,
 \qquad M(v\otimes w)=v\wedge w,
\]
so that
\[
 (M\circ S)(v\wedge w)
 =v\wedge w-w\wedge v=2(v\wedge w).
\]

In the skein category, the two blue edges between the
splitting and merging vertices form a \emph{digon}.
By the digon relation, the resulting web is a direct sum
of two quantum shifts of the red identity web.
Both summands contribute the identity to the trace
since neither summand has a homological shift.
Thus $M\circ S=2\,\mathrm{id}$
\cite[Section~6, p.~80]{OG}. Since $2$ is invertible,
$\frac12 M$ is a left inverse to $S$, so a red core
is a retract of two blue cores.
For a collection of blue cores, winding number zero
means that the two orientations occur equally often.
An isotopy in the normal disk arranges the cores in
alternating order, giving $U_m$ for $m$ cores of each
orientation. Changes of framing give grading shifts.
Thus the $U_m$ generate the category under grading
shifts, mapping cones and retracts.

Cutting $U_m$ and $U_n$ along a meridian disk gives two
identity tangles consisting of parallel strands joining
corresponding endpoints. Choose the same initial sign for
each nonempty list of endpoints. By the self-gluing formula
\cite[Theorem~1.1(3)]{OG}, the morphism complex
$\cat(U_m,U_n)$ is computed by the Hochschild bar complex
of the category of disk tangles between the two endpoint
configurations. To read the signs in cyclic order around
the disk, reverse the order and signs of one list.
The resulting signs alternate, so the disk category is
generated by planar matchings as defined in
Section~\ref{app:annulus-guide}. The morphisms between
planar matchings are concentrated in homological degree
$h=0$ \cite[Lemma~2.2]{OG}. A bar term of length $s\geq0$
therefore has homological degree $-s$, giving
$H^{h,*}\cat(U_m,U_n)=0$ for $h>0$.
For $e=U_0$ and $U_m$, the direct sum of the morphism
spaces between all-blue planar matchings gives the arc
algebra $H^m$ \cite[paragraph following Corollary~6.3]{BHPW}.
The boundaries in degree zero are precisely the linear
combinations of commutators $ab-ba$, so
\[
 H^{0,*}\cat(e,U_m)=\HH_0(H^m)=H^m/[H^m,H^m].
\]

In the quotient, morphisms between distinct matchings
vanish as commutators with the corresponding identity
maps. The remaining classes are generated by dotted
identity cobordisms on planar matchings.
In an identity cobordism, each arc $\gamma$ gives a
strip $\gamma\times[0,1]$. Identifying the two ends
of the cobordism turns each strip into an annulus
$\gamma\times S^1$, retaining any dots on the strip.
Thus the calculation of $\eta_m$ in
Section~\ref{app:matching} reduces to the action of
the dotted matching annuli on the vacuum.
The argument uses the integral bases for the disk
category and the invertibility of $2$ for the preceding
retraction \cite[Section~6]{OG}.

\smallskip
\noindent\emph{The two ball evaluations.}
Orient the common solid torus $U=S^1\times D^2$
by the boundary orientation of the second four-ball.
The first four-ball induces the opposite orientation
on $U$, so the evaluation of the first four-ball uses
the reflected diagram of $U_m$.
In the boundary three-sphere of each four-ball, choose
a small three-ball disjoint from $U$. Identify the
complementary three-ball with the outgoing face
$\{1\}\times B^3$ of $[0,1]\times B^3$.
The product-cap formula \cite[Theorem~1.1(4)]{OG}
then identifies the evaluation of each four-ball with
the morphism complex from the empty tangle to the
corresponding link. Since $U_m$ has no endpoints,
no endpoint grading shifts occur.
In the boundary of the first four-ball, $U_m$ is a
zero-framed unlink of $2m$ components. A crossingless
diagram of the unlink has a single resolution in
homological degree zero. Thus $N(U_m)$ is
quasi-isomorphic to a complex concentrated in $h=0$,
with $N(e)$ equal to the coefficient ring.

Identify $D(-1)$ with the unit disk bundle of the
tautological complex line bundle over
$\mathbb{CP}^1\cong S^2$. The fiber over $[a:b]$ is
the complex line spanned by $(a,b)$ in $\mathbb C^2$.
On the two hemispheres, use coordinates $[1:z]$ and
$[t:1]$, with \emph{tautological frames} $(1,z)$ and
$(t,1)$, respectively. Along the equator, $t=z^{-1}$,
so expressing the same fiber vector in both frames gives
\[
 u_N(1,z)=u_T(t,1)=t^{-1}u_N(t,1).
\]
Hence $u_T=t^{-1}u_N$. As $t=e^{i\theta}$ traverses
the equator positively, the $2m$ points with fixed
$u_N$ coordinates undergo one negative full twist,
and each framing rotates once negatively.
Thus the $2m$ parallel cores of $U_m$, forming an
unlink in the boundary of the first four-ball, form
the framed cable $L_m$ of
Section~\ref{app:cable-presentation}, with $r=m$,
in the boundary of the second four-ball.
The framed writhe of $L_m$ is zero by
Section~\ref{app:ordinary-cable}.
In the conventions of \cite[equation~(9)]{RW},
the classical mirror of $L_m$ is the closure of a
positive full twist on $2m$ strands with $m$ component
orientations reversed.
As explained in Section~\ref{app:signed-cables},
reversing $m$ orientations changes $2m^2$ positive
crossings to negative crossings, lowering the normalized
homological and quantum gradings by $2m^2$ and $6m^2$,
respectively. Reversing the quantum grading gives
\begin{equation}\label{eq:shift}
 H^{h,q}T(U_m)\cong
 \Kh^{h+2m^2,\,6m^2-q}\bigl(T(2m,2m)\bigr),
\end{equation}
with coherent orientation on the right and $T(0,0)$
denoting the empty link.
Over $\Q$, the left-hand side is $A_m^{h,q-2m}$
since the $2m$ disks of the first four-ball have yet
to be attached.

\begin{applemma}\label{lem:gap}
The shifted classical Khovanov group on the right of
\eqref{eq:shift} vanishes for $h>0$ and for $h=-1$ over
$\Z$ and over every field. The integral group
at $h=0$ is free, with quantum rank polynomial
\begin{equation}\label{eq:rank}
 \sum_{d=0}^m\left(\binom{2m}{m-d}
          -\binom{2m}{m-d-1}\right)q^{2d},
\end{equation}
where a binomial coefficient with negative lower index is zero.
\end{applemma}

\begin{proof}
For $m=0$ use the empty link. For $m\ge1$,
\cite[Theorems~1 and~3 and equation~(7)]{Stosic} gives the
top ranks, with classical degree $6m^2-2d$ contributing
$q^{2d}$ by \eqref{eq:shift}. For the integral gap and
freeness use the resolutions of \cite[Section~5]{RenLee}.
Let $n=2m$, $M_m=2m^2$ and let $D_i$ be the closure of
\[
 (\sigma_1\cdots\sigma_{n-1})^{n-1}\sigma_1\cdots\sigma_i,
 \qquad 0\le i\le n-1.
\]
The claim over $\Z$ is that $\Kh^{h,*}(D_i)$ vanishes for
$h>M_m$ and $h=M_m-1$ and is free for $h=M_m$.

For $m=1$, $D_0$ is an unknot and $D_1$ the positive Hopf
link. In the Hopf cube, injective comultiplication and
surjective multiplication identify both the middle kernel
and the preceding image with the diagonal up to edge signs.
The counit splits comultiplication, so the top cokernel is free.

For $m\ge2$, the bound of \cite[Section~2.1 and Theorem~2.1(ii)]{RenLee}
for $D_0=T(n,n-1)$ is
$\lfloor(n-1)^2/2\rfloor+\lfloor(n-1)/2\rfloor=2m^2-m-1$.
For $i>0$, resolving the last crossing gives, up to quantum
shifts, the exact sequence \cite[Lemma~5.1 and equation~(11)]{RenLee}
\[
 \Kh^{h-2n+2,*}(E_{i-1})
 \longrightarrow \Kh^{h,*}(D_i)
 \longrightarrow \Kh^{h,*}(D_{i-1}).
\]
Here $E_{i-1}=D'_{i-1}$ for $i\le n-2$ and
$E_{n-2}=D'_{n-3}\sqcup\text{(unknot)}$, where $D'_j$
uses $n-2$ strands. The unknot adds only quantum shifts.
Since $M_m-2n+2=M_{m-1}$, induction on $m$ for the left
term and on $i$ for the right term gives both vanishings.
At $h=M_m$ the preceding and following terms vanish by
the gap for $D_{i-1}$ and the upper bound for $E_{i-1}$.
The resulting short exact sequence has free outer terms,
completing the induction. For $D_{n-1}=T(n,n)$,
freeness in the top degree eliminates the $\operatorname{Tor}$ term
one degree lower, so both vanishings hold over every field.
\end{proof}

\subsection{The action of the matching annuli}
\label{app:matching}

Recall from Section~\ref{app:hemispheres} that
$\Lambda=\Z[1/b_0]$, where $b_0$ is the fixed even
integer of \cite[Section~2.5]{OG}. The ring $\Lambda$
is obtained from $\Z$ by inverting the denominators
required for the elementary cobordism maps.
Since $\ell\nmid b_0$, the inclusion $\Z\to\OO$
extends to a homomorphism $\Lambda\to\OO$.

The goal of this section is to prove that
$\eta_m$ in \eqref{eq:two-caps} is an isomorphism
over $K$, $\kappa$ and $\OO$. The first step is to
construct a common model for the dotted annulus maps
over $\Lambda$, allowing the same calculation to be
used in characteristic zero and characteristic $\ell$.

\begin{applemma}[Integral comparison for the matching annuli]
\label{lem:integral}
For each $m\geq0$, the isomorphism in \eqref{eq:shift}
can be chosen over $\Lambda$ in homological degree zero,
giving
\[
 H^{0,q}T(U_m)\cong
 \Kh^{2m^2,\,6m^2-q}\bigl(T(2m,2m);\Lambda\bigr)
\]
for every quantum degree $q$.
Let $a\in H^{0,*}\cat(e,U_m)$ be the class of the
identity cobordism on a planar matching with any
choice of dots. Under the above identification,
$\eta_m(a)$ corresponds, up to sign, to the classical
Khovanov class of the mirrored dotted matching annuli.
A single choice of the identification works for all
dotted planar matchings and commutes with extension
of coefficients from $\Lambda$ to $\OO$, $K$ and
$\kappa$.
\end{applemma}

\begin{proof}
For $m=0$, both complexes are $\Lambda$ in bidegree
$(0,0)$, and the empty matching gives the unit.
Suppose $m\geq1$. Recall from Section~\ref{app:hemispheres}
that $L_m$ is represented by the closure of a negative
full twist on $2m$ strands with one negative curl per
strand. Fix an ordering of the crossings and represent
$T(U_m)$ over $\Lambda$ by the morphism complex in the
disk category from the empty tangle to the resulting
diagram of $L_m$. The framed convention of
\cite[Section~2]{OG} and
\cite[equation~(2.3) and Definition~2.5]{MWW}
already incorporates a mirror reflection relative to
the convention of \cite{ETW}. Thus the comparison
in \eqref{eq:shift} involves a single mirror reflection,
with the curls removed by classical normalization.

First construct a common basis for the disk and framed
link complexes over $\Lambda$. A \emph{foam} is a
cobordism between diagrams formed from blue and red
surface pieces called \emph{facets}. Along each
\emph{seam}, two blue facets and one red facet meet
with a $Y$-shaped transverse cross-section.
Suppose that removing the red edges of a resolution
and smoothing the blue edges leaves $c$ circles.
Choose a \emph{cup foam}, namely a foam from the empty
diagram to the resolution with one blue disk for each
of the $c$ circles \cite[proof of Lemma~2.2]{OG}.
Dotting an arbitrary subset of the disks gives $2^c$
cup foams. Pair the cup foams with reflected caps
carrying dots on complementary subsets of disks.
The pairing gives $\pm1$ when each blue sphere has
exactly one dot and zero otherwise, since repeated
dots vanish and fewer than $c$ dots give negative
degree. Thus the pairing matrix is diagonal with
entries $\pm1$. The cup foams span over $\Q$, and
pairing with the caps recovers the coefficients over
$\Lambda$. Since the planar morphism spaces are
torsion-free, the cup foams form a basis over $\Lambda$.

The elementary merging and splitting maps (zips and
unzips) have identical matrices in the two bases,
since the matrix entries are obtained by evaluating
the same closed foams. The crossing order fixes the
differential signs. By \cite[Theorem~4.6]{BHPW},
the remaining differences from the classical cube
of resolutions can be removed by adjusting the signs
at the vertices. Fix the comparison of
\cite[equation~(9)]{RW} for the empty link and $L_m$
before choosing any planar matching. Thus the
identification of the target complexes is independent
of the choice of matching.
By Lemma~\ref{lem:gap}, $H^{0,*}T(U_m)$ is free over
$\Lambda$, so the natural map
\[
 H^{0,*}T(U_m)\longrightarrow
 H^{0,*}T(U_m)\otimes_\Lambda\Q
\]
is injective.

Next compare the annulus maps. Closing each framed arc
$\gamma$ of a planar matching around the $S^1$ factor
gives the product-framed annulus $S^1\times\gamma$.
Cutting along a meridian disk recovers $\gamma$ with
the original endpoint framings and dots. Thus the
representative obtained by gluing and the movie
describing the annuli in the outgoing three-ball
represent the same surface. The integral lift along
the cut and the extensions over the two balls are
unique up to contractible choice
\cite[Section~1.5]{OG}.

Over $\Q$, the transverse-arrow and product-cap
formulas of \cite[Theorem~1.1]{OG} identify the action
on the vacuum with the signed movie map.
The prescribed evaluation of ordinary fillings fixes
the scalar. Both constructions give classes in
$H^{0,*}T(U_m)$ over $\Lambda$. The gluing construction
uses the evaluation functor, and the movie construction
uses the integral local maps of \cite[Section~2.5]{OG}
and \cite[Lemma~3.22]{ETW}. Since every movie is a
composition of elementary local moves, the same
integer $b_0$ suffices for every $m$.
The preceding injectivity therefore gives equality
over $\Lambda$.

By functoriality for dotted framed cobordisms
\cite[Section~2.3, following equation~(9)]{RW},
the resulting classes correspond, up to sign, to
the classical classes of the mirrored dotted annuli.
The boundary of the mirrored annuli is the positive
full twist with $m$ component orientations reversed.
The grading shift of Section~\ref{app:hemispheres}
identifies the resulting classes with classes in
the Khovanov homology of the coherently oriented
$T(2m,2m)$. The grading shift is independent of the
matching and the placement of dots.

Finally, the chosen cochain complex representing
$T(U_m)$ is termwise finite free over $\Lambda$,
and $H^{1,*}T(U_m)=0$ by Lemma~\ref{lem:gap}.
The universal coefficient theorem therefore gives
\[
 H^{0,*}T(U_m)\otimes_\Lambda R
 \cong H^{0,*}\bigl(T(U_m)\Lot_\Lambda R\bigr)
 \qquad (R=\OO,K,\kappa).
\]
The fixed comparison of complexes and the representatives
of bar length zero specialize under the same changes
of coefficients. Hence the identification and the
comparison of the annulus maps hold over all three
coefficient rings.
\end{proof}

\begin{applemma}[A bound on the source]\label{lem:source}
Over $\Lambda$ and the indicated scalar extensions of $\Lambda$,
$H^{0,*}\cat(e,U_m)$ is generated by at most $\binom{2m}{m}$
elements.
\end{applemma}

\begin{proof}
By Section~\ref{app:hemispheres}, the group
$H^{0,*}\cat(e,U_m)$ is the cocenter $H^m/[H^m,H^m]$.
Let $f:A\to B$ be a morphism between distinct planar
matchings and let $p=\mathrm{id}_B$. Then $pf=f$,
whereas $fp=0$ by the multiplication rule in
Section~\ref{app:annulus-guide}, since the target of
$p$ differs from the source of $f$.
Consequently, $f=pf-fp$ is a commutator and represents
zero in the cocenter. The remaining classes are
generated by dotted identity cobordisms on planar
matchings, with at most one dot per arc since $X^2=0$.
Compare the remark following Proposition~4 and
Lemma~6 of \cite{KhArc}.

Order the $2m$ endpoints along a horizontal line.
Call an arc \emph{outermost} if no other arc encloses
the arc. The first step is to show that matchings
with dots only on outermost arcs generate the cocenter.
Suppose that a dotted arc $(b,c)$ is enclosed by an
arc $(a,d)$, with $a<b<c<d$. Choose $(a,d)$ to be
the smallest enclosing arc. A saddle replaces the
nested pair $(a,d),(b,c)$ by the separate pair
$(a,b),(c,d)$, leaving all other arcs unchanged.

The two composites of the saddle and the reverse
saddle have equal trace, since the order of composition
does not affect the trace in the cocenter.
Write $x_{ij}$ for a dot on the arc $(i,j)$.
Cutting the connecting neck without a dot and with
one dot gives, respectively, the two relations
\[
 [x_{ad}+x_{bc}]_{\rm nested}
   =[x_{ab}+x_{cd}]_{\rm separate},\qquad
 [x_{ad}x_{bc}]_{\rm nested}
   =[x_{ab}x_{cd}]_{\rm separate},
\]
by the formulas for $\Delta(1)$ and $\Delta(X)$
in Section~\ref{app:ordinary-gradings}.

Define the length of an arc $(i,j)$ to be $j-i$
and the depth of a dot to be the number of arcs
enclosing the dotted arc. Replacing the nested pair
by the separate pair decreases the total arc length by
\[
 (d-a)+(c-b)-(b-a)-(d-c)=2(c-b)>0.
\]
If $(a,d)$ is undotted, the first relation expresses
the original class as a linear combination of classes
of smaller total arc length and a class with the dot
moved from $(b,c)$ to $(a,d)$, decreasing the dot
depth by one. If $(a,d)$ is dotted, the second relation
gives a class of smaller total arc length.
Induction on total arc length and then on total dot
depth leaves dots only on outermost arcs.

To count the remaining dotted matchings, read the $2m$
endpoints from left to right, taking an upward step $U$
at each left endpoint and a downward step $D$ at each
right endpoint. The height counts the number of arcs
started but not yet completed, so the path starts and
ends at height zero and never passes below zero.
Each outermost arc corresponds to a portion of the path
between consecutive visits to height zero.
For each dotted outermost arc, reflect the corresponding
portion below the horizontal axis.

For example, when $m=2$, the matching $(1,2),(3,4)$
gives the path $UDUD$ and admits four choices of dots,
giving the paths $UDUD$, $DUUD$, $UDDU$ and $DUDU$.
The nested matching $(1,4),(2,3)$ has only one
outermost arc and gives the two paths $UUDD$ and $DDUU$.
Thus the number of matchings with dots only on
outermost arcs is $4+2=6=\binom{4}{2}$.

In general, the construction is reversible. Given any
path with $m$ upward and $m$ downward steps, reflect
every portion below the horizontal axis back above
the axis. Pairing each downward step with the most
recent unmatched upward step recovers the unique
planar matching. Place a dot on each outermost arc
corresponding to a reflected portion.
Choosing the positions of the $m$ upward steps among
the $2m$ steps therefore gives $\binom{2m}{m}$ matchings
with dots only on outermost arcs, proving the required bound.
\end{proof}

\begin{applemma}\label{lem:annuli}
For every $m\geq0$, the map $\eta_m$ in
\eqref{eq:two-caps} is an isomorphism over $K$, $\kappa$ and $\OO$.
\end{applemma}

\begin{proof}
First work over $K$ or $\kappa$.
By Lemmas~\ref{lem:gap} and~\ref{lem:source}, the target
of $\eta_m$ has dimension $\binom{2m}{m}$ and the source
has dimension at most $\binom{2m}{m}$. Thus it suffices
to exhibit $\binom{2m}{m}$ linearly independent classes
in the image of $\eta_m$.

Apply the Lee deformation of Section~\ref{app:annulus-guide}
to the classical annulus movies of Lemma~\ref{lem:integral},
using the same formal cobordisms
\cite[Definition~2.14 and Section~3]{Sano}.
For $X^2=t$, the comultiplication is
\[
 \Delta(1)=X\otimes1+1\otimes X,\qquad
 \Delta(X)=X\otimes X+t(1\otimes1).
\]
Multiplication by $X$ raises the reversed quantum degree
by two, and $t$ has degree four. Setting $t=1$ gives the Lee
deformation, with each positive power of $t$ lowering
the filtration degree by at least four. Thus the
highest-degree terms recover the ordinary maps up
to sign. In particular, multiplication by
$e_\pm=(1\pm X)/2$ has highest-degree term $\pm X/2$.

\smallskip
\noindent\emph{Independent Lee classes.}
Record orientations by words of length $2m$ in the
signs $+$ and $-$. Reversing $j$ coherent orientations
gives shifted homological degree
\[
 2j(2m-j)-2m^2=-2(j-m)^2.
\]
Thus the Lee basis in homological degree zero is indexed
by the $\binom{2m}{m}$ balanced words containing $m$
signs of each kind \cite[Proposition~2.10]{Sano}.

For each balanced word, pair each $-$ from left to
right with the nearest unpaired $+$ to the left
whenever possible. The remaining signs occur in the
order $(-)^d(+)^d$ for some $d\geq0$. Complete the
matching by successively pairing the leftmost and
rightmost remaining signs. For example, the word
$+--+$ gives the original pair $(1,2)$ and the added
pair $(3,4)$. The resulting noncrossing matching
pairs endpoints of opposite parity, hence opposite
reference orientations on $U_m$.

Use undotted annuli for the original pairs. On one
boundary segment of each added annulus, apply the
idempotent selecting the prescribed orientation.
The resulting Lee class has filtration degree at
most $2d$. By the checkerboard coloring rule of
\cite[Algorithm~2.8 and Section~3]{Sano}, the
nonzero coefficients correspond precisely to
orientations extending across the annuli and respecting
the prescribed idempotents. Indeed, merges require
equal idempotents, splits preserve the idempotent,
and all nonzero coefficients are units since $2$ is
invertible. Reidemeister moves preserve the orientation
lines because the local maps commute with dots placed
outside the region of the move.

The prescribed word occurs with a nonzero coefficient.
Every other contributing word reverses some original
$(+,-)$ pairs and is lexicographically smaller under
the ordering $+>-$.
The resulting triangular coefficient matrix proves
linear independence.

\smallskip
\noindent\emph{Passage to ordinary Khovanov homology.}
Interpret $+$ and $-$ as upward and downward steps,
respectively. The minimum height of the resulting
path is $-d$. Reflecting the initial portion of a path
up to the first visit to height $-d$ gives a path
ending at height $2d$. Hence $\binom{2m}{m-d}$ paths
reach height $-d$. Subtracting the number reaching
height $-d-1$ gives
\[
 \binom{2m}{m-d}-\binom{2m}{m-d-1}
\]
words with exactly $d$ added pairs, precisely the
coefficient of $q^{2d}$ in \eqref{eq:rank}.

Let $F_q$ denote the subspace of degree-zero Lee
cohomology represented in filtration degree at most $q$.
Since the successive quotients of the filtered complex
give the ordinary complex, the long exact cohomology
sequences give
\[
 \dim F_q\leq\sum_{j\leq q}\dim H^{0,j}T(U_m).
\]
The preceding count attains the upper bound at every
filtration level. Thus the Lee classes with exactly
$d$ added pairs give a basis of $F_{2d}/F_{2d-1}$.
The degree-$2d$ parts of the corresponding cocycles
are therefore independent in ordinary cohomology.
Otherwise, subtracting a Lee coboundary would lower
the filtration degree of a nontrivial linear combination.

Since the highest-degree term of $e_\pm$ is $\pm X/2$,
the degree-$2d$ parts represent the ordinary annulus
classes dotted on the added pairs, multiplied by
$\pm2^{-d}$. Lemma~\ref{lem:integral} therefore gives
surjectivity of $\eta_m$, hence bijectivity over both
fields.

Finally, over $\OO$, precompose $\eta_m$ with the
surjection
\[
 \OO^{\binom{2m}{m}}\longrightarrow H^{0,*}\cat(e,U_m)
\]
of Lemma~\ref{lem:source}. By Lemmas~\ref{lem:gap}
and~\ref{lem:integral}, the composition is represented
by a square matrix. The cocenter commutes with changes
of coefficients as a cokernel, so the result over
$\kappa$ gives an invertible matrix modulo the maximal
ideal of $\OO$. The determinant is therefore a unit
in $\OO$. Since the composite is an isomorphism and
the first map is surjective, both maps are isomorphisms.
\end{proof}

\begin{appprop}\label{prop:onecolor}
For $R=K,\kappa,\OO$, the evaluation $P(\CPb)_R$ satisfies
\[
 H^{h,*}(P(\CPb)_R)=0\quad(h>0\text{ or }h=-1),\qquad
 H^{0,*}(P(\CPb)_R)=R\vac_{\CPb},
\]
where $\vac_{\CPb}$ has quantum degree zero.
\end{appprop}

\begin{proof}
Fix $R=K,\kappa$ or $\OO$. Recall from
Section~\ref{app:hemispheres} that $N(U_m)$ and $T(U_m)$
are the evaluations of the first and second four-balls,
respectively, with boundary link $U_m$.
Applying morphisms to the vacuum defines a map
\[
 \eta\colon\cat(e,-)\longrightarrow T,
 \qquad a\longmapsto T(a)\vac.
\]
At each object $U_m$, the induced map on degree-zero
cohomology is the isomorphism $\eta_m$ of
Lemma~\ref{lem:annuli}. By Section~\ref{app:hemispheres}
and Lemma~\ref{lem:gap}, both $\cat(e,U_m)$ and $T(U_m)$
have vanishing positive cohomology, and
$H^{-1,*}T(U_m)=0$. The mapping cone argument of
Section~\ref{app:annulus-guide} therefore gives
\[
 H^{h,*}\bigl(\operatorname{Cone}(\eta)(U_m)\bigr)=0
 \qquad (h\geq-1).
\]

To verify that gluing preserves the bound $-2$,
filter the bar complex computing
$N\Lot_{\cat}\operatorname{Cone}(\eta)$ by bar length.
Each term of length $s$ contains one mapping cone
factor, one factor from $N$ and $s$ morphism factors.
Since $U_m$ is an unlink in the boundary of the first
four-ball, $N(U_m)$ has cohomology concentrated in
degree zero. The morphism complexes of $\cat$ have
no positive cohomology. Since bar length $s$ lowers
the total degree by $s$, the corresponding successive
quotient has cohomology only in degrees at most $-2-s$.
Induction gives the bound $-2$ for every finite stage
of the filtration. The same bound holds for the full
bar complex since cohomology commutes with filtered
colimits.

For the empty link $e$, the first four-ball gives
$N(e)=R$. Thus the derived Yoneda formula and
\eqref{eq:two-caps} identify the map obtained by
gluing $\eta$ to $N$ with the vacuum map
\[
 R\simeq N\Lot_{\cat}\cat(e,-)
 \longrightarrow N\Lot_{\cat}T\simeq P(\CPb)_R,
 \qquad 1\longmapsto\vac_{\CPb}.
\]
The derived tensor product preserves mapping cones,
so the cone of the vacuum map has cohomology only
in degrees at most $-2$. The long exact cohomology
sequence gives the stated vanishing and
$H^{0,*}(P(\CPb)_R)=R\vac_{\CPb}$.
The empty filling has quantum degree zero.
\end{proof}

By Proposition~\ref{prop:onecolor}, the complex
$P(\CPb)_{\OO}$ has no positive cohomology.
Let $\tau_{\leq0}P(\CPb)_{\OO}$ denote the
\emph{canonical truncation} obtained by retaining
all terms in negative homological degrees, replacing
the degree-zero term by the submodule of cycles and
discarding all terms in positive degrees.
The inclusion of the truncation is a quasi-isomorphism.
Passing from degree-zero cycles to cohomology classes
and sending all terms of negative degree to zero gives
\[
 P(\CPb)_{\OO}
 \xleftarrow{\ \simeq\ }
 \tau_{\leq0}P(\CPb)_{\OO}
 \longrightarrow H^{0,*}(P(\CPb)_{\OO})
 =\OO\vac_{\CPb}.
\]
Inverting the first arrow in the derived category and
identifying $\vac_{\CPb}$ with $1$ gives the normalized
projection
\[
 \pi_{\CPb,\OO}\colon P(\CPb)_{\OO}\longrightarrow\OO.
\]
Since changes of coefficients preserve the vacuum,
the scalar extensions $\pi_{\CPb,K}$ and
$\pi_{\CPb,\kappa}$ also send $\vac_{\CPb}$ to $1$.
Over either field,
the action on degree-zero cohomology determines the
projection uniquely. Finally, over $\kappa$, multiplication
by $b$ lowers the homological degree by one.
Thus $\vac_{\CPb}b=0$ by vanishing in degree $-1$,
and $\pi_{\CPb,\kappa}(cb)=0$ by vanishing in degree
$1$, since $cb$ can have degree zero only when $c$
has degree $1$. Hence \eqref{eq:two-boundary-tests}
holds for $-C_1=\CPb$.

\subsection{Extending the normalized projection to several colors}
\label{app:affine}

The next step is to extend the normalized projection
$\pi_{\CPb,K}$ of Section~\ref{app:matching} to the
evaluation of $(\CPb)^\circ$ with several colors.
As explained in Section~\ref{app:color-guide}, allowing
two weights $z_i$ and $z_j$ to coincide requires
constructing the projection before inverting $z_i-z_j$.
For this purpose, consider the polynomial weight ring
of \cite{OG} with a common integral lift for all colors.
The following lemma gives a general criterion for the
existence and uniqueness of a normalized projection
over such a ring.

\begin{applemma}[Existence and uniqueness of the normalized projection]
\label{lem:positive}
Let $S$ be a polynomial ring over $K$ in finitely many
variables of bidegree $(2,-2)$, possibly modulo
homogeneous relations of positive degree.
Let $\mathfrak n$ be the ideal generated by the
variables, so that $S/\mathfrak n=K$.
Let $P$ be a derived $S$-module with a vacuum map
$S\to P$ sending $1$ to $\vac$.
Suppose that the specialization
$P_0=P\Lot_S K$ at the origin satisfies
\[
 H^{h,*}(P_0)=0\quad(h>0),\qquad
 H^{0,*}(P_0)=K\vac,
\]
where the vacuum induces an isomorphism
$K\to H^{0,*}(P_0)$.
Then a normalized projection $P\to S$ of bidegree
zero sending $\vac$ to $1$ exists in the derived
category and is unique up to contractible choice.
The normalized projections are compatible with
vacuum-preserving maps and graded changes of
coefficients preserving the augmentation.
\end{applemma}

\begin{proof}
The idea is to construct the normalized projection
successively over the quotients $S/\mathfrak n^a$,
starting with $S/\mathfrak n=K$.
For $a\geq0$, let
\[
 J_a=\mathfrak n^a/\mathfrak n^{a+1}.
\]
Since each variable has homological degree two,
$J_a$ is concentrated in homological degree $2a$.
Moreover, $\mathfrak n J_a=0$, so $J_a$ is a
$K$-vector space. By derived adjunction,
\[
 \Rh_S(P,J_a)\simeq\Rh_K(P_0,J_a).
\]

Since $K$ is a field, maps in the derived category
are determined by the induced maps on cohomology.
A map of homological degree $d$ from $P_0$ to $J_a$
can induce a nonzero map on cohomology only in
source degree $2a-d$. By hypothesis,
$H^{h,*}(P_0)=0$ for every $h>0$. Consequently,
\[
 H^{d,*}\Rh_S(P,J_a)=0\qquad(d<2a).
\]

For $a=0$, the truncation argument of
Section~\ref{app:matching} gives the normalized
projection
\[
 P_0\longrightarrow H^{0,*}(P_0)=K\vac
 \longrightarrow K.
\]
The normalization determines the map on degree-zero
cohomology uniquely, and the vanishing of
$H^{d,*}\Rh_K(P_0,K)$ for $d<0$ makes the space
of normalized projections contractible.

Suppose that a normalized projection
$P\to S/\mathfrak n^a$ has been constructed for
some $a\geq1$. Applying $\Rh_S(P,-)$ to the short
exact sequence
\[
 0\longrightarrow J_a
 \longrightarrow S/\mathfrak n^{a+1}
 \longrightarrow S/\mathfrak n^a
 \longrightarrow0
\]
gives an isomorphism
\[
 H^{0,0}\Rh_S(P,S/\mathfrak n^{a+1})
 \longrightarrow H^{0,0}\Rh_S(P,S/\mathfrak n^a),
\]
since $H^{0,0}\Rh_S(P,J_a)=H^{1,0}\Rh_S(P,J_a)=0$.
Thus the projection lifts uniquely in the derived
category. Moreover, for every $j\geq1$, the $j$th
homotopy group of the space of lifts is
$H^{-j,0}\Rh_S(P,J_a)=0$. Hence the space of lifts
is contractible. The lift remains normalized since
the degree-$(0,0)$ part of every quotient is $K$.

Finally, since $\mathfrak n^a$ is concentrated in
homological degrees at least $2a$, the quotients
$S/\mathfrak n^a$ eventually agree with $S$ in each
fixed bidegree. Hence
\[
 S\simeq\operatorname*{holim}_{a}S/\mathfrak n^a,
\]
where $\operatorname{holim}$ denotes the homotopy
inverse limit of bigraded complexes.
Since $\Rh_S(P,-)$ preserves homotopy inverse limits,
the compatible projections give a normalized projection
$\rho_P\colon P\to S$, without any lower bound on the
homological degrees of $P$. Contractibility at every
stage gives uniqueness up to contractible choice.
For a vacuum-preserving map $f:P\to Q$ between modules
satisfying the hypotheses of the lemma, both $\rho_P$
and $\rho_Q\circ f$ are normalized projections from
$P$ to $S$. Uniqueness therefore gives
$\rho_Q\circ f=\rho_P$ in the derived category.
Similarly, for an augmentation-preserving graded
ring homomorphism $S\to S'$, uniqueness of the
normalized projection over $S'$ gives
\[
 \rho_{P\Lot_S S'}=\rho_P\Lot_S S'. \qedhere
\]
\end{proof}

\smallskip
\noindent\emph{The normalized projection.}
In this section and Section~\ref{app:ray},
let $\mathcal I$ and $\mathcal J$ be finite nonempty
sets of colors. For $S_{\mathcal I}=K[z_i:i\in\mathcal I]$
with $|z_i|=(2,-2)$, let $P(\CPb)_{\mathcal I,*}$
denote the evaluation of $(\CPb)^\circ$ over
$S_{\mathcal I}$ with a common integral lift for all
colors. Setting all weights equal to zero merges the
colors without changing the total homology class
condition. Thus \cite[Section~3]{OG} gives
\[
 P(\CPb)_{\mathcal I,*}\Lot_{S_{\mathcal I}}K
 \simeq P(\CPb)_K.
\]
Proposition~\ref{prop:onecolor} and
Lemma~\ref{lem:positive} therefore give a normalized
projection
\[
 \rho_{\mathcal I}\colon
 P(\CPb)_{\mathcal I,*}\longrightarrow S_{\mathcal I}.
\]
At weight zero, the one-color projection agrees with
$\pi_{\CPb,K}$ by uniqueness.

For a partition $\mathcal P$ of $\mathcal I$ into
disjoint nonempty subsets, called \emph{blocks},
let $S_{\mathcal I,\mathcal P}$ be obtained from
$S_{\mathcal I}$ by adjoining the reciprocals of
$z_i-z_{i'}$ for $i,i'$ in distinct blocks.
Thus weights within the same block may coincide,
whereas weights in distinct blocks must remain
different. For example, if $\mathcal I=\{1,2,3\}$
and $\mathcal P=\{\{1,2\},\{3\}\}$, then
\[
 S_{\mathcal I,\mathcal P}
 =K\left[z_1,z_2,z_3,
 \frac{1}{z_1-z_3},\frac{1}{z_2-z_3}\right],
\]
so the specialization $z_1=z_2$ is permitted.

Let $P(\CPb)_{\mathcal I,\mathcal P}$ denote the
evaluation over $S_{\mathcal I,\mathcal P}$ with one
integral lift per block. Define the normalized
projection by the composition
\[
 P(\CPb)_{\mathcal I,\mathcal P}
 \longrightarrow
 P(\CPb)_{\mathcal I,*}\Lot_{S_{\mathcal I}}
 S_{\mathcal I,\mathcal P}
 \xrightarrow{\rho_{\mathcal I}\otimes 1}
 S_{\mathcal I,\mathcal P}.
\]
The first arrow adds the block lifts to obtain a
common lift \cite[Proposition~3.5]{OG}.
A \emph{refinement} of $\mathcal P$ is obtained by
subdividing blocks into smaller blocks. For example,
refining $\{\{1,2\},\{3\}\}$ into three singleton
blocks gives three integral lifts $\xi_1,\xi_2,\xi_3$.
Since $(\xi_1+\xi_2)+\xi_3=\xi_1+\xi_2+\xi_3$,
adding lifts in stages or in one step gives the same
normalized projection after extending coefficients
to the ring associated with the finer partition.
The same argument applies to arbitrary refinements.

\smallskip
\noindent\emph{Partial collisions.}
Let $f\colon\mathcal I\to\mathcal J$ be a surjection.
To bring the weights in each fiber $f^{-1}(j)$ to a
common center $y_j$, write $z_i=y_{f(i)}+t_i$, where
$t_i$ is the displacement from the center.
For example, a collision of two weights at $y$ is
described by $z_1=y+t_1$ and $z_2=y+t_2$.

For $a\geq1$, retain only terms of total degree less
than $a$ in the increments by working over
\[
 S=K[y_j,t_i:j\in\mathcal J,\,i\in\mathcal I]
       /(t_i:i\in\mathcal I)^a.
\]
Consider the evaluations for $\mathcal I$, $\mathcal J$
and $\mathcal I\sqcup\mathcal J$ with a common lift.
Both inclusions into the union preserve the vacuum,
and all three evaluations specialize to $P(\CPb)_K$
at the origin. Lemma~\ref{lem:positive} therefore
identifies the projections along both inclusions
before localization.

Now invert all differences $y_j-y_{j'}$ with $j\ne j'$.
For colors $i,i'$ in distinct fibers of $f$, write
\[
 z_i-z_{i'}=
 (y_{f(i)}-y_{f(i')})+(t_i-t_{i'}).
\]
The first summand is invertible by the preceding
localization, since $f(i)\ne f(i')$. The second
summand is nilpotent since $(t_i-t_{i'})^a=0$.
Hence $z_i-z_{i'}$
is invertible by the finite geometric series formula.
Thus weights belonging to distinct fibers remain
separated, while weights within each fiber may coincide.

Assign one integral lift to each fiber of $f$ and
include the center color $j$ in the block $f^{-1}(j)$.
By \cite[Section~3.5]{OG}, the inclusions of
$\mathcal I$ and $\mathcal J$ into
$\mathcal I\sqcup\mathcal J$ induce equivalences of
the corresponding evaluations. Since both inclusions
commute with addition of the block lifts to a common
lift, the normalized projections agree under the
collision comparison at every finite order $a$.

\smallskip
\noindent\emph{Classes with poles.}
The separation argument in Section~\ref{app:separation}
requires the projections to commute with the collision
expansion even when denominators contain weight differences
that vanish at the collision.
For distinct $i,i'$ with $f(i)=f(i')$, the difference
\[
 z_i-z_{i'}=t_i-t_{i'}
\]
is nilpotent at every finite order and cannot be inverted.
Thus expansion must precede division, as in
\cite[Proposition~3.6]{OG} and \cite[Section~5.6]{O}.

Let $\mathcal P$ be the partition of $\mathcal I$ into
the fibers of $f$. First add the lifts within each fiber.
By flatness of localization, even after taking the derived
tensor product with the recipient, a class with poles
can be written as $w/d$, where $w$ is a class over
$S_{\mathcal I,\mathcal P}$ and $d$ is a product of
weight differences within fibers.
Tensor the projection identities with the recipient and
apply the finite-order comparison to the numerator $w$.
After inverting the differences between distinct centers,
the monomials in the increments $t_i$ of total degree
less than $a$ form a basis of the truncated polynomial
ring over
\[
 K[y_j:j\in\mathcal J]
 \bigl[(y_j-y_{j'})^{-1}:j,j'\in\mathcal J,\ j\ne j'\bigr].
\]
Hence agreement at every finite order gives
coefficientwise agreement of the formal power series.

Finally, invert the differences $t_i-t_{i'}$ within fibers
and divide the expansion of $w$ by the corresponding
expansion of $d$. The resulting expansion is independent
of the choice of representative. Indeed, if $w/d=w'/d'$,
then some product of weight differences within fibers
annihilates $d'w-dw'$. After expansion, the corresponding
product of differences $t_i-t_{i'}$ becomes invertible
upon localization, so the two expansions agree.

\smallskip
\noindent\emph{Compatibility with differentiation.}
The profile calculation in Section~\ref{app:separation}
requires the projections to preserve horizontality,
namely invariance under uniform translation and the
vanishing of all covariant derivatives
(Section~\ref{app:color-guide}).
Let $u$ be a formal variable of bidegree $(2,-2)$,
the common bidegree of the weights $z_i$.
Inserting unused colors, permuting colors and translating
all weights simultaneously by $z_i\mapsto z_i+u$
preserve the vacuum. By uniqueness in
Lemma~\ref{lem:positive}, the normalized projections
commute with all three operations.

For $f=\mathrm{id}_{\mathcal I}$ and $a=2$, the collision
expansion retains only the constant and linear terms in
the increments $t_i$. The coefficient of $t_i$ in the
expansion of a class $w$ is the covariant derivative
$\nabla_i w$. Comparing coefficients before and after
projection gives
\[
 \rho_{\mathcal I}(\nabla_i w)
 =\frac{\partial}{\partial z_i}\rho_{\mathcal I}(w).
\]
Thus the projection preserves horizontality.
For the separated ray in Section~\ref{app:ray}, the
relevant operator $\partial$ is the difference between
$\sum_{i\in\mathcal I}\nabla_i$ and the derivative of
uniform translation \cite[Lemma~3.7]{OG}.
The projection commutes with both derivatives and hence
with $\partial$. On scalars both derivatives equal
$\sum_{i\in\mathcal I}\partial/\partial z_i$, so
$\partial=0$.

\subsection{Extending the projection along a separated ray}
\label{app:ray}

As in Section~\ref{app:color-guide}, choose pairwise
distinct slopes $\alpha_i\in K$, $i\in\mathcal I$,
and consider the separated ray
\[
 z_i=\alpha_i/r,\qquad A=K[r],\qquad L=K[r,r^{-1}],
\]
where $r$ has bidegree $(-2,2)$.

Let $P(\CPb)_{\mathrm{lat}}$ denote the lattice evaluation
of $(\CPb)^\circ$ over $A$ with empty boundary link and
a separate integral lift for each color, constant on the
boundary. Inverting $r$ recovers the affine evaluation
along the ray \cite[Proposition~3.5]{OG}.
The projection of Section~\ref{app:affine} therefore
gives a map
\[
 P(\CPb)_{\mathrm{lat}}\Lot_A L\longrightarrow L.
\]
The separation argument in Section~\ref{app:separation}
requires specialization at $r=0$. The goal is to extend
the projection over $A$ by ruling out poles at $r=0$.

\begin{appprop}[Cohomology of the separated lattice]
\label{prop:lattice}
Under the identification $A/(r)\cong K$, the lattice satisfies
\begin{equation}\label{eq:lat}
 H^{h,*}(P(\CPb)_{\mathrm{lat}})=0\quad(h>0),\qquad
 P(\CPb)_{\mathrm{lat}}\Lot_A K
 \simeq \bigl(P(\CPb)_K\bigr)^{\otimes|\mathcal I|}.
\end{equation}
\end{appprop}

\begin{proof}
At $r=0$ the colors become independent, giving the tensor
product in \eqref{eq:lat} by \cite[Proposition~3.5]{OG}.
To prove the vanishing over $A$, cut $D(-1)$ into two
four-balls along $U=S^1\times D^2$ as in
Section~\ref{app:hemispheres}.

\smallskip
\noindent\emph{The solid torus.}
Cut $U$ along a meridian disk and group the endpoints by
color, undoing the sorting when closing the diagrams.
Passages between strands of different colors are
invertible over $A$ and preserve both gradings, even in the
presence of a local web operation in a separate disk
\cite[Lemmas~3.2 and~3.3]{OG}, \cite[pp.~50--51]{O}.
Products of one-color planar matchings generate the sorted
disk category under shifts, cones and retracts
\cite[Lemma~3.3]{OG}.

Closure preserves shifts, cones and retracts.
Resolving each color in a separate solid subtorus as in
Section~\ref{app:hemispheres} gives parallel blue cores.
The separate lifts impose winding number zero in each
color. Thus the solid torus category is generated by
lists $U_{\mathbf m}$, where $\mathbf m=(m_i)_{i\in\mathcal I}$
and color $i$ has $m_i$ cores in each orientation,
ordered alternately \cite[Section~4, proof of Lemma~6.7
and discussion preceding Proposition~8.1]{O}.

Cutting $U_{\mathbf m}$ and $U_{\mathbf n}$ gives two
identity diagrams. Changes of lift contribute no additional
summands since $H^1(U,\partial U;\Z)=0$.
The self-gluing formula \cite[Theorem~1.1(3)]{OG}
computes the morphism complex by the Hochschild bar
complex of the sorted disk category.
The morphism complexes between planar matchings are sums
of quantum shifts of $A$ and hence lie in $h\le0$.
Bar length $s$ lowers the degree by $s$, so the morphism
complex from $U_{\mathbf m}$ to $U_{\mathbf n}$ has no
positive cohomology.

\smallskip
\noindent\emph{The two ball evaluations.}
For fixed $\mathbf m$, let $G$ denote either ball evaluation
at $U_{\mathbf m}$. Present the ball as $[0,1]\times B^3$
with the link in one face and the opposite face empty.
The product-cap formula \cite[Theorem~1.1(4)]{OG}
expresses $G$ as a morphism complex in the disk category
with no endpoints. The empty matching generates the
category and has endomorphism ring $A$
\cite[Lemma~3.3]{OG}. Thus $G$ is perfect over $A$, even
after reflection. In particular, $G$ is built from $A$
by finitely many shifts, cones and retracts, so the
cohomology of $G$ is bounded above.

At $r=0$, deleting all but one color preserves the
framings of the remaining strands. For color $i$ the first
ball gives the unlink on $2m_i$ components and the second
gives the balanced full twist $L_{m_i}$.
By Lemma~\ref{lem:gap} and the K\"unneth formula over $K$,
$G\Lot_A K$ has no positive cohomology.
If $j>0$ were the highest degree with $H^{j,*}(G)\ne0$,
multiplication by $r$ would give the exact sequence
\[
 0=H^{j+2,q-2}(G)\xrightarrow{\,r\,}H^{j,q}(G)
 \longrightarrow H^{j,q}(G\Lot_A K)=0
\]
for every $q$, a contradiction.

\smallskip
\noindent\emph{Gluing the balls.}
Derived tensor products over $A$ preserve the bound
$h\le0$, since the two-sided bar over $K$ inserts copies
of $A$ and lowers the degree by the bar length.
Thus in the bar complex gluing the two balls, every term
of length $s$ has cohomology only in $h\le-s$.
Consequently, every finite stage of the bar filtration
has cohomology in $h\le0$, as does the filtered colimit.
This proves \eqref{eq:lat}.
\end{proof}

\begin{applemma}\label{lem:ray}
The affine projection at $z_i=\alpha_i/r$ extends uniquely
in the derived category to a map of bidegree zero
\[
 \pi_{\CPb,\mathrm{lat}}\colon
 P(\CPb)_{\mathrm{lat}}\longrightarrow A.
\]
The extension sends the vacuum to $1$, commutes with
$\partial$ and satisfies
\[
 \pi_{\CPb,\mathrm{lat}}\Lot_A K
 =(\pi_{\CPb,K})^{\otimes|\mathcal I|}
\]
under the identification in \eqref{eq:lat}.
\end{applemma}

\begin{proof}
\emph{Existence and uniqueness.}
The quotient $L/A$ records the possible poles at $r=0$.
Each negative power $r^{-j}$, $j\ge1$, has homological
degree $2j\ge2$. For any $A$-module $Q$ with cohomology
in $h\ge2$, the homological shift $Q[d]$ satisfies
\[
 H^{h,q}(Q[d])=H^{h+d,q}(Q)=0
 \qquad(h\le0,\ d\le1).
\]
Since $A$ is concentrated in $h\le0$, canonical truncation
$\tau_{\le0}$ preserves $A$-modules.
By Proposition~\ref{prop:lattice}, truncation leaves
$P(\CPb)_{\mathrm{lat}}$ unchanged up to equivalence,
whereas $\tau_{\le0}(Q[d])\simeq0$ for $d\le1$.
By naturality, every map from the lattice to $Q[d]$
factors through $\tau_{\le0}(Q[d])$, even after a
quantum shift. Consequently,
\[
 H^{d,*}\Rh_A(P(\CPb)_{\mathrm{lat}},Q)=0
 \qquad(d\le1).
\]

Apply $\Rh_A(P(\CPb)_{\mathrm{lat}},-)$ to
$0\to A\to L\to L/A\to0$. For $Q=L/A$, vanishing
in degree zero gives existence of the extension and
vanishing in degree $-1$ gives uniqueness.
Indeed, the long exact sequence and adjunction give
\[
 H^{0,0}\Rh_A(P(\CPb)_{\mathrm{lat}},A)
 \cong H^{0,0}\Rh_L(P(\CPb)_{\mathrm{lat}}\Lot_A L,L).
\]

\smallskip
\noindent\emph{Normalization and specialization.}
Since $A\to L$ is injective, the vacuum maps to $1$
over $A$ as well as over $L$. At $r=0$,
Proposition~\ref{prop:onecolor} and the K\"unneth formula give
\[
 H^{0,*}(P(\CPb)_{\mathrm{lat}}\Lot_A K)
 =K\vac_{\CPb}^{\otimes|\mathcal I|}.
\]
Over $K$ the value on the vacuum therefore determines
the degree-zero functional, proving the specialization
formula.

\smallskip
\noindent\emph{Compatibility with differentiation.}
Let $A_\varepsilon=A[\varepsilon]/(\varepsilon^2)$
and $L_\varepsilon=L[\varepsilon]/(\varepsilon^2)$,
where $\varepsilon$ has bidegree $(2,-2)$.
The simultaneous shift
\[
 z_i+\varepsilon=\frac{\alpha_i+r\varepsilon}{r}
\]
preserves all weight differences. First-order transport
extends to the lattice by \cite[Lemma~3.4]{OG}.
Composing with inverse uniform translation gives the
$A_\varepsilon$-linear endomorphism $1+\varepsilon\partial$
at fixed slopes \cite[paragraph following Lemma~3.7]{OG}.

By Section~\ref{app:affine}, precomposition with
$1+\varepsilon\partial$ leaves the projection unchanged
over $L_\varepsilon$. Since
\[
 L_\varepsilon/A_\varepsilon
 \cong (L/A)\oplus\varepsilon(L/A)
\]
is concentrated in $h\ge2$, the same uniqueness argument
by adjunction gives equality over $A_\varepsilon$.
Comparing coefficients of $\varepsilon$ gives
$\pi_{\CPb,\mathrm{lat}}\partial=0$, as required since
$\partial$ vanishes on scalars.

Transport respects tensor products \cite[Section~3]{OG}.
For the recipient $X_J$, first tensor the equality over
$A_\varepsilon$ with the lattice of $X_J$ in the derived
category. Comparing coefficients of $\varepsilon$ then
gives compatibility with $\partial$ after projection,
without any flatness assumption on cohomology.
\end{proof}

\subsection{Distinguishing the smoothings of \texorpdfstring{$C_k$}{Ck}}
\label{app:separation}

The proof of Theorem~\ref{thm:unmarked} extends the
argument outlined in Section~\ref{app:last-guide} to
arbitrary $k\ge1$ and lists $I,J$ with disjoint supports.
The projections constructed in the preceding sections
complete the construction of the comparison map
$\Phi\colon P(X_I)\to P(X_J)$ proposed in \eqref{eq:unmarked-comparison} of
Section~\ref{app:puncture-splitting}, assuming the
existence of the diffeomorphism $\varphi$.

The separation argument of \cite[Section~5]{M} requires
$\Phi$ to preserve the vacuum, commute with changes of
coefficients and preserve the boundary relation $wb=0$
over $\kappa$. In several colors, $\Phi$ must also
preserve horizontality and commute with the collision
and separation of colors. In particular, at independent
colors the comparison map must specialize to the tensor
product of the one-color maps.

\begin{proof}[Proof of Theorem~{\rm \ref{thm:unmarked}}]
Interchange $I$ and $J$ if necessary so that
$J=(j_1,\ldots,j_r)$ with $r\ge1$, counting repetitions.
Suppose that a diffeomorphism
$C_k\#(-X_I)\to C_k\#(-X_J)$ exists.
Since both signatures equal $k>0$, the diffeomorphism
preserves orientation. Reversing both orientations gives
\[
 \varphi\colon(-C_k)\#X_I\longrightarrow(-C_k)\#X_J.
\]
As in Section~\ref{app:last-guide}, the contradiction
will follow from two calculations of the reduction
of a single integral class.

\smallskip
\noindent\emph{Insertion and projection.}
Let $\Phi\colon P(X_I)\to P(X_J)$ be the composition in
\eqref{eq:unmarked-comparison}. Under the equivalence
$P(-C_k)\simeq P(\CPb)^{\otimes k}$ of
Lemma~\ref{lem:projective-split}, take
$\pi_{-C_k}=(\pi_{\CPb})^{\otimes k}$.
Use the one-color projection constructed after
Proposition~\ref{prop:onecolor} and the extensions in
Section~\ref{app:affine} and Lemma~\ref{lem:ray}.

Over $\kappa$, the boundary class $b$ has bidegree
$(-1,-2)$. Since the vacuum has bidegree $(0,0)$,
Proposition~\ref{prop:onecolor} gives
\[
 \vac_{\CPb}b\in H^{-1,-2}(P(\CPb)_\kappa)=0.
\]
Moreover, since $\pi_{\CPb,\kappa}$ preserves bidegree
and $\kappa$ is concentrated in bidegree $(0,0)$,
a nonzero projection of $cb$ would require a nonzero
component of $c$ in $H^{1,2}(P(\CPb)_\kappa)$.
Proposition~\ref{prop:onecolor} rules out such a
component. Thus $\pi_{\CPb,\kappa}(cb)=0$ for every
$c\in H^{*,*}(P(\CPb)_\kappa)$.

Since $b$ acts by the signed sum of the actions on the
$k$ factors, both identities in \eqref{eq:two-boundary-tests}
follow for $-C_k$. Thus insertion preserves the relation
$wb=0$, the map $\varphi_*$ respects the boundary action,
and projection annihilates every term with $b$ acting
on a projective-plane factor. Consequently,
\begin{equation}\label{eq:annihilation}
 w\in H^{0,0}(P(X_I)_\kappa),\quad wb=0
 \quad\Longrightarrow\quad \Phi(w)b=0 .
\end{equation}

In each summand $X_{j_\nu}$ choose the puncture in the
interior of the piece $O$ of Section~\ref{sec: connected sums},
as in \cite[Section~5]{M}. Splitting the punctured sum
and filling each summand separately gives
\begin{equation}\label{eq:separate-filling}
 \widehat{\Phi}\colon P(X_I)\xrightarrow{\ \Phi\ }P(X_J)
 \simeq\bigotimes_{\nu=1}^r P(X_{j_\nu})
 \xrightarrow{\ \bigotimes_{\nu=1}^r F_{X_{j_\nu}}\ }
 \bigotimes_{\nu=1}^r\Ev(X_{j_\nu}).
\end{equation}
The map $\widehat{\Phi}$ preserves the vacuum and is defined
over $\OO$ in one color. In several colors, $\widehat{\Phi}$
commutes with insertion of unused colors, permutations,
uniform translation, first-order transport and partial
collisions. In particular, $\widehat{\Phi}$ preserves affine
horizontality. On a separated ray, $\widehat{\Phi}$ preserves
horizontal lattice lifts and specializes at independent
colors to the tensor product of the one-color maps.
For the splittings, diffeomorphism and fillings, the
compatibilities follow from \cite[Proposition~3.5]{OG}
and \cite[Sections~5.1 and~6.1]{M}. For insertion and
projection, use preservation of the vacuum and
Sections~\ref{app:affine} and~\ref{app:ray}, respectively.

\smallskip
\noindent\emph{The class to be reduced.}
Let $\mathcal D$ be the product of the trace sets in
Section~\ref{app:color-guide}, with one factor for each
occurrence of a knot bar in $X_I$. Let $a_0$ be the
point with every coordinate equal to the inactive
value $4$. The trace class $w(1_{a_0})$ associated to
the indicator of $a_0$ is defined over $\OO$
\cite[Section~5.1, part~I]{M}.
Let $W_{\OO}$ denote the final integral recipient
complex of \cite[Section~5.1, part~III]{M} and let
$W_\kappa=W_{\OO}\Lot_{\OO}\kappa$.
Let $z\in H^{0,0}(W_{\OO})$ be the image of
$\widehat{\Phi}(w(1_{a_0}))$ under the final evaluation
of \cite[Theorem~15.2]{O}.
Let $\overline z\in H^{0,0}(W_\kappa)$ denote the
reduction of $z$ modulo $\mathfrak m_{\OO}$.
The desired contradiction will follow from two independent
calculations of $\overline z$.

\smallskip
\noindent\emph{Trace classes and profiles.}
For functions $f_i\colon\mathcal D\to K^{\mathrm{alg}}$,
the trace construction of \cite[Section~5.1, part~I]{M}
gives horizontal classes $w(f_1,\ldots,f_n)$ of bidegree
$(0,0)$ in $P(X_I)$, multilinear in the functions $f_i$,
with compatible horizontal lattice lifts.
An input equal to $1$ omits the corresponding color,
and taking all inputs equal to $1$ gives the vacuum.
Collision multiplies the corresponding functions, whereas
separation gives $\bigotimes_i w(f_i)$.
For $I=\varnothing$, $\mathcal D=\{a_0\}$ and
$w(f_1,\ldots,f_n)=(\prod_i f_i(a_0))\vac_{S^4}$.
The map $\widehat{\Phi}$ preserves all the preceding rules.

The description of charges and profiles for the recipient
in \cite[Section~5.1, part~II]{M} identifies the one-color
profiles with functions on $\Omega=\{-1,1\}^r$, with
one cable-bar choice for each recipient summand.
In the rooted evaluation, the finitely generated abelian
charge group $\Gamma$ for each color is the direct sum
of the $r$ recipient charge groups. Each summand has
torsion subgroup $(\Z/2)^5$ by \cite[Proposition~5.2]{O},
so
\[
 d=|\Gamma_{\mathrm{tors}}|=32^r.
\]

Fix $\omega\in\Omega$. For each charge tuple
$(c_1,\ldots,c_n)\in\Gamma^n$, define the corresponding
coefficient
\[
 M_n(f_1,\ldots,f_n;c_1,\ldots,c_n)
\]
as follows. In the rooted evaluation of
$\widehat{\Phi}(w(f_1,\ldots,f_n))$, retain the component
of charge $c_i$ in each color $i$. Collide all colors
with the roots chosen to agree at coincidence, average
over the root signs, project to charge zero and evaluate
the profile at $\omega$.
Charge projections preserve horizontality, and charges
add at collision \cite[Proposition~5.3]{O}.
Since changes of root signs act by automorphisms of
$\Gamma$, only tuples with $\sum_i c_i=0$ contribute.
For example, in two colors every pair $(c,-c)$ has
total charge zero.

The \emph{constant coefficient} corresponds to charge
zero in each color before collision.
By \cite[Theorem~15.2(2)--(3)]{O}, $M_1(f;0)$ is the
$\omega$-coordinate of the one-color profile at weight
zero. In $n$ colors, the constant coefficient is the
value of the lattice profile on $\Omega^n$ at
$(\omega,\ldots,\omega)$.
Specialization to independent colors determines the
lattice profile and gives the tensor product of the
one-color profiles. Hence
\[
 M_n(f_1,\ldots,f_n;0,\ldots,0)
 =\prod_{i=1}^n M_1(f_i;0).
\]

\smallskip
\noindent\emph{Finite multiplicities.}
Let $G$ be the diagonalizable algebraic group over
$K^{\mathrm{alg}}$ with character group $\Gamma$.
The group of $K^{\mathrm{alg}}$-valued points of $G$
is given by
\[
 G(K^{\mathrm{alg}})
 =\operatorname{Hom}\bigl(\Gamma,(K^{\mathrm{alg}})^\times\bigr).
\]
Thus each $t_i\in G(K^{\mathrm{alg}})$ is a group
homomorphism, and for each charge $c_i\in\Gamma$
write $t_i^{c_i}=t_i(c_i)$ as in
Section~\ref{app:last-guide}.
Let $\mathcal M_0=1$ and define
\[
 \mathcal M_n(f_1,\ldots,f_n)(t_1,\ldots,t_n)
 =\sum_{(c_1,\ldots,c_n)\in\Gamma^n}
 M_n(f_1,\ldots,f_n;c_1,\ldots,c_n)
 \prod_{i=1}^n t_i^{c_i}.
\]
The charge grading is a direct sum, so only finitely
many terms occur. Thus $\mathcal M_n$ is a regular
function on $G^n$, multilinear in the inputs $f_i$.
The constant coefficient comes from $(0,\ldots,0)$
and equals $\prod_i M_1(f_i;0)$.

Setting $t_i=t_j$ replaces $t_i^{c_i}t_j^{c_j}$
by $t_i^{c_i+c_j}$. Thus the coefficient of a merged
charge $c$ is the sum over $c_i+c_j=c$.
With consistent root choices, collision in stages
agrees with a single collision
\cite[Proposition~3.6]{OG}, \cite[Proposition~5.3]{O}.
Hence restriction to the diagonal replaces $f_i,f_j$
by $f_if_j$. Simultaneous permutations of the functions
and variables preserve $\mathcal M_n$, and a unit input
omits the corresponding variable since unused colors
have charge zero.

The hypotheses of the finite multiplicities lemma
\cite[Lemma~5.1]{M} therefore hold for $0\le n\le d+3$.
For each $a\in\mathcal D$ the lemma gives
\[
 m_a=dM_1(1_a;0)\in\{0,\ldots,d\}.
\]
Since $\sum_a1_a=1$ and the vacuum has constant profile
$1$, linearity gives $\sum_a m_a=d$.

\smallskip
\noindent\emph{Galois orbits.}
For $\sigma\in\operatorname{Gal}(K^{\mathrm{alg}}/K)$,
conjugation sends the indicator polynomial for $1_a$
to the indicator polynomial for $1_{\sigma a}$
\cite[Section~5.3]{M}. The one-color map $\widehat{\Phi}$
is defined over $K$, and the profile comparison is
Galois-equivariant with $\omega$ fixed
\cite[Theorem~15.2(2)]{O}. Since $m_a$ is an integer,
\[
 m_{\sigma a}=\sigma(m_a)=m_a.
\]

Since $a_0=(4,\ldots,4)$ is the unique point of
$\mathcal D$ with all coordinates inactive, every
$a\in\mathcal D\setminus\{a_0\}$ has at least one
active coordinate of the form
\[
 x=2+\zeta_p^s+\zeta_p^{-s}\ne4
\]
for some donor prime $p$ and $1\le s\le(p-1)/2$.
Since $I$ and $J$ have disjoint supports and the primes
$p_{ij}$ are mutually distinct, the donor prime
corresponding to $x$ does not occur in $X_J$.
By \cite[Proposition~3.3(3)]{O}, $\ell$ divides
$[K(x):K]$. Since the field $K(a)$ generated by the
coordinates of $a$ contains $K(x)$, the orbit size
$|\operatorname{Orb}(a)|=[K(a):K]$ is also divisible
by $\ell$.
Summing over one representative of each orbit in
$\mathcal D\setminus\{a_0\}$ gives
\[
 d-m_{a_0}=\sum_a|\operatorname{Orb}(a)|\,m_a
 \equiv0\pmod\ell.
\]
For $I=\varnothing$ the sum is empty.
The multiplicities may depend on $\omega$, but the
congruence holds for every $\omega\in\Omega$.

Recall that $z\in H^{0,0}(W_{\OO})$ is the image of
the all-inactive trace class $w(1_{a_0})$ under
$\widehat{\Phi}$ followed by the final evaluation.
After extending coefficients to $K$, the profile of
$z$ has coordinates $\lambda_\omega=M_1(1_{a_0};0)$.
Since $d=32^r$ is a unit in $\OO$,
\[
 \lambda_\omega=\frac{m_{a_0}}{d}
 \equiv1\pmod{\mathfrak m_{\OO}}
 \qquad\text{for every }\omega\in\Omega.
\]

\smallskip
\noindent\emph{Reduction of the profile.}
To pass from the coordinates to the class $z$, let
$v_\nu(\eta)=\eta_\nu$ for $\eta\in\Omega$.
The indicator of $\omega$ is
\[
 e_\omega=2^{-r}\prod_{\nu=1}^r(1+\omega_\nu v_\nu).
\]
Expanding the product and using the integral
representatives of the squarefree monomials gives
classes $e_\omega\in H^{0,0}(W_{\OO})$ summing to
the vacuum \cite[Corollary~15.1]{O}.

Over $K$, the horizontal classes $z$ and
$\sum_\omega\lambda_\omega e_\omega$ have the same
profile. Injectivity of localization on horizontal
classes \cite[Proposition~14.2]{O} gives
\[
 z=\sum_{\omega\in\Omega}\lambda_\omega e_\omega
\]
over $K$. By \cite[Corollary~15.1]{O},
$H^0_\delta(W_{\OO})$ is torsion-free. Hence the
summand $H^{0,0}(W_{\OO})$ injects into the generic
fiber, and the equality holds over $\OO$.
Since $\lambda_\omega\equiv1\pmod{\mathfrak m_{\OO}}$
for every $\omega\in\Omega$, reduction gives
\[
 \overline z
 =\sum_{\omega\in\Omega}\overline{e_\omega}
 =\vac_{W_\kappa}\ne0,
\]
where the nonvanishing of the vacuum follows from
\cite[Theorem~15.2(4)]{O}.

\smallskip
\noindent\emph{Reduction before filling.}
Over $\kappa$, the calculation of the boundary action
on the donor in \cite[Section~5.1, part~III]{M} gives
$w(1_{a_0})b=0$. For the empty donor, the same
identity follows from $P(S^4)_\kappa=\kappa$ and
$h(b)=-1$. Since $\Phi$ preserves the boundary
relation by \eqref{eq:annihilation}, it follows that
\[
 \Phi(w(1_{a_0}))b=0.
\]

As in \cite[Section~6.1]{M}, fill and evaluate the first
$r-1$ summands in \eqref{eq:separate-filling}, leaving
the last puncture unfilled. For $\nu<r$, the boundary
action of $b$ passes to the filling ball, where $b$
acts by zero. Hence $F_{X_{j_\nu}}(yb)=0$, leaving
only the action of $b$ on the last factor.
By the K\"unneth formula, write the resulting class
as $\sum_a u_a\otimes y_a$, with the $u_a$ linearly
independent homogeneous classes in the first $r-1$
final evaluations and
$y_a\in H^{*,*}(P(X_{j_r})_\kappa)$ homogeneous.
For $r=1$ the first tensor factor is $\kappa$.
Since
\[
 0=\sum_a u_a\otimes(y_a b),
\]
linear independence gives $y_a b=0$ for every $a$.

The first $r-1$ final evaluations have no cohomology
in negative degree $\delta=h+q$
\cite[Theorem~15.2(4)]{O}. Since the total class has
bidegree $(0,0)$, $\delta(y_a)=-\delta(u_a)\le0$.
By \cite[Proposition~6.8]{OG}, filling the last
puncture gives
\[
 F_{X_{j_r}}(y_a)=\beta x_a,\qquad
 \delta(x_a)=\delta(y_a)-4<0,
\]
since $\beta$ has bidegree $(2,2)$.
The final evaluation annihilates $x_a$ and commutes
with $\beta$ \cite[Theorem~15.2(4)]{O}.
Hence every term maps to zero. Since all the maps
commute with reduction modulo $\mathfrak m_{\OO}$,
reducing before filling gives
\[
 \overline z=0.
\]
This contradicts the earlier calculation
$\overline z=\vac_{W_\kappa}\ne0$.
Consequently, the assumed diffeomorphism
$\varphi\colon(-C_k)\#X_I\to(-C_k)\#X_J$
cannot exist.

By the introduction, $C_k\#(-X_I)$ is homeomorphic
to $C_k$ for every $I$. Comparison with the empty
list proves exoticity for every nonempty list.
Comparing constant lists of length $s$ with distinct
indices proves the asserted pairwise distinction.

For every nonempty list $I$, a projective line in the first
$\CP$ summand of $C_k$ gives a smoothly embedded sphere of
square $+1$ in $C_k\#(-X_I)$. If $k=1$, the exoticity of
$C_1\#(-X_I)$ and the argument in the proof of
Theorem~\ref{thm:paired-tori} exclude a symplectic form
in either orientation. If $k>1$, the existence of the
sphere of square $+1$ alone excludes a symplectic form
in either orientation by the argument in the proof of
Corollary~\ref{cor:exotic-definite}.
\end{proof}

\subsection*{Acknowledgment}
The second author was partially supported by an NSERC Discovery
grant~RGPIN--2024--04401.

\bigskip
\noindent\textbf{AI Disclosure.}
ChatGPT (OpenAI) contributed greatly to the mathematical work and drafted a substantial portion of the manuscript using the authors' ideas.  
The second author also used ChatGPT to develop the
Lean formalization of the assertion in
Theorem~\ref{thm:paired-tori} that $\CP$ admits an exotic
smoothing. The formalization builds on OpenAI's Lean
code~\cite{OL} and is available at 
\href{https://doi.org/10.5281/zenodo.25910254}
{doi:10.5281/zenodo.25910254}.
The authors have very carefully reviewed the overall strategy 
of the proofs but have not yet checked every step that involves OpenAI's works \cite{O}--\cite{OL}.

\end{document}